\documentclass[12pt]{article}
\usepackage[letterpaper,margin=1.04in,headheight=14pt]{geometry}
\usepackage[T1]{fontenc}
\usepackage{lmodern,microtype,amsmath,amssymb,amsthm,mathtools}
\usepackage{bm}
\usepackage{enumerate}
\usepackage{tikz}
\usepackage{fancyhdr}
\makeatletter
\providecommand{\MT@suspend@tagging}{}
\makeatother
\usepackage[hidelinks,bookmarksnumbered]{hyperref}
\hypersetup{
  pdftitle={Uniformly bounded real orthonormal bases of spherical harmonics and spherical polynomials},
  pdfsubject={Real orthonormal bases on odd- and even-dimensional spheres},
  pdfkeywords={spherical harmonics, spherical polynomials, orthonormal bases, Gaussian beams},
  pdfauthor={Feng Dai, Jiashu Ran}
}

\numberwithin{equation}{section}
\newtheorem{theorem}{Theorem}[section]
\newtheorem{proposition}[theorem]{Proposition}
\newtheorem{lemma}[theorem]{Lemma}
\newtheorem{corollary}[theorem]{Corollary}
\theoremstyle{definition}
\newtheorem{defn}[theorem]{Definition}
\theoremstyle{remark}
\newtheorem{rem}{Remark}
\allowdisplaybreaks[2]

\makeatletter
\renewcommand{\@maketitle}{%
  \begin{center}
    {\LARGE\bfseries\@title\par}
    \ifx\@author\@empty\else\vspace{0.8em}{\large\@author\par}\fi
    \ifx\@date\@empty\else\vspace{0.4em}\@date\par\fi
  \end{center}\vspace{0.3em}}
\makeatother

\colorlet{navy}{blue!60!black}
\colorlet{pale}{blue!5}
\tikzset{
  grayline/.style={draw=gray!35},
  old/.style={draw=blue!65,thick},
  new/.style={draw=teal,very thick},
  flow/.style={->,thick,navy}
}

\newcommand{\sph}{\mathbb S}
\def\SS{\mathbb S}
\newcommand{\R}{\mathbb R}
\newcommand{\C}{\mathbb C}
\newcommand{\Z}{\mathbb Z}
\def\RR{\mathbb R}
\def\NN{\mathbb N}
\def\EE{\mathbb E}
\newcommand{\SO}{\mathrm{SO}}
\newcommand{\JP}{\mathsf J}
\newcommand{\EP}{\mathsf E}
\newcommand{\Fr}{\mathrm F}
\newcommand{\one}{\mathbf 1}
\newcommand{\dd}{\,d}
\newcommand{\ip}[2]{\langle #1,#2\rangle}
\newcommand{\norm}[1]{\lVert #1\rVert}
\newcommand{\dist}{\operatorname{dist}}
\newcommand{\edist}{\operatorname{d}}
\newcommand{\tr}{\operatorname{tr}}
\newcommand{\op}{\operatorname{op}}
\DeclareMathOperator{\ran}{ran}
\DeclareMathOperator{\diag}{diag}
\def\Re{\operatorname{Re}}
\def\Im{\operatorname{Im}}
\def\sp{\operatorname{span}}
\def\rank{\operatorname{rank}}
\def\cA{\mathcal A}
\def\cB{\mathcal B}
\def\cE{\mathcal E}
\def\cH{\mathcal H}
\def\cJ{\mathcal J}
\def\cP{\mathcal P}
\def\cR{\mathcal R}
\def\cT{\mathcal T}
\def\cU{\mathcal U}
\def\cV{\mathcal V}
\def\cW{\mathcal W}
\def\ba{\bm{a}}
\def\bk{\bm{k}}
\def\bn{\bm{n}}

\def\ep{\epsilon}
\def\ta{\theta}
\def\al{\alpha}
\def\ga{\gamma}
\def\FF{\mathcal F}
\def\ld{\lambda}
\def\da{\delta}
\def\sa{\sigma}
\def\vi{\varphi}
\def\T{\mathsf{T}}
\def\f{\frac}
\def\Bl{\Bigl}
\def\Br{\Bigr}
\def\wt{\widetilde}
\def\Ld{\Lambda}
\def\wh{\widehat}
\def\og{\omega}
\def\la{\langle}
\def\ra{\rangle}
\def\be{\beta}
\def\p{\partial}
\def\Ga{\Gamma}
\newcommand{\emp}{\varnothing}
\newcommand{\eq}[1]{\begin{align*}#1\end{align*}}
\newcommand{\beq}{\begin{equation}}
\newcommand{\enq}{\end{equation}}

\title{Uniformly bounded real orthonormal bases of\\
       spherical harmonics and spherical polynomials}

\author{Feng Dai  \qquad  Jiashu Ran}

\date{}
\begin{document}
\newcommand{\Addresses}{{
  \bigskip
  \footnotesize

  Feng Dai, \textsc{ Department of Mathematical and Statistical Sciences\\
University of Alberta\\ Edmonton, Alberta T6G 2G1, Canada\\
E-mail:} \texttt{fdai@ualberta.ca }

\medskip

 Jiashu Ran, \textsc{ Department of Mathematical and Statistical Sciences\\
University of Alberta\\ Edmonton, Alberta T6G 2G1, Canada\\
E-mail:} \texttt{jran@ualberta.ca }
}}
\maketitle

\begin{abstract}
For odd $d\ge3$, we construct a real orthonormal basis of
the spherical harmonics of degree $N$ on $\sph^d$ with supremum norms
bounded independently of $N$. For even $d\ge2$, we obtain
the same bound for a real orthonormal basis of the direct sum of the
harmonic spaces of degrees $N$ and $N+2$.
{In particular, this gives uniformly bounded real
orthonormal bases of $\cH_N^2\oplus\cH_{N+2}^2$ on $\sph^2$;
the corresponding single-degree problem is not resolved here.}
On every sphere this gives
a real orthonormal basis of the polynomials of degree at most $n$,
bounded independently of $n$, and a complete uniformly bounded real
orthonormal basis of ${L_{2}}(\sph^d)$ consisting of spherical polynomials.
Both constructions use Gaussian beams on oriented great circles, {with circle-counting estimates in odd dimensions and cancellation
between the two degrees at tangencies in even dimensions.}
\end{abstract}

\begingroup
\par
\endgroup

\section{Introduction}\label{IN}
Let $\sph^d$ denote the unit sphere in $\R^{d+1}$, equipped with surface
measure $\sigma_d$ normalized by $\sigma_d(\sph^d)=1$, and with geodesic
distance $\dist(\bm{x},\bm{y})=\arccos(\bm{x}\cdot \bm{y})$. For $N\ge0$ let $\cH_N^d$
denote the restrictions to $\sph^d$ of the complex homogeneous harmonic
polynomials of degree $N$. Thus $\cH_N^d$ is the complex eigenspace of
$-\Delta_{\sph^d}$ with eigenvalue $N(N+d-1)$. We write $D_N=\dim\cH_N^d$.
All orthonormality is with respect to $\sigma_d$. A real orthonormal basis consists of real-valued functions. It spans
the real-valued part over $\R$ and the whole space over $\C$.

{Our main results are as follows. We begin with
odd-dimensional spheres.}

\begin{theorem}[Odd-dimensional spheres]\label{INT1}
For each fixed odd integer $d\ge3$ there is a constant $C_d$ such that
for every integer $N\ge0$ the space $\cH_N^d$ has a real orthonormal
basis $\{Y_{N,j}\}_{j=1}^{D_N}$ satisfying
\[
        \max_{1\le j\le D_N}\norm{Y_{N,j}}_{{L_{\infty}}(\sph^d)}\le C_d .
\]
\end{theorem}

{In even dimensions, we obtain a corresponding result
by combining two harmonic degrees.}

\begin{theorem}[Even-dimensional spheres]\label{INT2}
For each fixed even integer $d\ge2$ there is a constant $C_d$ such that
for every integer $N\ge0$ the space
$\cE_N^d:=\cH_N^d\oplus\cH_{N+2}^d$ has a real orthonormal basis
$\{F_{N,j}\}_{j=1}^{\mathcal D_N}$ satisfying
\[
        \max_{1\le j\le\mathcal D_N}\norm{F_{N,j}}_{{L_{\infty}}(\sph^d)}
          \le C_d,\qquad \mathcal D_N=D_N+D_{N+2}.
\]
\end{theorem}

On $\sph^2$, the space in Theorem~\ref{INT2} has dimension $4N+6$.
Its basis vectors can have components in both degrees. However, the single-degree
question for $\cH_N^2$, raised by Toth and Zelditch~\cite{TZ}
{(see also~\cite[Problem~1.3]{Han22})}, remains open.

Let $\Pi_n^d$ be the restrictions to $\sph^d$ of complex polynomials in $d+1$
variables of total degree at most $n$. The harmonic decomposition gives
$\Pi_n^d=\bigoplus_{k=0}^n\cH_k^d$ as an orthogonal sum~\cite[Ch.~1]{dx}.

{These results yield uniformly bounded real orthonormal
bases for spherical polynomial spaces on every sphere.}

\begin{corollary}[Spherical polynomials]\label{INC1}
For every $d\ge1$ there is a constant $C_d$ such that each $\Pi_n^d$,
$n\ge0$, has a real orthonormal basis $\mathcal B_n$ with
\[
      \sup_{n\ge0}\ \max_{P\in\mathcal B_n}\norm{P}_{{L_{\infty}}(\sph^d)}
          \le C_d .
\]
Moreover, ${L_{2}}(\sph^d,\sigma_d)$ has a complete uniformly bounded
orthonormal basis consisting of real spherical polynomials.
\end{corollary}

\begin{proof}
For odd $d\ge3$, take the union of the bases in Theorem~\ref{INT1}
over $0\le k\le n$. For $d=1$ use the constant $1$ and the functions
$\sqrt2\cos(k\theta)$ and $\sqrt2\sin(k\theta)$, $1\le k\le n$.
In both cases the union over all degrees gives the assertion for ${L_{2}}$.

For even $d$, list the degrees $0,\ldots,n$ of each parity in decreasing
order. In each list pair the first degree with the second, the third with
the fourth, and continue in this way. Each pair contributes a summand
$\cH_k^d\oplus\cH_{k+2}^d$ covered by Theorem~\ref{INT2}. If a list
has odd length, its last degree is $0$ or $1$. The constant $1$ spans
$\cH_0^d$, and the functions $\sqrt{d+1}\,x_j$, $1\le j\le d+1$, form
a real orthonormal basis of $\cH_1^d$ by rotation invariance. Thus the
bases of all the summands form a basis of $\Pi_n^d$ with bound
$\max\{C_d,\sqrt{d+1}\}$, independently of $n$.

For the assertion about ${L_{2}}$ in even dimension, fix the degree pairs
$(4j,4j+2)$ and $(4j+1,4j+3)$ for every $j\ge0$. Each degree occurs
exactly once. The union of the bases from Theorem~\ref{INT2} is
orthonormal and spans all spherical polynomials, which are dense in
${L_{2}}(\sph^d,\sigma_d)$.
\end{proof}

In even dimension the pairing for $\Pi_n^d$ may depend on $n$.
{Suppose a uniformly bounded real orthonormal basis of $L_2(\sph^d)$
has initial segments spanning $\Pi_n^d$ for every $n$.
Then the successive blocks form uniformly bounded real orthonormal
bases of $\Pi_n^d\ominus\Pi_{n-1}^d=\cH_n^d$, $n\ge1$. Here and throughout, $X\ominus V$ denotes the orthogonal
complement of $V$ in $X$, for subspaces $V\subseteq X$.}

If one includes the zero-dimensional sphere, the constant function and
$x\mapsto x$ on $\sph^0=\{-1,1\}$ give the assertions directly.

{For an arbitrary orthonormal basis of $\cH_N^d$ the reproducing
kernel gives only the bound $\sqrt{D_N}$, while random
orthonormal bases have supremum norms growing at most like a power of
$\log N$ with high probability~\cite{BL,VK}; see~\cite{Zel17} for
background on supremum norms of eigenfunctions. The question has a long
history in the holomorphic setting. Rudin~\cite{Rudin} asked whether
the homogeneous holomorphic polynomials of degree $N$ on the unit sphere
of $\C^r$ admit orthonormal bases bounded independently of $N$.
Ryll and Wojtaszczyk~\cite{RW} constructed, in each degree, one such
polynomial with supremum norm one and $L_2$ norm bounded below.
Bourgain answered Rudin's question for $r=2$~\cite{Bo85} and
$r=3$~\cite{Bo16}, and it has recently been answered for every
$r$~\cite{gfr,wzz}. Shiffman~\cite{Shiffman} obtained uniformly bounded
orthonormal systems of holomorphic sections of positive line bundles
with cardinality comparable to the dimension.}

{To compare these holomorphic results with
Theorem~\ref{INT1}, let $d=2r-1\ge3$. The holomorphic homogeneous
polynomials of degree $N$ on $\C^r$ restrict to a subspace of
$\cH_N^{2r-1}$ of dimension $\binom{N+r-1}{r-1}$. This subspace
admits uniformly bounded orthonormal bases~\cite{gfr,wzz}, whereas
Theorem~\ref{INT1} concerns the full harmonic space, whose dimension
is of order $N^{2r-2}$.}

{On $\sph^2$, Han~\cite{Han22} constructed spherical harmonics as superpositions of
Gaussian beams whose supremum norms are controlled by the clustering of
the beams near great circles, a mechanism closely related to the
circle-counting estimates used in this paper.}

For polynomial spaces, Marzo and Ortega-Cerd\`a~\cite{MO} constructed,
for every fixed $\varepsilon>0$, uniformly bounded orthonormal systems
of cardinality at least $(1-\varepsilon)\dim\Pi_n^d$.
{Uniformly bounded orthonormal bases of polynomials that do not
respect the degree structure can sometimes be produced by the abstract
methods of Olevskii~\cite{Olevskii} and Ovsepian and
Pe{\l}czy\'nski~\cite{OP}; see the discussion in~\cite{gfr}.}
{A complete uniformly bounded orthonormal basis of $L_2(\sph^d)$ 
consisting of polynomials need not respect the subspaces $\Pi_n^d$. 
Its existence therefore does not directly provide uniformly bounded 
orthonormal bases of these finite-dimensional spaces. Corollary~\ref{INC1} 
provides both conclusions. In addition, each element of the bases
constructed there lies in a single space $\cH_k^d$ or in a sum
$\cH_k^d\oplus\cH_{k+2}^d$.}

For the individual harmonic spaces, He, Wang, Zhang and Zhu~\cite{HWZZ}
have recently obtained uniformly bounded real orthonormal bases for all $d\ge3$.
Their theorem also yields the conclusion of Theorem~\ref{INT2} for
even $d\ge4$ by taking the union of two bases.
{Our results were obtained independently of~\cite{HWZZ}. The main
constructions of this paper arose in October 2026 from interactive
sessions with ChatGPT~6 Astra (OpenAI), as part of the authors'
long-term project on the single-degree problem on~$\sph^2$.
The case $d=2$ is the most difficult case of the problem. It lies outside the
dimensional range of~\cite{HWZZ}, and the single-degree problem
for~$\cH_N^2$ remains open. To our knowledge, Theorem~\ref{INT2} for
$d=2$ and its consequence for~$\Pi_n^2$ in Corollary~\ref{INC1} are new.
}

{Our approach combines local cosine constructions with
geometric estimates for families of great circles. In odd dimensions,
we count circles meeting spherical balls and use these estimates to
group localized orthonormal harmonics and mix them by real orthogonal
transformations, obtaining a uniform supremum norm bound. In even
dimensions, combining degrees $N$ and $N+2$ produces factors that
vanish at tangencies. The resulting weighted incidence estimates
replace the circle-counting estimates used in odd dimensions.}

{For later use, we record the dimension formula.
For every $d\ge2$, writing $s=d-1$ and $D=D_N$, we have}
\begin{equation}\label{IN1}
 D=\frac{(2N+s)(N+s-1)!}{s!\,N!}
   =\frac{2}{s!}N^s\bigl(1+O_d(N^{-1})\bigr).
\end{equation}
The asymptotic formula is for $N\to\infty$. 

If $(Y_j)$ is any real
orthonormal basis, the reproducing kernel is
$Z_N(\bm{x},\bm{y})=\sum_{j=1}^D Y_j(\bm{x})Y_j(\bm{y})$. Its diagonal is constant by
rotation invariance and equals $D$ by integration. In particular,
$\norm f_\infty\le\sqrt D\,\norm f_2$ on $\cH_N^d$.
We use this for the finitely many small
degrees, including $N=0$. For the dimension and zonal harmonic formulas
see~\cite[Ch.~1]{dx} {and~\cite[Ch.~IV]{SW}}.

{The proof of Theorem~\ref{INT1} proceeds as follows.}
Section~\ref{TS} equips the space of oriented
great circles $\cP$ with a rotation-invariant metric and probability
measure, and constructs a measurable choice of frame over each circle.
Section~\ref{GC} introduces local graph charts on $\cP$,
establishes uniform coordinate and metric comparisons, and computes the
invariant measure in graph coordinates. Section~\ref{GB} studies
Gaussian beams and their overlaps via angular integration by parts, and
constructs an isometric transform on $\cP$ giving an exact resolution
of the identity. In Section~\ref{BC} we introduce
symplectic and block coordinates on the graph matrices. These
coordinates both control when a family of circles meets a spherical
ball and govern the phase of the local Gaussian kernel.
Section~\ref{GM} compares nearby beams on a small coordinate
cube with translated and modulated Gaussians, and
Sections~\ref{LC}--\ref{LH} use this model together with
smooth local cosines to construct real orthonormal harmonics localized
near finitely many circles. For their complex span $V$ and
$E=\cH_N^d\ominus V$ we obtain
\begin{equation}\label{IN2}
       \sup_{\bm{x}\in\sph^d}K_E(\bm{x})\le C_d D N^{-1/[32(d+1)]},
       \qquad K_E(\bm{x})=\sum_{j=1}^{\dim E}|\psi_j(\bm{x})|^2 ,
\end{equation}
where $(\psi_j)$ is any orthonormal basis of $E$. Section~\ref{BR}
uses the count of circles to form a bounded basis of $V$ and
\eqref{IN2} to complete it.

{Section~\ref{TH} develops the weighted incidence and
boundary estimates needed in even dimensions, constructs the paired-degree
wave packets, and completes the proof of Theorem~\ref{INT2}.}

{Throughout the paper, we use the following notation
and conventions.} Complex inner products are linear in the first argument. In particular,
$\ip{f}{g}_{{L_{2}}(\mu)}=\int f\,\overline{g}\dd\mu$.
On real matrices $|A|=\norm A_{\Fr}$ denotes the Frobenius norm.
Constants may depend on $d$, on the fixed coordinate boxes and windows,
and, in a decay estimate, on the order of decay. They are independent of
$N$ and of the point of the sphere. We write $A\asymp B$ when
$cB\le A\le CB$ with constants of this kind.
{We write $R_N=O(N^{-\infty})$ if, for every $M>0$,
$|R_N|\le C_M N^{-M}$ for all sufficiently large $N$, uniformly in
the other variables and indices under consideration.}

\section{Two-frames and the space of oriented great circles}\label{TS}

{This section describes oriented great circles by orthonormal two-frames.
We equip their space $\cP$ with a metric $\rho$ and a probability measure
$\mu$, both invariant under rotations. We also construct a Borel choice
of frame over each circle and prove the fiber-integration formula used
later for Gaussian beams.}

\subsection{Two-frames and the invariant measure}\label{TSSub1}

Let
\[
 V_2^d:=\Bl\{(\bm{v}_1,\bm{v}_2)\in\SS^d\times\SS^d:\  \bm{v}_1\cdot \bm{v}_2=0\Br\}
\]
  denote the compact set of ordered orthonormal pairs in $\R^{d+1}$. This is the real Stiefel manifold of two-frames \cite[Sec.~2.2]{EAS}.
Let $\bm{e}_1,\ldots,\bm{e}_{d+1}$ be the standard orthonormal basis of $\R^{d+1}$
and  $\operatorname{SO}(d+1)$  the group of rotations of
$\R^{d+1}$. Define the surjective  mapping $\pi_0:\operatorname{SO}(d+1)\longrightarrow V_2^d$ by
\[
  \pi_0(R)=R(\bm{e}_1, \bm{e}_2)=(R\bm{e}_1,R\bm{e}_2),\    \ R\in \SO(d+1).
\]
Here and elsewhere in the paper, we identify $\eta=(\bm{v}_1, \bm{v}_2)\in V_2^d$ with the $(d+1)\times 2$ matrix
$[\bm{v}_1,\bm{v}_2]$, and write
$R\eta=(R\bm{v}_1,R\bm{v}_2)$ for $R\in\operatorname{SO}(d+1)$.

Let $\dd R$ be the normalized Haar measure on $\operatorname{SO}(d+1)$.
We define the Borel probability measure $\nu$ on $V_2^d$ as its pushforward
under $\pi_0$. Namely, for $F\in {L_{1}}(V_2^d,\nu)$,
\[
 \int_{V_2^d}F(\eta)\dd\nu(\eta)
   =\int_{\operatorname{SO}(d+1)}F(\pi_0(R))\dd R.
\]
Left invariance of Haar measure gives
\begin{equation}\label{TS1}
 \int_{V_2^d}F(\eta)\dd\nu(\eta)
   =\int_{V_2^d}F(R\eta)\dd\nu(\eta),\qquad
 R\in\operatorname{SO}(d+1),
\end{equation}
whereas by right invariance of Haar measure,
\begin{equation}\label{TS2}
 \int_{V_2^d}F(\eta)\dd\nu(\eta)
   =\int_{\operatorname{SO}(d+1)}F(R\eta_0)\dd R,\qquad
 \eta_0\in V_2^d.
\end{equation}

\subsection{Oriented great circles and changes of frame}\label{TSSub2}

For  $\eta=(\bm{v}_1,\bm{v}_2)\in V_2^d$, define
\[
 \bm{\gamma}_\eta(t):=\bm{v}_1\cos t+\bm{v}_2\sin t,\qquad t\in\R.
\]
The curve $\bm{\ga}_\eta$ is a unit-speed parametrization of a great circle on $\SS^d$.
Its initial point and velocity are given by
\[
 \bm{\ga}_\eta(0)=\bm{v}_1\  \ \text{ and }\  \ \bm{\ga}_\eta'(0)=\bm{v}_2.
\]
The definition also gives $\bm{\gamma}_{R\eta}(t)=R\bm{\gamma}_\eta(t)$ for $R\in\SO(d+1)$ and $\eta\in V_2^d$.

For $\eta=(\bm{v}_1,\bm{v}_2)\in V_2^d$ and $\theta\in\R$, define
\[
 {\tau_\ta}\eta \equiv \eta_\theta:
 =\bigl(\bm{v}_1\cos\theta-\bm{v}_2\sin\theta,\,
         \bm{v}_1\sin\theta+\bm{v}_2\cos\theta\bigr).
\]
If $\eta=\pi_0(R)$ with $R\in\SO(d+1)$, then
\begin{align*}
  {\tau_\ta} \eta
   &=R(h_\theta \bm{e}_1,h_\theta \bm{e}_2)=\pi_0(Rh_\theta),
 \end{align*}
 where
\[
 h_\theta=\begin{pmatrix}
  \cos\theta&\sin\theta&0\\
  -\sin\theta&\cos\theta&0\\
  0&0&I_{d-1}
 \end{pmatrix}.
\]
Since $h_\theta\in\SO(d+1)$, right invariance of Haar measure shows that ${\tau_\ta}$ preserves $\nu$. Thus
\[ \int_{V_2^d} F(\eta) d\nu(\eta) =\int_{V_2^d} F({\tau_\ta} \eta) d\nu(\eta),\    \  \ta\in \RR,\   \ F\in {L_{1}}(V_2^d,\nu).\]
The addition formulas for sine and cosine give
\[ {\tau_{\ta_1+\ta_2}=\tau_{\ta_1} \tau_{\ta_2}}, \   \ \ta_1, \ta_2\in \RR.\]
The corresponding parametrizations satisfy
\[ \bm{\ga}_{\eta_\ta} (t) =\bm{\ga}_{\eta}(t-\ta),\  \   t, \ta\in \RR,\  \ \eta\in V_2^d.\]
In particular,
\[\bm{\ga}_{\eta_\ta}(0)= \bm{\ga}_\eta(-\ta)\   \   \ \text{and}\  \  \bm{\ga}_{\eta_\ta}'(0)  =\bm{\ga}_\eta'(-\ta).\]
Finally, if $\eta=(\bm{v}_1, \bm{v}_2)\in V_2^d$ and $\eta_\ta=(\bm{u}_1, \bm{u}_2)$ for some $\ta\in\RR$, then
\beq\label{TS3}
\bm{u}_1+i\bm{u}_2 =(\bm{v}_1+i\bm{v}_2) e^{i\ta},\   \ \text{and}\  \ e^{-i\ta} =\bm{u}_1\cdot \bm{v}_1 +i \bm{u}_1\cdot \bm{v}_2.
\enq

We identify two parametrizations $\bm{\ga}_\eta$ and $\bm{\ga}_{\eta'}$ if they differ by a translation of the parameter. By the preceding identities,
\[ \bm{\ga}_{\eta}\sim \bm{\ga}_{\eta'}\iff \eta'=\eta_\ta\  \ \text{for some $\ta\in \RR$}.\]
Writing $[\bm{\gamma}_\eta]$ for the resulting equivalence class, we define the space of
oriented great circles by
\[
 \mathcal P:=\Bl\{[\bm{\gamma}_\eta]:\eta\in V_2^d\Br\},\]
 and the corresponding mapping ${\pi_1}:V_2^d\longrightarrow\mathcal P$ by
 $
 {\pi_1}(\eta)=[\bm{\gamma}_\eta]$ for $\eta\in V_2^d$.
Thus an element of $\cP$ specifies a great circle and its direction of traversal.

 For $P={\pi_1}(\eta)$, the set of all frames representing $P$ is therefore
\[
 {\pi_1^{-1}}(P)=\Bl\{\eta_\theta:0\le\theta<2\pi\Br\}.
\]
We call an element {of} $\pi_1^{-1}(P)$ a frame over $P\in\cP$.
We write $\gamma_P:=\big\{\bm{\gamma}_\eta(t):0\le t<2\pi\big\}$ for the set of points
on the circle and $L_P=\operatorname{span}\{\bm{v}_1,\bm{v}_2\}$ for its plane.
Both are independent of the choice of $\eta\in{\pi_1^{-1}}(P)$. Since $R\eta_\ta=(R\eta)_\ta$,
the value of ${\pi_1}(R\eta)$ is also independent of this choice. We therefore
define the action of $\SO(d+1)$ on $\cP$ by $$ RP={\pi_1}(R\eta)\   \   \ \text{for $P={\pi_1}(\eta)\in\cP$ with $\eta\in V_2^d$.}$$

\subsection{The metric and orientation reversal}\label{TSSub3}

We now give $\mathcal P$ a metric under which it is compact. For each $P\in\cP$, define
\[
 \mathsf J_P=\bm{v}_2\bm{v}_1^{{\mathsf{T}}}-\bm{v}_1\bm{v}_2^{{\mathsf{T}}}\   \ \text{for any}\  \ \eta=(\bm{v}_1, \bm{v}_2)\in {\pi_1^{-1}}(P).
\]
{Since $\mathsf J_P$ is unchanged when $\eta$ is replaced by
$\tau_\ta\eta$, it depends only on $P$. Thus we obtain a well-defined mapping}
$$\mathsf J:\  \cP\to \RR^{(d+1)\times (d+1)},\   \   \ P\mapsto \mathsf J_P.$$
For every frame $\eta=(\bm{v}_1,\bm{v}_2)\in{\pi_1^{-1}}(P)$, the definition gives
\[
 \mathsf J_P \bm{v}_1=\bm{v}_2,\   \ \mathsf J_P \bm{v}_2=-\bm{v}_1, \    \ \text{and}\  \  \bm{\ga}_{\eta}'(t)= \mathsf J_P[\bm{\ga}_\eta(t)],\  \ \forall t\in\RR.
\]
Thus,  $\JP_P$ sends any $\bm{u}\in\gamma_P$
to the forward unit tangent at $\bm{u}$, and $(\bm{u},\JP_P\bm{u})$ represents
$P$.
Moreover, the range of $\mathsf J_P$  is $L_P$,
and the orthogonal projection $\mathsf E_P$ onto $L_P$ satisfies
\[
 \mathsf E_P=-\mathsf J_P^2=\bm{v}_1\bm{v}_1^{{\mathsf{T}}}+\bm{v}_2\bm{v}_2^{{\mathsf{T}}}.
\]
Next, we claim that the mapping $P\mapsto \mathsf J_P$ is injective.
To see this, let $P,P'\in\cP$ be such that $\mathsf J_P=\mathsf J_{P'}$. Then
\[L_P=L_{P'} =\mathsf J_P (\RR^{d+1}) \  \ \text{and}\  \
\gamma_{P}=\ga_{P'} =L_P\cap\SS^{d}.\]
Let $\eta\in{\pi_1^{-1}}(P)$ and $\eta'\in{\pi_1^{-1}}(P')$. Since the two
parametrizations have the same image, we may choose $\ta\in\RR$ such that
$\bm{\ga}_{\eta'}(0)=\bm{\ga}_\eta(-\ta)$. Applying the common matrix
$\mathsf J_{P'}=\mathsf J_P$ to both sides gives
\[\bm{\ga}_{\eta'}'(0)  =\mathsf J_{P'}\Bl[ \bm{\ga}_{\eta'}(0)\Br]=\mathsf J_P[ \bm{\ga}_{\eta}(-\ta)]=\bm{\ga}_{\eta}'(-\ta).\]
Thus, $\eta'=\eta_\ta$. This shows that
\[P'={\pi_1}(\eta')={\pi_1}(\eta_\ta)={\pi_1}(\eta)=P.\]

For $\eta=(\bm{v}_1,\bm{v}_2)\in V_2^d$, define $\iota\eta=(\bm{v}_1,-\bm{v}_2)$. Then
\[
 \bm{\gamma}_{\iota\eta}(t)=\bm{\gamma}_\eta(-t),\qquad
 \iota(\eta_\theta)=(\iota\eta)_{-\theta},\  \ \text{and}\  \ {\pi_1} (\iota(\eta_\theta))={\pi_1}(\iota\eta).
\]
The last identity allows us to define $\iota:\cP\to\cP$ by
  $$\iota P:={\pi_1}(\iota\eta)\   \ \text{ for each $P={\pi_1}(\eta)\in\cP$ with $\eta\in V_2^d$}.$$
Thus $\iota P$ has the same underlying circle as $P$ and the opposite
direction of traversal. By definition,
$\iota{\pi_1}(\eta)={\pi_1}(\iota\eta)$ for each $\eta\in V_2^d$, and for each $P\in\cP$,  $\iota^2 P=P$
and $\mathsf J_{\iota P}=-\mathsf J_P$.

Now define
\[ \rho(P,Q):=|\JP_P-\JP_Q|,\   \ P, Q\in \cP.\]
{The injectivity of $P\mapsto\JP_P$ shows that $\rho$ is a metric.
This map is an isometry onto
$\{\bm{v}_2\bm{v}_1^\T-\bm{v}_1\bm{v}_2^\T:(\bm{v}_1,\bm{v}_2)\in V_2^d\}$, which is compact
as the continuous image of $V_2^d$. Hence $(\cP,\rho)$ is compact.
Moreover, $\eta\mapsto\JP_{\pi_1(\eta)}$ is continuous, so
$\pi_1:V_2^d\to\cP$ is continuous.}

The following lemma collects some useful properties of the metric $\rho$ on the space $\cP$.
\begin{lemma}\label{TSL1} The following statements hold:
\begin{enumerate}[\rm (i)]
\item The metric $\rho$ is  invariant under rotations  on $\cP$; that is, for  any $R\in \SO(d+1)$,
    \[ \rho(RP, RQ)=\rho(P, Q),\   \   \  \forall P, Q\in\cP.\]
    \item For any $P\in \cP$,
    \[ \rho(P, \iota P)=2\sqrt{2}.\]
    {Moreover, $\iota$ is an isometry:
    $\rho(\iota P,\iota Q)=\rho(P,Q)$ for all $P,Q\in\cP$.}
    \item For any $P, Q\in\cP$, we have
\beq|{\EP_P-\EP_Q}|\leq  2 \rho(P,Q).\label{TS4}\enq
\item For all
$P,Q\in\cP$ and $\bm{x}\in\SS^d$,
\begin{equation}\label{TS5}
 \big|\dist(\bm{x},\gamma_P)-\dist(\bm{x},\gamma_Q)\big|\le \pi \rho(P,Q).
\end{equation}
\end{enumerate}
\end{lemma}
\begin{proof}
(i) Since
$ {\JP_{RP} =R\JP_P} R^\T$, it follows that
\[ \rho(RP, RQ) =|R({\JP_P-\JP_Q}) R^\T|=\rho(P, Q).\]

(ii) Since $\mathsf J_{\iota P}=-\mathsf J_P$, we have
\eq{\rho(P, \iota P)=2|{\JP_P}|=2\sqrt{\tr({\JP_P^\T \JP_P})}=2\sqrt{\tr({\EP_P})}=2\sqrt{2}.
}
{The same identity gives
$\rho(\iota P,\iota Q)=|{-\JP_P}+\JP_Q|=\rho(P,Q)$.}

(iii) For any $P, Q\in\cP$, we have
\[ {\EP_P-\EP_Q=-\JP_P^2 +\JP_Q^2 =\JP_Q(\JP_Q-\JP_P) +(\JP_Q-\JP_P) \JP_P}.\]
{Since $\JP_P^\T\JP_P=\EP_P$, we have
$\|\JP_P\|_{\op}=1$ for every $P\in\cP$. Hence}
\[|{\EP_P-\EP_Q}|\leq \|{\JP_Q}\|_{\op}|{\JP_Q-\JP_P}|+\|{\JP_P}\|_{\op} |{\JP_Q-\JP_P}|\leq 2 \rho(P,Q).\]

(iv) For any $\bm{x}, \bm{y}\in\SS^d $,  we have
\[ \dist(\bm{x}, \ga_P) \leq \dist(\bm{x},\bm{y})+\dist(\bm{y}, \ga_P).\]
It follows that
\beq\label{TS6} \dist(\bm{x}, \ga_P)\leq \dist(\bm{x}, \ga_Q) +\sup_{\bm{y}\in\ga_Q}\dist(\bm{y}, \ga_P).\enq
For any $\bm{y}\in\ga_Q$,
$$ \cos (\dist(\bm{y}, \ga_P))=|{\EP_P} \bm{y}|,$$ hence
\eq{ \sin^2\Bl( \dist(\bm{y}, \ga_P)\Br) =|\bm{y}|^2 -|{\EP_P} \bm{y}|^2=|\bm{y}-{\EP_P} \bm{y}|^2.
}
{Because $0\le\dist(\bm{y},\gamma_P)\le\pi/2$ and
$t\le(\pi/2)\sin t$ on $[0,\pi/2]$, it follows that}
\eq{\sup_{\bm{y}\in\ga_Q}\dist(\bm{y}, \ga_P)&\leq \f \pi 2 \sup_{\bm{y}\in\ga_Q}\sin\Bl(\dist(\bm{y}, \ga_P)\Br) =\f \pi 2 \sup_{\bm{y}\in\ga_Q}|{\EP_Q} \bm{y}-{\EP_P} \bm{y}| \\
&\leq \f \pi 2 |{\EP_P}-{\EP_Q}|\leq \pi \rho(P, Q).
}
Substituting this into \eqref{TS6} {gives}
\[ \dist(\bm{x}, \ga_P) \leq  \dist(\bm{x}, \ga_Q)+\pi \rho(P, Q).\]
Interchanging $P$ and $Q$ then proves \eqref{TS5}.
\end{proof}

\subsection{The invariant measure and integration over frames}\label{TSSub4}

We define the probability measure $\mu$ on $\mathcal P$ as the pushforward of $\nu$ under
${\pi_1}$. Thus, for every bounded Borel function $F$ on $\mathcal P$,
\[
 \int_{\mathcal P}F(P)\dd\mu(P)
 =\int_{V_2^d}F({\pi_1}(\eta))\dd\nu(\eta)
 =\int_{\operatorname{SO}(d+1)}F\bigl({\pi_1}(\pi_0(R))\bigr)\dd R.
\]

\begin{lemma}\label{TSL2} The following statements hold.
\begin{enumerate}[\rm (i)]
\item The measure $\mu$ is invariant under rotations:
\[
 \int_{\mathcal P}F(P)\dd\mu(P)
 =\int_{\mathcal P}F(R_0P)\dd\mu(P),\   \ \forall R_0\in\SO(d+1).
\]
Furthermore, for any fixed $P_0\in\cP$,
$$ \int_{\mathcal P}F(P)\dd\mu(P)= \int_{\operatorname{SO}(d+1)}F(RP_0)\dd R.$$
In both equations,  $F:\cP\to \C$ is an arbitrary  bounded Borel function.
\item The measure $\mu$ is also invariant under the mapping $\iota: \cP\to\cP$.
    \item There exists a Borel measurable mapping $P \mapsto\eta(P)$ from $\cP$ to $V_2^d$ such that
${\eta(P)\in\pi_1^{-1}(P)}$ for every $P\in\cP$.
\item For each fixed  Borel map $P\mapsto\eta(P)$ as given in (iii), and  every $F\in {L_{1}}(V_2^d,\nu)$,
\[
 \int_{V_2^d}F(\eta)\dd\nu(\eta)
 =\int_{\mathcal P}\left [\f 1 {2\pi} \int_0^{2\pi}
       F\bigl(\eta(P)_\theta\bigr)
       \dd\theta\right]\dd\mu(P).
\]
\end{enumerate}
\end{lemma}

\begin{proof} (i) The first equation  in (i) follows directly from the definition and left invariance of Haar measure on $\SO(d+1)$. The second equation can be deduced by applying
\eqref{TS2} to $F\circ{\pi_1}${, choosing any $\eta_0\in\pi_1^{-1}(P_0)$}.

(ii) Note that
\[
 \iota(\pi_0(R))=\pi_0(RS_*),\   \   \text{where}\  \
 S_*=\begin{pmatrix}
  1&&&\\ &-1&&\\ &&-1&\\ &&&I_{d-2}
 \end{pmatrix}\in\operatorname{SO}(d+1).
\]
Thus, right invariance of Haar measure shows that $\iota$ preserves both $\nu$ and $\mu$.

(iii) For each $P\in\cP$, the matrix $\mathsf J_P$ has rank two. We may therefore choose the smallest
index $j\in\{1,\ldots, d+1\}$ such that $\mathsf J_P\bm{e}_j\ne0$, and set
\[
 \bm{u}(P)=\frac{\mathsf J_P\bm{e}_j}{|\mathsf J_P\bm{e}_j|},\qquad
 \bm{v}(P)=\mathsf J_P\bm{u}(P),\qquad \eta(P)=(\bm{u}(P),\bm{v}(P)).
\]
{Since $\bm{u}(P)\in L_P\cap\SS^d$, the frame property of $\JP_P$ gives} $\eta(P)\in V_2^d$ and ${\pi_1}(\eta(P))=P$.

For each $j$, the conditions $\mathsf J_P\bm{e}_i=0$ for $1\le i<j$ and
$\mathsf J_P\bm{e}_j\ne0$ define a Borel set, since $P\mapsto\mathsf J_P$ is
continuous. These sets form a finite partition of $\cP$. On each set the
index $j$ is fixed and the formula for $\eta(P)$ is continuous.
Hence $P\mapsto\eta(P)$ is Borel measurable.

(iv) {We first prove the formula for bounded Borel functions $F$.}
Since $V_2^d$ and $\mathcal P$ are compact metric spaces, the disintegration
theorem \cite[Theorem~5.3.1]{AGS} applies to ${\pi_1}:V_2^d\to\mathcal P$ and
the measure $\nu$. It gives a measurable family of Borel probability
measures $\{\nu_P\}_{P\in\mathcal P}$ on $V_2^d$ such that for $\mu$-almost every
$P$, the measure $\nu_P$ is supported on ${\pi_1^{-1}}(P)$. Moreover,
\beq\label{TS7}
 \int_{V_2^d}F(\eta) \nu(\dd\eta)
 =\int_{\mathcal P}\left(\int_{{\pi_1^{-1}}(P)}F(\eta)\nu_P(\dd\eta) \right)\mu(\dd P).
\enq
Applying \eqref{TS7} to $\eta\mapsto F({\tau_\ta}\eta)$ and using the
invariance of $\nu$ under ${\tau_\ta}$, we obtain
\eq{ \int_{V_2^d}F(\eta) \nu(\dd\eta)
 =\int_{\mathcal P}\left(\int_{{\pi_1^{-1}}(P)}F({\tau_\ta} \eta)\nu_P(\dd\eta) \right)\mu(\dd P),\  \ \forall \ta\in\RR.
}
 We may therefore average over
$0\le\ta\le2\pi$ and apply Fubini's theorem to obtain
\beq \int_{V_2^d}F(\eta) \nu(\dd\eta)
 =\int_{\mathcal P}\int_{{\pi_1^{-1}}(P)}   \Bl[\f 1 {2\pi}\int_0^{2\pi} F({\tau_\ta} \eta)\, d\ta\Br]\, \nu_P(\dd\eta) \,  \mu(\dd P).\label{TS8}
\enq

{The average over $\ta$ is independent of the frame in the fiber.
Indeed, fix $\eta\in\pi_1^{-1}(P)$. Any other frame over $P$ has
the form $\eta_t$ for some $t\in\R$. The group law for $\tau$ and
its $2\pi$-periodicity give}
\eq{\f 1 {2\pi}\int_0^{2\pi} F({\tau_\ta} (\eta_t))\, d\ta&=\f 1 {2\pi}\int_0^{2\pi} F({\tau_{\ta+t}}\eta)\, d\ta=\f 1 {2\pi}\int_0^{2\pi} F({\tau_\ta} \eta)\, d\ta,
}
proving  the claim.

Since $\eta(P)\in {\pi_1^{-1}}(P)$, for each such $P$ and every $\eta\in{\pi_1^{-1}}(P)$ we have
\[ \f 1 {2\pi}\int_0^{2\pi} F({\tau_\ta} \eta)\, d\ta=\f 1 {2\pi}\int_0^{2\pi} F({\tau_\ta} \eta(P))\, d\ta.\]
Substituting this into \eqref{TS8} and using the fact that $\nu_P$ is a {probability} measure on ${\pi_1^{-1}}(P)$ for $\mu$-almost every $P$, we obtain
\eq{\int_{V_2^d}F(\eta) \nu(\dd\eta)
 &=\int_{\mathcal P}\int_{{\pi_1^{-1}}(P)}   \Bl[\f 1 {2\pi}\int_0^{2\pi} F((\eta(P))_\ta)\, d\ta\Br]\, \nu_P(\dd\eta) \,  \mu(\dd P)\\
 &=\int_{\mathcal P}   \Bl[\f 1 {2\pi}\int_0^{2\pi} F((\eta(P))_\ta)\, d\ta\Br] \,  \mu(\dd P).
}
{Finally, monotone convergence extends the identity to nonnegative
Borel functions. Applying it to $|F|$ and then to the positive and
negative parts of $\operatorname{Re}F$ and $\operatorname{Im}F$ proves
(iv) for every $F\in {L_{1}}(V_2^d,\nu)$, with absolutely convergent inner
integrals for $\mu$-almost every $P$.}
\end{proof}

\section{Graph charts and the invariant measure}\label{GC}

In this section, we construct local graph charts on $\cP$, establish
uniform metric and overlap comparisons, and compute the invariant
measure $\mu$ in these coordinates.
{For odd $d\ge3$, set $\ld=(d-1)/2$, so that $s=d-1=2\ld$.}
Recall that $|\cdot|$ denotes the Frobenius norm on real matrices. Throughout this
section, we fix $P_0:=\pi_1(\bm{e}_1,\bm{e}_2)\in\cP$ and denote by
$J_2:=\begin{pmatrix}0&-1\\1&0\end{pmatrix}$ the upper-left $2\times 2$
block of $\JP_{P_0}$.

We begin by recalling a standard linear-algebraic construction. Let
$A=[\bm{v}_1,\ldots,\bm{v}_m]\in\R^{n\times m}$ have $\rank(A)=m$, where
$\bm{v}_j=A\bm{e}_j\in\R^n$ denotes the $j$-th column of $A$. Then
$(\bm{v}_1,\ldots,\bm{v}_m)$ is an ordered basis of the range $X_m:=A(\R^m)$, and
it is orthonormal if and only if $A^\T A=I_m$, in which case $AA^\T$ is
the orthogonal projection onto $X_m$. In general, since $\rank(A)=m$,
the matrix $A^\T A$ is positive definite, so we may set
$B:=A(A^\T A)^{-1/2}$. Then $B(\R^m)=X_m$ and
\[
 B^\T B=(A^\T A)^{-1/2}A^\T A(A^\T A)^{-1/2}=I_m.
\]
Hence the columns of $B$ form an orthonormal basis of $X_m$, and since
$\det\bigl((A^\T A)^{-1/2}\bigr)>0$, the ordered bases
$(B\bm{e}_1,\ldots,B\bm{e}_m)$ and $(A\bm{e}_1,\ldots,A\bm{e}_m)$ have the same orientation.

\begin{defn}\label{GCD1}
For $T\in\R^{s\times 2}$, set
\[
 M_T:=\begin{bmatrix}I_2\\ T\end{bmatrix},\qquad
 B_T:=(I_2+T^\T T)^{-1/2},\qquad
 F_T:=M_TB_T,
\]
and define
\[
 P_T:=\pi_1(F_T\bm{e}_1,F_T\bm{e}_2).
\]
\end{defn}

Since $\rank(M_T)=2$ and $M_T^\T M_T=I_2+T^\T T$, we have
$B_T=(M_T^\T M_T)^{-1/2}$ and $F_T=M_T(M_T^\T M_T)^{-1/2}$. By the
preceding observation, $(F_T\bm{e}_1,F_T\bm{e}_2)\in V_2^d$, so $P_T\in\cP$ is
well defined for every $T\in\R^{s\times 2}$. Furthermore,
$L_{P_T}=\sp\{M_T\bm{e}_1,M_T\bm{e}_2\}$ is the graph of the linear map
$\bm{y}\in\R^2\mapsto T\bm{y}\in\R^s$, namely
\[
 L_{P_T}=\bigl\{(\bm{y},T\bm{y})\in\R^2\times\R^s : \bm{y}\in\R^2\bigr\},
\]
and the ordered basis $(M_T\bm{e}_1,M_T\bm{e}_2)$ defines the orientation of $P_T$.

For each $P\in\cP$ and $r>0$, define the open ball
$B_\rho(P,r):=\{Q\in\cP:\rho(P,Q)<r\}$.

\begin{lemma}\label{GCL1}
The following statements hold.
\begin{enumerate}[\rm (i)]
\item For every $T\in\R^{s\times 2}$,
\beq\label{GC1}
 \EP_{P_T}=F_TF_T^\T,\qquad
 \JP_{P_T}=F_TJ_2F_T^\T=(\det B_T)\,M_TJ_2M_T^\T.
\enq
\item The image of the graph map $\Phi:T\mapsto P_T$ is
\[
 \{P_T:T\in\R^{s\times 2}\}
 =\{P\in\cP:\bm{e}_2^\T\JP_P\bm{e}_1>0\}
 =B_\rho(P_0,2).
\]
This is a nonempty proper open subset of $\cP$ satisfying
\[
 \iota\bigl(B_\rho(P_0,2)\bigr)\cap B_\rho(P_0,2)=\varnothing.
\]
\item The map $\Phi:\R^{s\times 2}\to B_\rho(P_0,2)$ defined by $\Phi(T):=P_T$ is a homeomorphism satisfying $\Phi(0)=P_0$, and for every $P\in B_\rho(P_0,2)$,
\beq\label{GC2}
 |\Phi^{-1}(P)|\le\frac{\sqrt{2}\,\rho(P,P_0)}{2-\rho(P,P_0)}.
\enq
\item Let $r_0=2(\sqrt{2}-1)$. Then
\[ B_\rho(P_0, r_0)\subset \Bl\{ P_T:\  \ T\in \R^{s\times 2},\  \   |T|\leq 1\Br\} \subset B_\rho(P_0, \sqrt{2}).\]
\end{enumerate}
\end{lemma}

\begin{proof}
\textup{(i)}
Write $F_T=[\bm{u}_1,\bm{u}_2]$. Since $(\bm{u}_1,\bm{u}_2)$ is a frame over $P_T$, we have
\begin{align*}
 \EP_{P_T}&=\bm{u}_1\bm{u}_1^\T+\bm{u}_2\bm{u}_2^\T=F_TF_T^\T,\   \    \
 \JP_{P_T}=\bm{u}_2\bm{u}_1^\T-\bm{u}_1\bm{u}_2^\T=F_TJ_2F_T^\T.
\end{align*}
For every $2\times2$ matrix $B$, direct multiplication gives
$BJ_2B^\T=(\det B)J_2$. Using $F_T=M_TB_T$, we therefore obtain
\[
 \JP_{P_T}=M_T(B_TJ_2B_T^\T)M_T^\T
 =(\det B_T)M_TJ_2M_T^\T.
\]

\textup{(ii)} Set $\mathcal U:=\{P_T:T\in\R^{s\times2}\}$ and define $a(P):=\bm{e}_2^\T\JP_P\bm{e}_1$ for $P\in\cP$. First, we show that $\cU=\{P:\  \ a(P)>0\}$.
 Since the upper $2\times 2$ block of $M_T$ is $I_2$, part~\textup{(i)} gives
\beq\label{GC3}
 a(P_T)=\det B_T=\frac{1}{\sqrt{\det(I_2+T^\T T)}}>0.
\enq
 Conversely, suppose that $P\in\cP$ satisfies $a(P)>0$. Choose a frame $\eta=[\bm{v}_1,\bm{v}_2]\in\pi_1^{-1}(P)$. Then
 \[ a(P) =\bm{e}_2^{\T} ( \bm{v}_2 \bm{v}_1^{\T} -\bm{v}_1\bm{v}_2^{\T}) \bm{e}_1 =\det (A)>0,\]
 where $A=\begin{bmatrix}
            \bm{v}_1\cdot \bm{e}_1 & \bm{v}_2\cdot \bm{e}_1 \\
            \bm{v}_1\cdot \bm{e}_2 & \bm{v}_2\cdot \bm{e}_2
          \end{bmatrix}$. Write
 $\eta=\begin{bmatrix}A\\ C\end{bmatrix}\in\pi_1^{-1}(P)$, where $C\in\R^{s\times 2}$. Since the matrix $A$ is invertible, we have
 \[ L_P=\Bl\{ \eta \bm{y}=(A\bm{y}, C\bm{y}):\   \ \bm{y}\in \RR^2\Br\} =\Bl\{ (\bm{y}, CA^{-1} \bm{y}):\  \ \bm{y}\in \R^2\Br\}.\]
 Set $T:=CA^{-1}\in\R^{s\times 2}$. Then $M_T=\eta A^{-1}$ and $F_T=M_TB_T=\eta A^{-1} B_T$. Since both $\eta$ and $F_T$ have orthonormal columns, we have
\[I_2=F_T^\T F_T= (A^{-1} B_T)^{\T} \eta^{\T} \eta (A^{-1} B_T)=(A^{-1} B_T)^{\T}(A^{-1} B_T).\]
Since $\det (A^{-1} B_T)=(\det(A))^{-1} \det (B_T)>0$, it follows that $A^{-1} B_T\in\SO(2)$. Thus, there exists $\ta\in \R$ such that
$A^{-1} B_T=\begin{pmatrix}\cos\theta&\sin\theta\\-\sin\theta&\cos\theta
\end{pmatrix}$. It follows that $F_T=\eta A^{-1} B_T=\tau_\theta\eta\in\pi_1^{-1}(P)$, and therefore $P=\pi_1(F_T)=P_T\in\mathcal U$. This establishes $\cU=\{P:\  \ a(P)>0\}$.

To identify this set as a metric ball, note that for every $P\in\cP$,
\[
 |\JP_P|^2=|\JP_{P_0}|^2=2,\qquad
 \tr(\JP_P^\T\JP_{P_0})=2\bm{e}_2^\T\JP_P\bm{e}_1=2a(P).
\]
Consequently,
\[
 \rho(P,P_0)^2=|\JP_P-\JP_{P_0}|^2=4-4a(P),
\]
or equivalently,
\beq\label{GC4}
 a(P)=1-\frac{\rho(P,P_0)^2}{4}.
\enq
It follows that $\mathcal U=a^{-1}((0,\infty))=B_\rho(P_0,2)$.
Moreover, $\JP_{\iota P}=-\JP_P$ implies $a(\iota P)=-a(P)$, so
\[
 \iota(\mathcal U)=\{P\in\cP:a(P)<0\},\qquad
 \iota(\mathcal U)\cap\mathcal U=\varnothing.
\]
Finally, $P_0\in\mathcal U$ and $\iota P_0\notin\mathcal U$.
Together with the openness proved above, this establishes~\textup{(ii)}.

\textup{(iii)} Clearly $\Phi(0)=P_0$. Part~\textup{(i)} gives
\[
 \JP_{P_T}=\frac{M_TJ_2M_T^\T}{\sqrt{\det(I_2+T^\T T)}}.
\]
Since $\det(I_2+T^\T T)\ge 1$, the map $T\mapsto\JP_{P_T}$ is continuous on $\R^{s\times 2}$, and by the definition of $\rho$, so is $\Phi$.
By~\textup{(ii)}, the image of $\Phi$ is $\mathcal U=B_\rho(P_0,2)$.
To check injectivity, suppose $P_T=P_S$. Then
\[
 \{(\bm{y},T\bm{y}):\bm{y}\in\R^2\}=L_{P_T}=L_{P_S}=\{(\bm{y},S\bm{y}):\bm{y}\in\R^2\},
\]
which implies $T=S$.

Next, we prove that $\Phi^{-1}$ is continuous. Write the orthogonal projection $\EP_P$ in block form:
\[
 \EP_P=\begin{pmatrix}
  E_{11}(P)&E_{12}(P)\\
  E_{21}(P)&E_{22}(P)
 \end{pmatrix},\qquad\text{where}\  \
 E_{11}(P)\in\R^{2\times 2},\quad E_{21}(P)\in\R^{s\times 2}.
\]
For $P=P_T\in\mathcal U$, part~\textup{(i)} gives
\[
 \EP_{P_T}=F_TF_T^\T=M_TB_T^2M_T^\T
 =\begin{pmatrix}
  B_T^2&B_T^2T^\T\\
  TB_T^2&TB_T^2T^\T
 \end{pmatrix},
\]
so $E_{11}(P)=B_T^2=(I_2+T^\T T)^{-1}$ and $E_{21}(P)=TB_T^2$. In particular, $E_{11}(P)$ is invertible for every $P\in\mathcal U$, and
\[
 \Phi^{-1}(P)=E_{21}(P)E_{11}(P)^{-1},\qquad P\in\mathcal U.
\]
By \eqref{TS4}, the map $P\mapsto\EP_P$ is continuous on $\cP$, so $E_{11}$ and $E_{21}$ are continuous on $\mathcal U$. Since the inverse of any invertible $2\times 2$ matrix $M=\begin{pmatrix}m_{11}&m_{12}\\ m_{21}&m_{22}\end{pmatrix}$ is given by
\[
 M^{-1}=\frac{1}{m_{11}m_{22}-m_{12}m_{21}}
 \begin{pmatrix}m_{22}&-m_{12}\\ -m_{21}&m_{11}\end{pmatrix},
\]
whose entries depend continuously on those of $M$, the map $P\mapsto E_{11}(P)^{-1}$ is continuous on $\mathcal U$. Consequently, $\Phi^{-1}$ is continuous on $\mathcal U$, and $\Phi:\R^{s\times 2}\to\mathcal U$ is a homeomorphism.

It remains to prove the estimate \eqref{GC2}. Let $P\in B_\rho(P_0,2)$, set
$r:=\rho(P,P_0)<2$, and write $T=\Phi^{-1}(P)$.
By \eqref{GC3}, $a(P)=\det B_T$. Since $T^\T T$ is a positive
semidefinite $2\times2$ matrix,
\[
 a(P)^{-2}=\det(I_2+T^\T T)
 =1+\tr(T^\T T)+\det(T^\T T)\ge1+|T|^2.
\]
Using \eqref{GC4}, we obtain
\[
 |\Phi^{-1}(P)|\le\sqrt{a(P)^{-2}-1}
 =\frac{r\sqrt{8-r^2}}{(2-r)(2+r)}
 \le\frac{\sqrt2\,r}{2-r}.
\]
This proves~\textup{(iii)}.

\begingroup
\textup{(iv)} If $P\in B_\rho(P_0,r_0)$, then $r:=\rho(P,P_0)<r_0=2(\sqrt{2}-1)$, so \eqref{GC2} gives
\[
 |\Phi^{-1}(P)|\le\frac{\sqrt{2}\,r}{2-r}
 <\frac{\sqrt{2}\,r_0}{2-r_0}
 =\frac{2\sqrt{2}(\sqrt{2}-1)}{2(2-\sqrt{2})}=1,
\]
which proves the first inclusion. Conversely, suppose $T\in\R^{s\times 2}$ satisfies $|T|\le 1$, and let $\lambda_1,\lambda_2\ge 0$ be the eigenvalues of $T^\T T$. Then $\lambda_1+\lambda_2=\tr(T^\T T)=|T|^2\le 1$, so the arithmetic--geometric mean inequality yields
\[
 \det(I_2+T^\T T)=(1+\lambda_1)(1+\lambda_2)
 \le\Bigl(1+\frac{\lambda_1+\lambda_2}{2}\Bigr)^2
 \le\frac{9}{4}<4.
\]
Combining \eqref{GC3} and \eqref{GC4}, we obtain
\[
 1-\frac{\rho(P_T,P_0)^2}{4}=a(P_T)=\frac{1}{\sqrt{\det(I_2+T^\T T)}}>\frac12,
\]
whence $\rho(P_T,P_0)<\sqrt{2}$. This proves~\textup{(iv)}.
\endgroup
\end{proof}

\begin{rem}\label{GCR1}
The graph chart $T\mapsto P_T$ parametrizes the circles in $B_\rho(P_0,2)$ by the slopes of their planes over the reference plane $L_{P_0}$. Rotating the reference plane by $R\in\SO(d+1)$ yields the rotated graph chart $\Phi_R:\  \ T\mapsto RP_T$, centered at $RP_0$. By Lemma~\ref{GCL1}\,\textup{(ii)}--\textup{(iii)} and the rotation invariance of $\rho$, the map $\Phi_R: \R^{s\times 2}\to B_\rho(R P_0, 2)$ is a homeomorphism, $\Phi_R(0)=R P_0$, $\Phi_R (T)=R\Phi(T)$ and
\[ \Bl|\Phi_R^{-1} (P)\Br|\leq \f {\sqrt{2}\, \rho(P, RP_0)}{2-\rho(P, RP_0)},\    \ \forall P\in B_\rho(RP_0, 2).\]
Furthermore, Lemma~\ref{GCL1}\,\textup{(iv)} and rotation invariance give
\[
 B_\rho(RP_0,r_0)
 \subset\{RP_T:T\in\R^{s\times 2},\ |T|\le 1\}
 \subset B_\rho(RP_0,\sqrt{2}).
\]
Accordingly, the subsequent local arguments restrict to the region $|T|\le 1$, uniformly in the center $RP_0$.
\end{rem}

We also need to compare coordinates on the overlap of two rotated charts, centered at $R_0P_0$ and $R_1P_0$ respectively for some $R_0, R_1\in\SO(d+1)$. To be more precise, assume that $P, Q\in B_\rho(R_0 P_0,r_0)\cap B_\rho(R_1P_0,\sqrt{2})$. We can represent them in the rotated charts $T\mapsto R_0 P_T$ and $T\mapsto R_1 P_T$ as follows:
\[ P=R_0P_{T_0}=R_1P_{ T_1},\    \  Q=R_0P_{S_0}=R_1P_{ S_1}, \]
where $T_i=\Phi_{R_i}^{-1} (P)$ and $S_i= \Phi_{R_i}^{-1} (Q)$ for $i=0,1$. The rotation invariance of $\rho$ gives
\[
 \rho(P, Q)=\rho(P_{T_0}, P_{S_0})=\rho(P_{T_1},P_{S_1}).
\]
We need to compare the corresponding Euclidean coordinate distances $|T_0-S_0|$ and $| T_1- S_1|$ uniformly in $R_0$ and $R_1$.
We have the following lemma.

\begin{lemma}\label{GCL2}
Let $R_0, R_1\in\SO(d+1)$ and $P, Q\in B_\rho(R_0 P_0, 2)\cap B_\rho( R_1 P_0, \sqrt{2})$. Let $T_0, T_1,S_0, S_1\in\R^{s\times 2}$ be such that
\[P=
 R_0P_{T_0}=R_1P_{ T_1}\qquad\text{and}\qquad Q=R_0P_{S_0}=R_1P_{ S_1}.
\]
If $|T_0|,|S_0|\le 1$ (in particular, if $P,Q\in B_\rho(R_0P_0,r_0)$), then
\[
 \frac12|T_0-S_0|\le|T_1-S_1|\le 4|T_0-S_0|.
\]
\end{lemma}

\begin{proof}
\begingroup
Set $R:=R_0^\T R_1\in\SO(d+1)$, $T:=T_0$, $S:=S_0$, $\wt T:=T_1$, and $\wt S:=S_1$. Then $P_T=RP_{\wt T}$ and $P_S=RP_{\wt S}$, and $|T|,|S|\le 1$ (which holds automatically when $P,Q\in B_\rho(R_0P_0,r_0)$ by Lemma~\ref{GCL1}\,\textup{(iv)}). Moreover, rotation invariance gives
\[
 \rho(P_Z,RP_0)=\rho(R_0P_Z,R_1P_0)<\sqrt{2},\qquad Z\in\{T,S\}.
\]
\endgroup
For $Z\in\{T,S\}$, we use $\wt Z$ to denote the corresponding matrix $\wt T$ or $\wt S$. Since $L_{P_Z}=R L_{P_{\wt Z}}$, the columns of $RM_{\wt Z}$ lie in the plane $L_{P_Z}=\{M_Z\bm{y}:\bm{y}\in\R^2\}$. Thus, there exists $L_{\wt Z}\in\R^{2\times 2}$ such that $RM_{\wt Z}=M_ZL_{\wt Z}$. Since $\rank(RM_{\wt Z})=\rank(M_{\wt Z})=2$, the matrix $L_{\wt Z}$ is invertible.

Since $ \begin{bmatrix}-S&I_s\end{bmatrix}M_S=0$,
it follows that
$$\begin{bmatrix}-S&I_s\end{bmatrix}RM_{\wt S}=\begin{bmatrix}-S&I_s\end{bmatrix}M_SL_{\wt S}=0.$$
Thus, using
$\begin{bmatrix}-S&I_s\end{bmatrix}M_T=T-S$, we obtain
\[
 (T-S)L_{\wt T}
 =\begin{bmatrix}-S&I_s\end{bmatrix}M_TL_{\wt T}
 =\begin{bmatrix}-S&I_s\end{bmatrix}R(M_{\wt T}-M_{\wt S})
 =\begin{bmatrix}-S&I_s\end{bmatrix}R\begin{bmatrix}0\\ \wt T-\wt S\end{bmatrix}.
\]
Multiplying on the right by $L_{\wt T}^{-1}$ gives
\beq\label{GC5}
 T-S=\begin{bmatrix}-S&I_s\end{bmatrix}R\begin{bmatrix}0\\ \wt T-\wt S\end{bmatrix}L_{\wt T}^{-1}.
\enq
Since $\begin{bmatrix}-S&I_s\end{bmatrix}\begin{bmatrix}-S&I_s\end{bmatrix}^\T=I_s+SS^\T$, we have
\[
 \left\|\begin{bmatrix}-S&I_s\end{bmatrix}\right\|_{\op}=\sqrt{1+\|S\|_{\op}^2}.
\]
Moreover, since the upper $2\times 2$ block of $M_{\wt T}$ is $I_2$ and $R$ is orthogonal, we obtain, for every $\bm{y}\in\R^2$,
\[
 |L_{\wt T}^{-1}\bm{y}|^2
 \le |M_{\wt T}L_{\wt T}^{-1}\bm{y}|^2
 =|R^\T M_T\bm{y}|^2
 =|M_T\bm{y}|^2
 =|\bm{y}|^2+|T\bm{y}|^2
 \le (1+\|T\|_{\op}^2)|\bm{y}|^2,
\]
implying that $$\|L_{\wt T}^{-1}\|_{\op}\le\sqrt{1+\|T\|_{\op}^2}.$$
It then follows by \eqref{GC5} that
\[
 |T-S|\le \left\|\begin{bmatrix}-S&I_s\end{bmatrix}\right\|_{\op} \|L_{\wt T}^{-1}\|_{\op} |\wt T-\wt S| \le\sqrt{1+\|S\|_{\op}^2}\sqrt{1+\|T\|_{\op}^2}\,|\wt T-\wt S|.
\]
Since $\|T\|_{\op}\le|T|\le 1$ and $\|S\|_{\op}\le|S|\le 1$, this yields $|T-S|\le 2|\wt T-\wt S|$, which implies the stated lower bound.

The preceding argument uses only $R\in\SO(d+1)$ and the relations $P_T=RP_{\wt T}$ and $P_S=RP_{\wt S}$. Applying the same argument to $P_{\wt T}=R^\T P_T$ and $P_{\wt S}=R^\T P_S$ yields
\[
 |\wt T-\wt S|\le\sqrt{1+\|\wt S\|_{\op}^2}\sqrt{1+\|\wt T\|_{\op}^2}\,|T-S|.
\]
By rotation invariance, for $Z\in\{T,S\}$ we have
\[
 \rho(P_{\wt Z},P_0)=\rho(RP_{\wt Z},RP_0)=\rho(P_Z,RP_0)<\sqrt{2}.
\]
The identities \eqref{GC3} and \eqref{GC4} therefore give
\[
 \frac{1}{\sqrt{\det(I_2+\wt Z^\T\wt Z)}}=1-\frac{\rho(P_{\wt Z},P_0)^2}{4}>\frac12.
\]
It follows that
\[
 1+\|\wt Z\|_{\op}^2\le\det(I_2+\wt Z^\T\wt Z)<4,\qquad \forall Z\in\{T,S\}.
\]
Substituting this estimate into the preceding inequality gives $|\wt T-\wt S|\le 4|T-S|$.
\end{proof}
\begin{rem}\label{GCR2} By Lemma \ref{GCL2} and
Lemma \ref{GCL1} (iv),  for any $P, Q\in B_\rho(R_0 P_0, r_0)\cap B_\rho(R_1 P_0,\sqrt{2})$, we have
\beq\label{GC6}
\f 12 \Bl|\Phi_{R_0}^{-1}(P)-\Phi_{R_0}^{-1}(Q)\Br|\leq  \Bl|\Phi_{R_1}^{-1}(P)-\Phi_{R_1}^{-1}(Q)\Br|\leq  4\Bl|\Phi_{R_0}^{-1}(P)-\Phi_{R_0}^{-1}(Q)\Br|.
\enq
\end{rem}
\begin{lemma}\label{GCL3}
For any $T,S\in\R^{s\times 2}$ with $|T|,|S|\le 1$,
\begin{equation}\label{GC7}
 \frac{1}{2\sqrt{2}}\,|T-S|\le\rho(P_T,P_S)\le 2\sqrt{2}\,|T-S|.
\end{equation}
\end{lemma}

\begin{proof}
We first prove the upper estimate in \eqref{GC7}. For each
$Z\in\R^{s\times 2}$, set $A_Z:=M_ZJ_2M_Z^\T$. By \eqref{GC1},
$\JP_{P_Z}=(\det B_Z)\,A_Z$. Since $|\JP_{P_Z}|=\sqrt{2}$ and
$\det B_Z=\bigl(\det(I_2+Z^\T Z)\bigr)^{-1/2}\in(0,1]$, we have
\[
 |A_Z|=\frac{\sqrt{2}}{\det B_Z}\ge\sqrt{2},\qquad
 \JP_{P_Z}=\sqrt{2}\,\frac{A_Z}{|A_Z|}.
\]
For any two nonzero real matrices $U,V$ of the same size, expanding the
Frobenius norm gives
\[
 \left|\frac{U}{|U|}-\frac{V}{|V|}\right|^2
 =2-\frac{2\tr(U^\T V)}{|U|\,|V|}
 =\frac{|U-V|^2-(|U|-|V|)^2}{|U|\,|V|}
 \le\frac{|U-V|^2}{|U|\,|V|}.
\]
Applying this inequality with $U=A_T$ and $V=A_S$, and using
$|A_T|,|A_S|\ge\sqrt{2}$, we obtain
\[
 \rho(P_T,P_S)
 =|\JP_{P_T}-\JP_{P_S}|
 =\sqrt{2}\left|\frac{A_T}{|A_T|}-\frac{A_S}{|A_S|}\right|
 \le\frac{\sqrt{2}\,|A_T-A_S|}{\sqrt{|A_T|\,|A_S|}}
 \le |A_T-A_S|.
\]
Now write
\[
 A_T-A_S=(M_T-M_S)J_2M_T^\T+M_SJ_2(M_T-M_S)^\T.
\]
Since $M_T-M_S=\begin{bmatrix}0\\ T-S\end{bmatrix}$, we have
$|M_T-M_S|=|T-S|$. Moreover, $\|J_2\|_{\op}=1$, and for
$Z\in\{T,S\}$,
\[
 \|M_Z\|_{\op}
 =\sqrt{\|M_Z^\T M_Z\|_{\op}}
 =\sqrt{1+\|Z\|_{\op}^2}
 \le\sqrt{1+|Z|^2}\le\sqrt{2}.
\]
Therefore,
\[
 \rho(P_T,P_S)\le |A_T-A_S|
 \le(\|M_T\|_{\op}+\|M_S\|_{\op})\,\|J_2\|_{\op}\,|M_T-M_S|
 \le 2\sqrt{2}\,|T-S|.
\]

Next, we prove the lower estimate in \eqref{GC7}. If
$\rho(P_T,P_S)\ge 1$, then since $|T|,|S|\le 1$,
\[
 |T-S|\le |T|+|S|\le 2\le 2\rho(P_T,P_S)<2\sqrt{2}\,\rho(P_T,P_S).
\]
Now assume that $\rho(P_T,P_S)<1$, and choose $R\in\SO(d+1)$ such that
$RP_0=P_S$. By Lemma~\ref{GCL1}\,\textup{(ii)}, both $P_T$ and $P_S$
lie in $B_\rho(P_0,2)\cap B_\rho(RP_0,1)\subset B_\rho(P_0,2)\cap B_\rho(RP_0,\sqrt{2})$.
By Lemma~\ref{GCL1}\,\textup{(iii)} and Lemma~\ref{GCL2} (with $R_0=I_{d+1}$ and $R_1=R$), there exist unique matrices
$\wt T,\wt S\in\R^{s\times 2}$ such that $P_T=RP_{\wt T}$,
$P_S=RP_{\wt S}$, and $\frac12|T-S|\le|\wt T-\wt S|$. Since $P_S=RP_0$,
uniqueness implies $\wt S=0$, so $|T-S|\le 2|\wt T|$. By rotation
invariance, $r:=\rho(P_{\wt T},P_0)=\rho(RP_{\wt T},RP_0)=\rho(P_T,P_S)<1$.
Applying \eqref{GC2} therefore yields
\[
 |T-S|\le 2|\wt T|\le\frac{2\sqrt{2}\,r}{2-r}
 \le 2\sqrt{2}\,r=2\sqrt{2}\,\rho(P_T,P_S),
\]
which completes the proof of \eqref{GC7}.
\end{proof}

\begin{rem}\label{GCR3}
Lemma \ref{GCL1} (iv) combined with Lemma \ref{GCL3} gives that for any $P, Q\in B_\rho(P_0, r_0)$,  \beq\label{GC8}
\f 1 {2\sqrt{2}} |\Phi^{-1}(P)-\Phi^{-1}(Q)|\leq \rho(P, Q)\leq
 {2\sqrt{2}} |\Phi^{-1}(P)-\Phi^{-1}(Q)|.
\enq
In general, for $R\in\SO(d+1)$ and  the graph chart $\Phi_R=R\Phi:  T\mapsto RP_T$  centered at $RP_0$, by rotation invariance, we have
 \beq\label{GC9}
\f 1 {2\sqrt{2}} |T-S|\leq \rho(\Phi_R(T), \Phi_R (S))\leq
 {2\sqrt{2}} |T-S|,\     \    \text{whenever}\  \ |T|, |S|\leq 1,
\enq
and
 \beq\label{GC10}
\f 1 {2\sqrt{2}} |\Phi_R^{-1}(P)-\Phi_R^{-1}(Q)|\leq \rho(P, Q)\leq
 {2\sqrt{2}} |\Phi_R^{-1}(P)-\Phi_R^{-1}(Q)|, \   \ \forall P, Q\in B_\rho(RP_0, r_0).
\enq
Thus, the
$2s$ entries of $T$ give local coordinates on $\cP$ in which the
metric $\rho$ is comparable to Euclidean distance.
\end{rem}

We next compute the measure $\mu$ in these coordinates.
Given a real $m\times n$ matrix $A=(a_{ij})_{1\leq i\leq m, 1\leq j\leq n}$, we use the notation $\dd A$ to denote the Lebesgue measure in the $mn$ entries of $A$; namely,
\[ \dd \, A=\prod_{1\leq i\leq m}\prod_{1\leq j\leq n} \dd \, a_{ij}.\]

\begin{lemma}\label{GCL4}
For the mapping $T\mapsto P_T$ from $\RR^{s\times 2}$ to $\cP$, we have
\begin{equation}\label{GC11}
 \dd\mu(P_T)=g(T)\dd T,\qquad   T\in\R^{s\times2},
\end{equation}
where
\begin{equation}\label{GC12}
  g(T)=\frac{s!}{2(2\pi)^s}(\det B_T)^{s+2}\qquad \text{and}\  \  B_T:=(I_2+T^{\T} T)^{-1/2}.
\end{equation}
Namely, for each Borel set $\cA\subset\R^{s\times2}$,
\[
 \mu\bigl(\{P_T:T\in\cA\}\bigr)=\int_{\cA}g(T)\dd T.
\]
\end{lemma}
\begin{proof}
Let $G=(g_{ij})_{1\leq i\leq s+2, 1\leq j\leq 2}$ be an $(s+2)\times 2$ random matrix with iid $N(0,1)$ entries $g_{ij}$. Write
$ G=
[\bm{\xi}^1, \bm{\xi}^2]$, where $\bm{\xi}^i\in\RR^{s+2}$ denotes the $i$-th column of $G$. Then $\bm{\xi}^1$, $\bm{\xi}^2$ are independent $N(0, I_{s+2})$ random vectors, and almost surely, they are linearly independent in $\R^{s+2}$.
Let $P(G)\in\cP$ denote the oriented circle defined by
the ordered basis $(\bm{\xi}^1,\bm{\xi}^2)$. Then for each $R\in\SO(d+1)$, $RP(G)$ is the oriented circle in $\cP$ defined by the ordered pair $[R\bm{\xi}^1, R\bm{\xi}^2]$. Since $RG=[R\bm{\xi}^1, R\bm{\xi}^2]$ and $R\bm{\xi}^1, R\bm{\xi}^2$ are independent $N(0, I_{d+1})$ random vectors, it follows that the random matrix $RG$ has the same distribution as $G$ and
$R P(G)=P(RG)$. Thus, for any bounded Borel measurable function $f:\cP\to\C$,
\[ \EE [ f(RP(G))] = \EE [ f(P(RG))] = \EE [ f(P(G))],\   \ \forall R\in \SO(d+1).\]
Averaging in $R$ with respect to normalized Haar measure on $\SO(d+1)$ and applying Fubini's theorem together with Lemma~\ref{TSL2}\,\textup{(i)} then gives
\[
 \mathbb E [f(P(G))]
 =\int_{\SO(d+1)}\mathbb E [f(RP(G))]\dd R=\mathbb E\left[\int_{\SO(d+1)} f(RP(G))\dd R\right]
 =\int_{\cP}f(P)\dd\mu(P).
\]
This means that $P(G)$ is a random element uniformly distributed on $\cP$ (i.e., $\mu$ is the distribution of $P(G)$).

Next, we write $G=
\begin{bmatrix}
                 A\\
                 C
               \end{bmatrix}$, where
                $A\in \R^{2\times 2}$
and $C\in \R^{s\times 2}$. Then $\det(A)\neq 0$ almost surely, so we may write
\[
 G= M_TA,\  \ \text{where}\   \ T=CA^{-1}\  \   \ \text{and}\ \ M_T:=\begin{bmatrix}I_2\\ T\end{bmatrix}.
\]
Since the ordered columns of $M_T$ give the orientation of $P_T$, it follows that
$P(G)=P_T$ if $\det A>0$ and $P(G)=\iota P_T$ if $\det A<0$.

Now for a Borel set $\cA\subset\R^{s\times2}$, let
$ \wt \cA:=\Bl\{ P_T:\  \ T\in \cA\Br\}.$
By Lemma~\ref{GCL1}\,\textup{(iii)}, $\wt \cA$ is a Borel subset of $\cP$.
We claim that
\beq\label{GC13}
P(G)\in \wt \cA\iff CA^{-1}\in\cA\  \  \   \text{and}\  \  \   \det (A)>0.
\enq
The sufficiency part has already been proven. Conversely, suppose that
$P(G)\in\wt\cA$. Then there exists $S\in\cA$
such that $P(G)=P_S$. Since $L_{P(G)}=L_{P_S}$, and since $L_{P(G)}$ is the graph of $T:=CA^{-1}$, it follows that $T=S$ and $M_T=M_S$.
 Thus,
\[
 [\bm{\xi}^1,\bm{\xi}^2]=G=\begin{bmatrix}I_2\\S\end{bmatrix}A=[M_S \bm{e}_1, M_S \bm{e}_2] A.
\] The ordered basis $(\bm{\xi}^1,\bm{\xi}^2)$
defines the orientation of $P(G)$, and $(M_S \bm{e}_1,M_S \bm{e}_2)$ defines the
orientation of $P_S$. Since $P(G)=P_S$ as oriented circles, the two
bases have the same orientation, which implies $\det A>0$. This proves the claim \eqref{GC13}.

Since $P(G)$ has distribution $\mu$, using \eqref{GC13},
we obtain
\[
 \mu(\wt\cA) =\mathbb P\Bl\{CA^{-1}\in\cA,\ \det A>0\Br\}.
\]
As usual, we identify the random matrices $A$ and $C$ with random vectors in $\RR^4$ and $\RR^{2s}$ respectively. Then $A$ and $C$ are independent,
\[ A\sim N(0, I_4),\qquad\text{and}\qquad C\sim N(0, I_{2s}).\]
It follows that
\[
 \mu(\wt\cA)
 =(2\pi)^{-(s+2)}\int_{\det A>0}\left[
 \int_{\{C:\,CA^{-1}\in\cA\}}
 e^{-(|A|^2+|C|^2)/2}\dd C\right]\dd A.
\]

For each fixed $A$ with $\det A>0$, we perform the change of variables $C=TA$. Write
\[ T=\begin{bmatrix}
       \bm{t}_1^\T\\
       \vdots\\
       \bm{t}_s^\T
     \end{bmatrix}\   \ \text{and}\  \  C=\begin{bmatrix}
       \bm{c}_1^\T\\
       \vdots\\
       \bm{c}_s^\T
     \end{bmatrix}.\]
Since $C^\T=A^\T T^\T$, we have
\[ \begin{bmatrix}
     \bm{c}_1&\cdots&\bm{c}_s
   \end{bmatrix}=\begin{bmatrix}
                   A^\T \bm{t}_1&\cdots & A^\T \bm{t}_s
                 \end{bmatrix};\]
                 Thus, $\bm{c}_k =A^\T \bm{t}_k$ for $k=1,2,\ldots, s$, and
\eq{ dC =\prod_{k=1}^s d\bm{c}_k =|\det A|^s \prod_{k=1}^s d\bm{t}_k=|\det A|^s dT.
}

Moreover, using $|A|^2=\tr(A^{\T}A)$ and $|TA|^2=\tr(A^{\T} T^{\T}T A)$, we have
\[
 |A|^2+|TA|^2=\tr\bigl(A^{\T}(I_2+T^{\T}T)A\bigr)=\tr(A^{\T} B_T^{-2} A)=|B_T^{-1} A|^2.
\]
Thus, Tonelli's theorem gives
\eq{
 \mu(\wt\cA)
 &=\int_{\cA}\left[(2\pi)^{-(s+2)}\int_{\det A>0}
     e^{-|B_T^{-1} A|^2/2}|\det A|^s\dd A\right]\dd T .
}
Since this holds for every Borel set $\cA$, the density function can be expressed as
\[
 g(T)=(2\pi)^{-(s+2)}
 \int_{\det A>0} (\det A)^s
 \exp\left(-\frac12 |B_T^{-1} A|^2\right)\dd A.
\]
Fix any $T\in\R^{s\times2}$. Perform the change of variables $A'=B_T^{-1} A$. Writing $A'=[\bm{a}_1', \bm{a}_2']$ and $A=[\bm{a}_1, \bm{a}_2]$, we have
$\bm{a}_j'=B_T^{-1} \bm{a}_j$ for $j=1,2$. Hence,
\[ dA'=d\bm{a}'_1d\bm{a}'_2=(\det B_T)^{-2} d\bm{a}_1d\bm{a}_2=(\det B_T)^{-2} dA.\]
Moreover, since $\det(A)=\det(A')\det (B_T)$ and $\det(B_T)>0$, we have
\[ \det (A)>0\iff \det (A')>0.\]
Thus,
\[
 g(T)=(\det B_T)^{s+2}(2\pi)^{-(s+2)}
       \int_{\det A'>0}|\det A'|^s e^{-|A'|^2/2}\dd A'.
\]
At $T=0$ we have $B_0=I_2$, so
 \[
 g(0)=(2\pi)^{-(s+2)}
       \int_{\det A'>0}|\det A'|^s e^{-|A'|^2/2}\dd A' .
\]
Note that
\eq{(2\pi)^{s} g(0) =\mathbb E\bigl[|\det A|^s
               \one_{\{\det A>0\}}\bigr]=\mathbb E\bigl[|\det A|^s\one_{\{\det A<0\}}\bigr]
 =\tfrac12\mathbb E|\det A|^s.
}
Thus, we have shown that
\[
 g(T)=g(0)(\det B_T)^{s+2},\qquad
 g(0)=\frac{(2\pi)^{-s}}2\,\mathbb E|\det A|^s.
\]

Next, we compute $\mathbb E|\det A|^s$. We have
\eq{\mathbb E|\det A|^s=(2\pi)^{-2} \int_{\R^4} |x_1x_2-x_3x_4|^s e^{-|\bm{x}|^2/2}\, d\bm{x}.
}
Make the orthogonal change of variables
\[
 \bm{u}=\frac{1}{\sqrt2}(x_1+x_2,x_3-x_4),\qquad
 \bm{v}=\frac{1}{\sqrt2}(x_1-x_2,x_3+x_4).
\]
Then $\dd \bm{x}=\dd \bm{u}\dd \bm{v}$, $|\bm{x}|^2=|\bm{u}|^2+|\bm{v}|^2$, and
\[
 x_1x_2-x_3x_4=\frac{|\bm{u}|^2-|\bm{v}|^2}{2}.
\]
Thus,
\eq{ \mathbb E|\det A|^s&=(2\pi)^{-2} 2^{-s}\int_{\R^2}\int_{\R^2} \Bl||\bm{u}|^2-|\bm{v}|^2\Br|^s e^{-\f {|\bm{u}|^2+|\bm{v}|^2}2}\, d\bm{u}d\bm{v}=\int_0^\infty\int_0^\infty |a-b|^s e^{-a-b}\dd a\dd b\\
 &=2\int_0^\infty\int_b^\infty (a-b)^s e^{-a-b}\dd a\dd b=2\int_0^\infty e^{-2b}\dd b\int_0^\infty t^s e^{-t}\dd t
 =s!.}It follows that
$g(0)=s!/[2(2\pi)^s]$, which proves \eqref{GC12}.
\end{proof}

\begin{lemma}\label{GCL5}
For any $0<r\leq 1$,
\beq \label{GC14} \mu\Bl(\Bl\{ P_T:\  \ T\in \R^{s\times 2},\  \ |T|\leq r\Br\}\Br)\asymp r^{2s},\enq
while for any $P\in \cP$ and $r>0$,
\beq\label{GC15}
 \mu(B_\rho(P,r))\asymp\min\{r^{2s},1\},
 \qquad P\in\cP,\quad r>0.
\enq
In the above estimates, the comparison constants depend only on $d$.
\end{lemma}
\begin{proof}
We first prove \eqref{GC14}.
If $|T|\le1$, then for any $\bm{u}\in\SS^1$, we have
\[ \bm{u}^\T (I_2+T^\T T) \bm{u}=1+|T\bm{u}|^2 \in [1, 2],\]
implying that
\[ \det(B_T) = \Bl(\ld_1(I_2+T^{\T}T)\cdot \ld_2(I_2+T^{\T}T)\Br)^{-\f12}\in \Bl[\f12, 1\Br].\]
This combined with \eqref{GC12} yields that $0<c_d\le g(T)\le C_d$ whenever $|T|\leq 1$. Thus, using Lemma~\ref{GCL4}, for any $0<r\leq 1$, we have
\[ \mu\Bl(\Bl\{ P_T:\  \ T\in \R^{s\times 2},\  \ |T|\leq r\Br\}\Br)=\int_{|T|\leq r}g(T)\, dT \mathrel{{\asymp}} \Bl|\{ \bm{x}\in \R^{2s}:\  \ |\bm{x}|\leq r\}\Br|\mathrel{{\asymp}} r^{2s}.\]
This proves \eqref{GC14}.

Next, we show \eqref{GC15}.
Since both $\rho$ and $\mu$ are invariant under rotations, we have
$$\mu(B_\rho(P,r))=\mu(B_\rho(P_0,r)),\   \   \ \forall P\in\cP.$$
Recall also that $\mu$ is a probability measure. Thus, it is sufficient to prove the estimate \eqref{GC15} for $P=P_0$ and $0<r<\f14$. Using \eqref{GC7} with $S=0$, we have that $\rho(P_T, P_0) <r$ whenever $T\in\R^{s\times 2}$ and $|T|< \f r {2\sqrt{2}}$. Thus,
\[ \Bl\{ P_T:\  \ T\in\R^{s\times 2},\  \ |T|< \f r {2\sqrt{2}}\Br\}\subset B_\rho(P_0, r).\]
This combined with \eqref{GC14} implies that
\[ \mu(B_\rho(P_0,r))\ge c_d r^{2s}.\]

Conversely, if $Q\in B_\rho(P_0,r)$, Lemma~\ref{GCL1}\,\textup{(iii)} gives a unique matrix $T\in\R^{s\times2}$ such that $Q=P_T$, and \eqref{GC2} yields
$|T|\le4\rho(Q,P_0)<4r$. This implies
\[ B_\rho(P_0,r)\subset\{P_T:|T|<4r\}.
\]
Using \eqref{GC14} once again gives
\[ \mu\Bl( B_\rho(P_0,r)\Br)\leq \mu \Bl\{P_T:|T|<4r\Br\} \leq C_d r^{2s}.\]
This proves \eqref{GC15}.
\end{proof}

\section{Gaussian beams and the beam transform}\label{GB}

In this section, we define the Gaussian beams associated with
two-frames, compute their inner products and transverse decay, and
construct an isometric transform from $\cH_N^d$ into ${L_{2}}(\cP,\mu_N)$
together with a tail estimate for its projection kernel. Recall that
$\ld:=\f{d-1}{2}\in\NN$ since $d\ge 3$ is odd. Throughout this section,
we fix a nonnegative integer $N$.

\begin{defn}[{Gaussian beam}]\label{GBD1}For $\eta=(\bm{v}_1,\bm{v}_2)\in V_2^d$,  define
\beq \label{GB1}
  \phi_\eta(\bm{x})=   c_N\, (\bm{x}\cdot \bm{v}_1+i\bm{x}\cdot \bm{v}_2)^N,\   \   \ \bm{x}\in\SS^d,
\enq
where
\[ c_N=\sqrt{\binom{N+\ld}{\ld}}\asymp_d (N+1)^{\ld/2}.\]
We also set
\beq\label{GB2}
  \bm{z}_\eta: =2^{-1/2}(\bm{v}_1+i \bm{v}_2)\in \C^{d+1}\   \ \text{so that }\   \ \phi_\eta(\bm{x})=c_N\, (\sqrt{2} \bm{z}_\eta\cdot \bm{x})^N,\   \   \ \bm{x}\in\SS^d.
\enq

\begingroup
The name refers to oscillation along a great circle and Gaussian
concentration in the transverse directions{; see~\cite{Ralston} for
Gaussian beams along stable closed geodesics. The functions $\phi_\eta$
are also the coherent states of $\SO(d+1)$ generated by the highest
weight vector $(x_1+ix_2)^N$ in the sense of Perelomov~\cite{Perelomov}}. Put $P={\pi_1}(\eta)$ and
$r=\dist(\bm{x},\gamma_P)$. For $N\ge1$,
\begin{align*}
 \phi_\eta(\bm{\gamma}_\eta(t))&=c_Ne^{iNt},\\
 |\phi_\eta(\bm{x})|&=c_N(\cos r)^N\le c_Ne^{-Nr^2/2}.
\end{align*}
At the scale $r=u/\sqrt N$, the amplitude divided by $c_N$ satisfies
\[
 \left(\cos\frac{u}{\sqrt N}\right)^N\longrightarrow e^{-u^2/2}
 \qquad(N\to\infty)
\]
for each fixed $u\ge0$. Thus the beam oscillates along $\gamma_P$ and
has an asymptotically Gaussian transverse profile of width $N^{-1/2}$.
\endgroup
\end{defn}
As is well-known, for each $\eta\in V_2^d$, $\phi_\eta\in \cH_N^d$ (see, for instance, \cite[p.~55]{sogge}). Furthermore,
\eqref{GB7} below gives $\|\phi_\eta\|_2=1$. Here and throughout this paper, $\|\cdot\|_2$ denotes the Lebesgue ${L_{2}}$-norm computed with respect to the normalized surface measure $d\sa_d$ on $\SS^d$.
For
$S\in\operatorname{SO}(d+1)$, $\eta\in V_2^d$ and $\theta\in\R$, we have
\[
 \phi_{S\eta}(\bm{x})=\phi_\eta(S^{\T}\bm{x}),\qquad
 \phi_{\eta_\theta}=e^{iN\theta}\phi_\eta,\qquad
 \phi_{\iota\eta}=\overline{\phi_\eta}.
\]
For any $P\in \cP$ and $\eta=(\bm{v}_1, \bm{v}_2)\in{\pi_1^{-1}}(P)$, we have
\beq
 |\phi_\eta(\bm{x})|=c_N (|\bm{x}\cdot \bm{v}_1|^2+|\bm{x}\cdot \bm{v}_2|^2)^{N/2}
 =c_N
 |\mathsf E_P\bm{x}|^{N}.\label{GB3}
\enq
This means that $|\phi_\eta(\bm{x})|$  is independent of the selection of the frames $\eta\in {\pi_1^{-1}}(P)$.

In the sequel,  for $\bm{z},\bm{w}\in\C^{d+1}$, we write
$$\bm{z}\cdot \bm{w}=\sum_{k=1}^{d+1} z_k w_k\   \ \text{and}\ \ \ip{\bm{z}}{\bm{w}}_{\C^{d+1}}=\ip{\bm{z}}{\bm{w}}= \bm{z}\cdot \overline {\bm{w}}.$$  If $\eta=(\bm{v}_1, \bm{v}_2), \xi=(\bm{u}_1,\bm{u}_2)\in V_2^d$, then
\beq \la \bm{z}_\eta, \bm{z}_\xi\ra =\f12\Bl[\la \bm{v}_1, \bm{u}_1\ra +\la \bm{v}_2, \bm{u}_2\ra +i\big( \la \bm{v}_2, \bm{u}_1\ra -\la \bm{v}_1, \bm{u}_2\ra\big)\Br]=\f 12 \Bl[ \la \eta, \xi\ra +i \la \JP_{{\pi_1}(\eta)}\eta, \xi\ra\Br],\label{GB4}\enq
and
\beq \bm{z}_\eta\cdot \bm{z}_\xi=\f 12 \Bl[ \la \bm{v}_1, \bm{u}_1\ra -\la \bm{v}_2, \bm{u}_2\ra+i\big(\la \bm{v}_2, \bm{u}_1\ra+\la \bm{v}_1, \bm{u}_2\ra\big)\Br]. \label{GB5}\enq

\begin{lemma}\label{GBL1}
There exists a constant $C=C_d>0$ such that for every $N\ge1$, any
$P\in \cP$ and  $\eta\in {\pi_1^{-1}}(P)$,
\begin{align}
 |\phi_\eta(\bm{x})|&\le C N^{\f{\ld}2}
       \exp\Bigl(-\f { N\,\dist(\bm{x},\gamma_P)^2}2\Bigr),\   \   \  \forall \bm{x}\in\SS^d.
       \label{GB6}
\end{align}
Furthermore, for every $N\ge0$ and any $P={\pi_1}(\eta)$ and $Q={\pi_1}(\xi)$
with $\eta,\xi\in V_2^d$, we have
\begin{align}
  \ip{\phi_\eta}{\phi_\xi}_{{L_{2}}(\SS^d)}&=\big(\ip{\bm{z}_\eta}{\bm{z}_\xi}\big)^{N},
       \label{GB7}
\end{align}
and
\begin{align}
  \Bl|\ip{\phi_\eta}{\phi_\xi}_{{L_{2}}(\SS^d)}\Br|\le \exp\Bigl(-\f{ N \, \rho(P,Q)^2}{16}\Bigr).
       \label{GB8}
\end{align}

\end{lemma}
\begin{proof} First, for each $P\in\cP$, we claim that
\beq |\mathsf E_P\bm{x}|=\cos\Bl(\dist(\bm{x},\gamma_P)\Br),\   \ \forall \bm{x}\in\SS^d.\label{GB9}\enq
Indeed, for any $\bm{x}\in\SS^d$, $$\dist(\bm{x}, \ga_P)=\min_{\bm{y}\in\ga_P} \arccos(\bm{x}\cdot \bm{y})\in[0,\pi/2],$$ and hence
\[ \cos\Bl(\dist(\bm{x},\gamma_P)\Br)=\max_{\bm{y}\in L_P\cap \SS^d} \bm{x}\cdot \bm{y} =
\max_{\bm{y}\in L_P\cap \SS^d} (\EP_P \bm{x})\cdot \bm{y}=|\EP_P \bm{x}|.\]
Substituting \eqref{GB9} into \eqref{GB3}, and using $c_N\asymp_d N^{\ld/2}$ and $\cos t\leq e^{-t^2/2}$ for $t\in [0, \f \pi2]$ give \eqref{GB6}.

Next, we prove \eqref{GB7}.  For convenience, we write $$p_\eta(\bm{x}):=\sqrt{2}\,\bm{x}\cdot \bm{z}_\eta , \   \  \ \text{so that}\   \  \phi_\eta(\bm{x}) =c_N\big(p_\eta(\bm{x})\big)^N.  $$

For $n=0,1,\ldots$, set
$$I_n:=\ip{p_\eta^n}{p_\xi^n}_{{L_{2}}(\SS^d)}=\int_{\SS^d} \big( p_\eta(\bm{x})\big)^{n} \big( \overline{ p_\xi(\bm{x})}\big)^{n} \, d\sa_d(\bm{x}).
$$
To derive a recurrence for $I_n$, fix $n\ge1$ and let $\Delta_0$
denote the Laplace--Beltrami operator on $\SS^d$.
Since $p_\eta^n$ is a spherical harmonic of degree $n$,  we have
\[ -n(n+2\ld)I_n=\la \Delta_0  (p_\eta^n), p_\xi^n\ra_{{L_{2}}(\SS^d)}.\]
By \cite[(1.8.3)]{dx}, $$\Delta_{0}=\sum_{1\leq i<j\leq d+1}D_{ij}^2,\  \ \text{where}\  \ D_{ij}=x_i\partial_j-x_j\partial_i.$$
For $i\neq j$, $D_{i,j}$ is the differential operator with respect to the angle of the polar coordinates in the oriented $(x_i, x_j)$-plane. These operators
are  skew-adjoint  (see \cite[(1.8.7)]{dx}), and their basic properties can be found in
 \cite[Section 1.8]{dx}. Substituting the decomposition into the eigenvalue
identity and integrating by parts gives
\[ n(n+2\ld) I_n =\sum_{1\leq i<j\leq d+1}\la D_{i,j} (p_\eta^n), D_{i,j} (p_\xi^n)\ra_{{L_{2}}(\SS^d)}.\]
 Since $D_{i,j}(p_\eta^n)(\bm{x}) =n\big(p_\eta(\bm{x})\big)^{n-1} D_{i,j} p_\eta(\bm{x})$, we obtain
  \beq \label{GB10}
  (n+2\ld) I_n  =n\int_{\SS^d} \big( p_\eta(\bm{x})\big)^{n-1} \big(\overline{ p_\xi(\bm{x})}\big)^{n-1} \Bl[ \sum_{i<j} D_{ij}p_\eta(\bm{x})\,\overline{D_{ij}p_\xi(\bm{x})}\Br]\, d\sa_d(\bm{x}).\enq
 For $\bm{x}\in\SS^d$, using
$\bm{\nabla} p_\eta=\sqrt{2}\,\bm{z}_\eta$ (and likewise for $\xi$), we obtain
\eq{&\sum_{i<j}D_{ij}p_\eta(\bm{x})\,\overline{D_{ij}p_\xi(\bm{x})}=\f12\sum_{i, j=1}^{d+1} \big( x_i \p_j p_\eta -x_j \p_i p_\eta \big) \big(x_i \overline{\p_j p_\xi} -x_j\overline {\p_i p_\xi}\big)\\
&=\bm{\nabla} p_\eta \cdot \overline{\bm{\nabla} p_\xi} -(\bm{x}\cdot \bm{\nabla} p_\eta)(\bm{x}\cdot \overline{\bm{\nabla} p_\xi})=2\la \bm{z}_\eta, \bm{z}_\xi\ra-p_\eta(\bm{x})\overline{p_\xi(\bm{x})}.
}
Substituting this into \eqref{GB10} gives
\eq{(n+2\ld) I_n
 &=n \int_{\SS^d} \big( p_\eta(\bm{x})\big)^{n-1} \big(\overline{ p_\xi(\bm{x})}\big)^{n-1} \Bl[ 2\la \bm{z}_\eta, \bm{z}_\xi\ra-p_\eta(\bm{x})\overline{p_\xi(\bm{x})}\Br] d\sa_d(\bm{x})\\
 &=2n\la \bm{z}_\eta, \bm{z}_\xi\ra I_{n-1} -
 nI_n.
}
Hence,
\[ I_n =\f {n\la \bm{z}_\eta, \bm{z}_\xi\ra }{n+\ld} I_{n-1},\   \ n=1,2,\ldots.\]
Iterating from
$I_0=\sigma_d(\SS^d)=1$ yields
$$I_N= \f {N! \ld!} {(N+\ld)!}  \big( \la \bm{z}_\eta, \bm{z}_\xi\ra \big)^N,$$
so multiplying by $c_N^2=\binom{N+\ld}{\ld}$ gives
$$\ip{\phi_\eta}{\phi_\xi}_{{L_{2}}(\SS^d)}=c_N^2 I_N=\big( \la \bm{z}_\eta, \bm{z}_\xi\ra \big)^N,$$
 as claimed in \eqref{GB7}.

Finally, we  prove \eqref{GB8}. For $N=0$ both beams are $1$ and the bound is an equality. Assume $N\ge1$. Let $H_\eta=\bm{z}_\eta \bm{z}_\eta^*$,
where $A^*$ denotes the conjugate transpose of $A$. Expanding the product gives
\[
 H_\eta=\tfrac12(\bm{v}_1+i \bm{v}_2)(\bm{v}_1^{{\mathsf{T}}}-i \bm{v}_2^{{\mathsf{T}}})
       =\tfrac12\bigl(\EP_P+i\JP_P\bigr).
\]
Since $\bm{z}_\eta$ is a unit vector, $H_\eta$ is a Hermitian projection
of trace one. The same holds for $H_\xi$.  Furthermore,
\[
 \tr(H_\eta H_\xi)=\tr\big(\bm{z}_\eta \bm{z}_\eta^*\bm{z}_\xi \bm{z}_\xi^*\big)=(\bm{z}_\xi^*\bm{z}_\eta)(\bm{z}_\eta^*\bm{z}_\xi)
 =\bigl|\ip{\bm{z}_\eta}{\bm{z}_\xi}\bigr|^2 .
\]
We can now compute the  Frobenius distance $\norm{H_\eta-H_\xi}_{\Fr}$ in two ways.
Using $H_\eta^2=H_\eta$ and $H_\xi^2=H_\xi$ gives
\[
 \norm{H_\eta-H_\xi}_{\Fr}^2
 =\tr\bigl((H_\eta-H_\xi)^2\bigr)
 =\tr H_\eta+\tr H_\xi-2\tr(H_\eta H_\xi)=2\bigl(1-|\ip{\bm{z}_\eta}{\bm{z}_\xi}|^2\bigr).
\]
On the other hand, the real and imaginary parts of $H_\eta-H_\xi$ are
$(\EP_P-\EP_Q)/2$ and $(\JP_P-\JP_Q)/2$. Summing the squared absolute
values of its entries and using $\rho(P,Q)=|\JP_P-\JP_Q|$, we obtain
\begin{equation}\label{GB11}
  1-\bigl|\ip{\bm{z}_\eta}{\bm{z}_\xi}\bigr|^2
       =\tfrac18\Bigl(|\EP_P-\EP_Q|^2+\rho(P,Q)^2\Bigr)
       \ge \tfrac18\rho(P,Q)^2 .
\end{equation}
Put $t=1-\bigl|\ip{\bm{z}_\eta}{\bm{z}_\xi}\bigr|^2\in[0,1]$. By \eqref{GB7} and $1-t\le e^{-t}$,
\[
 \bigl|\ip{\phi_\eta}{\phi_\xi}_{{L_{2}}(\SS^d)}\bigr|
   =(1-t)^{N/2}\le e^{-Nt/2}
   \le \exp\bigl(-N\rho(P,Q)^2/16\bigr).
\]
This proves \eqref{GB8}.
\end{proof}

\subsection{The transform on the circle space}\label{GBSub1}
Recall that $\phi_\eta$ is a spherical harmonic of degree $N$ on $\SS^d$ as defined in \eqref{GB1} for each $\eta\in V_2^d$.
Let $P\mapsto\eta(P) =(\bm{v}_1(P), \bm{v}_2(P))$ be a given  Borel measurable mapping from $\cP$ to $V_2^d$
as in {Lemma~\ref{TSL2}(iii)}. Define
\beq\label{GB12}
 \phi_P(\bm{x}) :=\phi_{\eta(P)}(\bm{x}) =c_N\, \Bl(\bm{x}\cdot \bm{v}_1(P)+i \bm{x}\cdot \bm{v}_2(P)\Br)^N,\  \  P\in\cP,\   \ \bm{x}\in \SS^d. \
\enq
We also set $\mu_N:=D\mu$, where $  D=\dim\cH_N^d$.

By \eqref{GB7}, the mapping $\eta\mapsto\phi_\eta$ is continuous
from $V_2^d$ to $\cH_N^d$. Here and throughout this paper, we consider $\cH_N^d$ as a finite-dimensional Hilbert space equipped  with  the norm of  ${L_{2}}(\SS^d)$.
It follows that $P\mapsto\phi_P$ is a  Borel measurable  mapping from $\cP$ to $\cH_N^d$.  We define
\begin{equation}\label{GB13}
 U:\cH_N^d\longrightarrow {L_{2}}(\cP,\mu_N),\qquad
 (Uf)(P)=\ip{f}{\phi_P}_{{L_{2}}(\SS^d)} .
\end{equation}
Since $\|\phi_P\|_2=1$ and $\mu_N(\cP)=D$, we have
\[
 \|Uf\|_{{L_{2}}(\mu_N)}\le \sqrt{D} \sup_{P\in\cP}|(Uf)(P)|\leq \sqrt D\,\|f\|_2,\qquad f\in\cH_N^d.
\]
Thus $U: \cH_N^d\longrightarrow {L_{2}}(\cP,\mu_N)$ is a bounded linear mapping. The following proposition gives
its exact norm and the formula for its adjoint.

\begin{proposition}\label{GBP1}
The mapping $U$ is an isometry from $\cH_N^d$
into ${L_{2}}(\cP,\mu_N)$. Its adjoint
$U^*:{L_{2}}(\cP,\mu_N)\to\cH_N^d$ is given by
\begin{equation}\label{GB14}
 (U^*a)(\bm{x})=\int_{\cP}a(P)\phi_P(\bm{x})\dd\mu_N(P),\qquad
 a\in {L_{2}}(\cP,\mu_N),\quad \bm{x}\in\SS^d.
\end{equation}
Furthermore,  $UU^*: {L_{2}}(\cP,\mu_N)\to {L_{2}}(\cP,\mu_N)  $ is an orthogonal projection onto $U\cH_N^d$ with  the integral representation
\beq\label{GB15}
 (UU^* a)(P)=\int_{\cP}a(Q)K(P,Q)\dd\mu_N(Q),\qquad
 P\in\cP,\quad a\in {L_{2}}(\cP,\mu_N),
\enq
where
\[
 K(P,Q)=\ip{\phi_Q}{\phi_P}_{{L_{2}}(\SS^d)}
 =\int_{\SS^d}\phi_Q(\bm{x})\overline{\phi_P(\bm{x})}\dd\sigma_d(\bm{x}),\qquad
 P,Q\in\cP.
\]
\end{proposition}
\begin{proof}
First,  \eqref{GB14} follows directly from the definition of the adjoint.
Next, we show that $U^*U=I$ on $\cH_N^d$. Indeed, for any $h\in\cH_N^d$
and $\bm{x}\in\SS^d$,  using \eqref{GB14} and Fubini's theorem, we have
\eq{
 (U^*Uh)(\bm{x})
 &=\int_{\cP}(Uh)(P)\phi_P(\bm{x})\dd\mu_N(P)\\
 &=\int_{\cP}\int_{\SS^d}h(\bm{y})\overline{\phi_P(\bm{y})}
       \dd\sigma_d(\bm{y})\,\phi_P(\bm{x})\dd\mu_N(P)\\
 &=D\int_{\SS^d}h(\bm{y})A(\bm{x},\bm{y})\dd\sigma_d(\bm{y}),
}
where
\[
 A(\bm{x},\bm{y}):=\int_{\cP}\phi_P(\bm{x})\overline{\phi_P(\bm{y})}\dd\mu(P),\qquad
 \bm{x},\bm{y}\in\SS^d.
\]

Note that $\phi_{{\tau_\theta}\eta}=e^{iN\theta}\phi_\eta$. Hence, for every
$\theta\in\R$,
\eq{
 A(\bm{x},\bm{y})
 &=\int_{\cP}\phi_{\eta(P)}(\bm{x})\overline{\phi_{\eta(P)}(\bm{y})}\dd\mu(P)\\
 &=\int_{\cP}\phi_{{\tau_\theta}\eta(P)}(\bm{x})
       \overline{\phi_{{\tau_\theta}\eta(P)}(\bm{y})}\dd\mu(P).
}
Averaging in $\theta$ and using  {Lemma~\ref{TSL2}(iv)} and the definitions of $\mu$ and $\nu$, we obtain
\begin{align}
 A(\bm{x},\bm{y})
 &=\int_{\cP}\f1{2\pi}\int_0^{2\pi}
       \phi_{{\tau_\theta}\eta(P)}(\bm{x})\overline{\phi_{{\tau_\theta}\eta(P)}(\bm{y})}
       \dd\theta\dd\mu(P)=\int_{V_2^d}\phi_\xi(\bm{x})\overline{\phi_\xi(\bm{y})}\dd\nu(\xi)\notag\\
 &=\int_{\SO(d+1)}\phi_{\xi_0}(R^{{\mathsf{T}}}\bm{x})
       \overline{\phi_{\xi_0}(R^{{\mathsf{T}}}\bm{y})}\dd R=\int_{\SO(d+1)}\phi_{\xi_0}(R\bm{x})
       \overline{\phi_{\xi_0}(R\bm{y})}\dd R,\label{GB16}
\end{align}
where $\xi_0=(\bm{e}_1,\bm{e}_2)$. In the last equality we used the invariance of
normalized Haar measure under $R\mapsto R^{{\mathsf{T}}}$.

For each fixed $\bm{x}\in\SS^d$, $A(\bm{x},\cdot)\in\cH_N^d$, since
$\cH_N^d$ is finite dimensional and closed under complex conjugation.
Furthermore, \eqref{GB16} and right invariance of Haar measure give
\[
 A(S\bm{x},S\bm{y})=A(\bm{x},\bm{y}),\qquad \bm{x},\bm{y}\in\SS^d,\quad S\in\SO(d+1).
\]
By the characterization of reproducing kernel of the space $\cH_N^d$ (see, for instance, \cite[Sections~1.2 and~1.7]{dx}),   there exists a constant $c_N'$  such that
\[
 A(\bm{x},\bm{y})=c_N'Z_N(\bm{x},\bm{y}),
 \qquad \bm{x},\bm{y}\in\SS^d,
\]
where $Z_N$ is the reproducing kernel of $\cH_N^d$.
To determine $c_N'$, we use $\|\phi_P\|_2=1$ and $\mu(\cP)=1$ to obtain
\[
 \int_{\SS^d}A(\bm{x},\bm{x})\dd\sigma_d(\bm{x})
 =\int_{\cP}\|\phi_P\|_2^2\dd\mu(P)=1.
\]
Since $Z_N(\bm{x},\bm{x})=D$ for all $\bm{x}\in\SS^d$, it follows that $c_N'D=1$.
Thus
\[
 DA(\bm{x},\bm{y})=Z_N(\bm{x},\bm{y}),\qquad \bm{x},\bm{y}\in\SS^d.
\]
Substituting this identity into the formula for $U^*Uh$ and using the
reproducing property of $Z_N$, we obtain
\[
 (U^*Uh)(\bm{x})=\int_{\SS^d}h(\bm{y})Z_N(\bm{x},\bm{y})\dd\sigma_d(\bm{y})=h(\bm{x}),\qquad
 h\in\cH_N^d,\quad \bm{x}\in\SS^d.
\]
This proves that $U^*U=I$ on $\cH_N^d$. Consequently, for every
$h\in\cH_N^d$,
\[
 \|h\|_2^2=\ip{U^*Uh}{h}_{{L_{2}}(\SS^d)}
 =\ip{Uh}{Uh}_{{L_{2}}(\mu_N)}=\|Uh\|_{{L_{2}}(\mu_N)}^2,
\]
which proves that $U$ is an isometry.

Finally, $\Pi:=UU^*$ is self-adjoint, and
\[
 \Pi^2=U(U^*U)U^*=UU^*=\Pi,\qquad \Pi(Uh)=Uh\quad(h\in\cH_N^d).
\]
Since the range of $\Pi$ is contained in $U\cH_N^d$, these identities
show that $\Pi$ is the orthogonal projection onto $U\cH_N^d$.
The integral representation \eqref{GB15} follows directly from  \eqref{GB14} and  Fubini's theorem.
\end{proof}

We  consider a change of the chosen frames  $ \eta(P)$. Let $\wt\eta: \cP\to V_2^d$ be another choice of Borel measurable mapping such that  $\wt\eta(P)\in{\pi_1^{-1}}(P)$ for each $P\in\cP$.  Then there is a measurable function $\al:\cP\to [0, 2\pi)$ such that
\beq\label{GB17}
 \widetilde\eta(P)={\tau_{\alpha(P)}}\eta(P),\qquad P\in\cP.
\enq
To see this, we write
$\eta(P)=(\bm{u}(P),\bm{v}(P))$ and $\widetilde\eta(P)=(\widetilde {\bm{u}}(P),\widetilde {\bm{v}}(P))$. Then both $\eta(P)$ and $\wt\eta(P)$
represent the same oriented circle, thus, there exists a function  $\al:\cP\to [0, 2\pi)$ such that   \eqref{GB17} holds, and  such that
\[
 \cos\alpha(P)=\bm{u}(P)\cdot\widetilde {\bm{u}}(P),\qquad
 \sin\alpha(P)=\bm{u}(P)\cdot\widetilde {\bm{v}}(P).
\]
Since the functions $\bm{u},\wt {\bm{u}}$, $\bm{v}$ and $\wt {\bm{v}}$ are all Borel measurable, the function $\al$ is also Borel measurable.

Set $\wt\phi_P =\phi_{\wt\eta(P)}$ and $\wt U f(P)=\la f, \wt\phi_P\ra$. Then
 \begin{align*}
 \widetilde\phi_P&=e^{iN\alpha(P)}\phi_P,&
 (\widetilde U f)(P)&=e^{-iN\alpha(P)}(Uf)(P).
\end{align*}
For $a\in {L_{2}}(\cP,\mu_N)$, let
$\widetilde a(P)=e^{-iN\alpha(P)}a(P)$. Then
\begin{align*}
 \widetilde a(P)\widetilde\phi_P&=a(P)\phi_P .
\end{align*}
The function $e^{-iN\alpha(P)}$ is Borel measurable and has absolute
value one. Multiplication by this function is therefore unitary on
${L_{2}}(\cP,\mu_N)$. Thus, with the corresponding change of coefficients,
the ${L_{2}}$ norm of the coefficients and the integral in \eqref{GB14}
are independent of the choice of frames.

 Given a Borel measurable
function $\alpha:\cP\to\R$, define
\[
 \widetilde\eta(P)={\tau_{\alpha(P)}}\eta(P),\qquad P\in\cP.
\]
Since $(\theta,\eta)\mapsto {\tau_\theta}\eta$ is continuous, the mapping
$P\mapsto\widetilde\eta(P)$ is Borel measurable. Set
\[
 \widetilde\phi_P=\phi_{\widetilde\eta(P)},\qquad
 (\widetilde U f)(P)=\ip{f}{\widetilde\phi_P}_{{L_{2}}(\SS^d)}.
\]

In particular, $|\phi_P(\bm{x})|$ is independent of the choice of frames.
We will also use the following two identities:
\begin{equation}\label{GB18}
 w_{\bm{x}}(P):=|\phi_P(\bm{x})|^2,\qquad \int_{\cP}w_{\bm{x}}(P)\dd\mu(P)=1,
 \qquad |(U Z_N(\cdot,\bm{x}))(P)|^2=w_{\bm{x}}(P).
\end{equation}

\[
 K(P,Q):=\ip{\phi_Q}{\phi_P}_{{L_{2}}(\SS^d)},\   \ P, Q\in\cP
\]
denote the integral kernel of the operator $UU^*$.

\begin{lemma}\label{GBL2}
 For every $N\ge1$ and $a\ge0$,
\begin{equation}\label{GB19}
\sup_{P\in\cP} \int_{\rho(P,Q)>\f a {\sqrt{N}} }|K(P,Q)|\dd\mu_N(Q)\le C_de^{-ca^2}.
\end{equation}
\end{lemma}
\begin{proof}
Since $K(P,Q)=\ip{\phi_Q}{\phi_P}_{{L_{2}}(\SS^d)}$, \eqref{GB8}
gives \[|K(P,Q)|\le e^{-N\rho(P,Q)^2/16},\  \ P, Q\in \cP.\]
 If $\rho(P,Q)>a/\sqrt{N}$, then
\[
 |K(P,Q)|\le e^{-a^2/32}e^{-N\rho(P,Q)^2/32},\  \ P, Q\in\cP.
\]
For simplicity, we set $\da:=\f 1{\sqrt{N}}$.
 Using $\mu_N=D\mu$
and the upper bound in Lemma~\ref{GCL5}, we obtain
\eq{
 &\int_{\rho(P,Q)>\da a}|K(P,Q)|\dd\mu_N(Q)\leq e^{-\f{a^2}{32}}\sum_{j=0}^\infty
 \int_{\da j\leq \rho(P,Q)< \da (j+1)}e^{-\f{N\rho(P,Q)^2}{32}} \dd\mu_N(Q)\\
 &\le D e^{-\f{a^2}{32}}
     \sum_{j=0}^{\infty} e^{-\f{j^2}{32}}\mu\Bl(B_\rho\big(P, \da(j+1)\big)\Br)\le C_d D\delta^{2s}e^{-\f{a^2}{32}}
     \sum_{j=0}^{\infty}(j+1)^{2s}e^{-\f{j^2}{32}}\leq C_de^{-\f{a^2}{32}},
}
where the last step uses $D\mathrel{{\asymp}} N^{s}$.
This gives \eqref{GB19} with
$c=1/32$.
\end{proof}

\section{Block coordinates and circle counting}\label{BC}

In this section, we introduce linear changes of coordinates on the
graph matrices $T\in\R^{s\times 2}$ that serve two purposes in the
construction below. First, orthogonal coordinates $(\bm{u}(T),\bm{v}(T))$ isolate
the circles passing near a given point $\bm{x}\in\SS^d$ and yield uniform
circle-counting and beam-sum bounds. Second, rearranging these
coordinates (up to sign) produces coordinates $\bm{w}(T)=(\bm{p},\bm{q})$ that bring
the phase form $\omega(T,S)$ of Section~\ref{GM} into canonical
form, together with block coordinates $(\bm{\xi}(T),\bm{\tau}(T))$ adapted to the
grids of Section~\ref{LCSub2}.

For $\bm{x}\in\SS^d$ and $t>0$, the great circles $P_T$ in the graph chart
$T\mapsto P_T$ with $|T|\le 1$ that pass within distance $t$ of $\bm{x}$ are
parametrized by
\[
 \cT(\bm{x},t):=\bigl\{T\in\R^{s\times 2} : |T|\le 1,\;
                  \dist(\bm{x},\gamma_{P_T})\le t\bigr\}.
\]
We first construct orthogonal coordinates $(\bm{u}(T),\bm{v}(T))\in\R^s\times\R^s$
for $T$, independent of $\bm{x}$ and $t$, such that fixing $\bm{v}(T)$ restricts
the vectors $\bm{u}(T)$ with $T\in\cT(\bm{x},t)$ to a ball of radius $8t$ in
$\R^s$, and likewise with $\bm{u}$ and $\bm{v}$ interchanged.

Fix $\bm{x}=(\bm{y},\bm{z})\in\R^2\times\R^s$ with $|\bm{x}|=1$, and let $t>0$. We claim
that if $\cT(\bm{x},t)\ne\varnothing$, then
\begin{equation}\label{BC1}
 |\bm{y}|\ge 2^{-1/2}-t\qquad\text{and}\qquad
 |\bm{z}-T\bm{y}|\le\sqrt{2}\,t,\qquad \forall\,T\in\cT(\bm{x},t).
\end{equation}
Indeed, fix $T\in\cT(\bm{x},t)$ and choose $\bm{x}_0=(\bm{y}_0,T\bm{y}_0)\in\gamma_{P_T}$
such that $\dist(\bm{x},\bm{x}_0)=\dist(\bm{x},\gamma_{P_T})\le t$. Since $|T|\le 1$,
we have $|T\bm{y}_0|\le |T|\,|\bm{y}_0|\le |\bm{y}_0|$, and therefore
\[
 1=|\bm{x}_0|^2=|\bm{y}_0|^2+|T\bm{y}_0|^2\le 2|\bm{y}_0|^2,
\]
which gives $|\bm{y}_0|\ge 2^{-1/2}$. Because $|\bm{x}-\bm{x}_0|\le\dist(\bm{x},\bm{x}_0)\le t$,
it follows that $|\bm{y}|\ge |\bm{y}_0|-|\bm{y}-\bm{y}_0|\ge 2^{-1/2}-t$. For the second
inequality, the Cauchy--Schwarz inequality yields
\[
 |\bm{z}-T\bm{y}|\le |\bm{z}-T\bm{y}_0|+|T|\,|\bm{y}-\bm{y}_0|
       \le (1+|T|^2)^{1/2}|\bm{x}-\bm{x}_0|
       \le\sqrt{2}\,t.
\]

Since $s=d-1=2\ld$ is even, we may define the $s\times s$ block
diagonal matrix
\beq\label{BC2}
 J:=\diag(J_2,\ldots,J_2)\in\R^{s\times s},\qquad
 J_2=\begin{pmatrix}0&-1\\1&0\end{pmatrix}.
\enq
Then $J\in\SO(s)$, $J^\T=-J$, and $J^2=-I_s$. For $\bm{u},\bm{v}\in\R^s$, define
$\bm{X},\bm{Y}\in\R^s$ by
\begin{equation}\label{BC3}
 \bm{X}=\frac{\bm{u}+\bm{v}}{\sqrt{2}},\qquad \bm{Y}=\frac{J(\bm{u}-\bm{v})}{\sqrt{2}}.
\end{equation}
Because $J$ is orthogonal, $|J(\bm{u}-\bm{v})|=|\bm{u}-\bm{v}|$, and hence
\[
 |\bm{X}|^2+|\bm{Y}|^2=\frac12\bigl(|\bm{u}+\bm{v}|^2+|\bm{u}-\bm{v}|^2\bigr)=|\bm{u}|^2+|\bm{v}|^2,\qquad
 \forall\,\bm{u},\bm{v}\in\R^s.
\]
Thus $(\bm{u},\bm{v})\mapsto(\bm{X},\bm{Y})$ is an orthogonal bijection on
$\R^s\times\R^s$. For each $T=[\bm{X},\bm{Y}]\in\R^{s\times 2}$, solving
\eqref{BC3} determines the unique coordinates
\begin{equation}\label{BC4}
 \bm{u}(T)=\frac{\bm{X}-J\bm{Y}}{\sqrt{2}},\qquad \bm{v}(T)=\frac{\bm{X}+J\bm{Y}}{\sqrt{2}}.
\end{equation}

For $\bm{y}=(\alpha,\beta)^\T\in\R^2$, set $A:=\alpha I_s+\beta J$. Since
$J^\T=-J$ and $J^2=-I_s$, we have $A^\T=\alpha I_s-\beta J$. Hence
\eqref{BC3} gives
\begin{equation}\label{BC5}
 \sqrt{2}\,T\bm{y}=\sqrt{2}\,(\alpha \bm{X}+\beta \bm{Y})=A\bm{u}(T)+A^\T \bm{v}(T),
\end{equation}
and moreover
\begin{equation}\label{BC6}
 AA^\T=A^\T A=(\alpha I_s+\beta J)(\alpha I_s-\beta J)
      =(\alpha^2+\beta^2)I_s.
\end{equation}
In particular, whenever $|\bm{y}|=\sqrt{\alpha^2+\beta^2}>0$, the matrix
$|\bm{y}|^{-1}A$ is orthogonal.

For $\bm{w}\in\R^s$ and $r>0$, we write $B(\bm{w},r):=\{\bm{z}\in\R^s:|\bm{z}-\bm{w}|\le r\}$.

\begin{lemma}\label{BCL1}
{Let $\bm{x}\in\SS^d$, $t>0$ and $\bm{u}_0,\bm{v}_0\in\R^s$.
For the coordinates in \eqref{BC4}, there exist
$\bm{u}_*=\bm{u}_*(\bm{x},t,\bm{v}_0)$ and $\bm{v}_*=\bm{v}_*(\bm{x},t,\bm{u}_0)$ in $\R^s$ such that}
\begin{equation}\label{BC7}
 \Bl\{\bm{u}(T):T\in\cT(\bm{x},t),\ \bm{v}(T)=\bm{v}_0\Br\}\subseteq B(\bm{u}_*,8t)
\end{equation}
and
\begin{equation}\label{BC8}
 \Bl\{\bm{v}(T):T\in\cT(\bm{x},t),\ \bm{u}(T)=\bm{u}_0\Br\}\subseteq B(\bm{v}_*,8t){.}
\end{equation}
\end{lemma}

\begin{proof}
{If $\cT(\bm{x},t)=\varnothing$, the result holds trivially.
Assume that $\cT(\bm{x},t)\ne\varnothing$ and first consider $0<t\le1/4$.
With $\bm{y}=(\alpha,\beta)^\T$ and $A=\alpha I_s+\beta J$ as above,
\eqref{BC1} gives $r=|\bm{y}|\ge 2^{-1/2}-1/4>1/4$.
For every $T\in\cT(\bm{x},t)$, \eqref{BC5} and \eqref{BC1} give}
\[
 |A \bm{u}(T)+A^\T \bm{v}(T)-\sqrt2\,\bm{z}|
 =\sqrt2\,|T\bm{y}-\bm{z}|
 \le2t.
\]
{Since $r^{-1}A$ is orthogonal and $r>\f14$, it follows that for any   $T\in\cT(\bm{x},t)$, }
\[ \Bl| \bm{u}(T)+(r^{-1} A^\T)^2 \bm{v}(T) -\sqrt{2} r^{-2} A^\T \bm{z}\Br|, \  \Bl| \bm{v} (T) +(r^{-1} A)^2 \bm{u}(T) -\sqrt{2} r^{-2} A \bm{z}\Br|\leq \f {2t} r<8t.\]
This implies the inclusions
\eqref{BC7} and \eqref{BC8} for $0\leq t\leq \f14$ with
\[ \bm{u}_\ast:=-(r^{-1} A^\T)^2 \bm{v}_0 +\sqrt{2} r^{-2} A^\T \bm{z},\   \ \text{and}\   \ \bm{v}_\ast :=-(r^{-1} A)^2 \bm{u}_0 +\sqrt{2} r^{-2} A \bm{z}.\]

{Finally, suppose that $t>1/4$. For every
$T=[\bm{X},\bm{Y}]\in\cT(\bm{x},t)$, the orthogonality of \eqref{BC3} gives}
\[
 |\bm{u}(T)|^2+|\bm{v}(T)|^2=|\bm{X}|^2+|\bm{Y}|^2=|T|^2\le1{.}
\]
{Since $1<8t$, both inclusions hold with $\bm{u}_*=\bm{v}_*=0$.}
\end{proof}

\begin{rem}\label{BCR1}

For every $R_0\in\SO(d+1)$, since $\gamma_{R_0P_T}=R_0\gamma_{P_T}$ and rotations preserve spherical distance, we have
\[
 \{T\in\R^{s\times 2}:|T|\le 1,\ \dist(\bm{x},\gamma_{R_0P_T})\le t\}=\cT(R_0^\T \bm{x},t).
\]
Thus,  Lemma~\ref{BCL1} applies in every rotated chart $T\mapsto R_0P_T$. Consequently, if $T_1,\ldots,T_m\in\cT(R_0^\T \bm{x},t)$ have a common $\bm{v}$-coordinate and the $\bm{u}(T_k)$ are pairwise $a$-separated ($a>0$), volume comparison with $a/2$-balls gives $m\le(1+16t/a)^s$; the same bound holds with $\bm{u}$ and $\bm{v}$ interchanged.
\end{rem}

{We apply this count to the Gaussian beams $\phi_P$ defined
in \eqref{GB12}.}

\begin{lemma}\label{BCL2}
{Let $N\ge1$ be an integer and let
$T_1,\ldots,T_m\in\R^{s\times2}$ satisfy $|T_k|\le1$.
Assume that $\bm{v}(T_k)=\bm{v}_0$ for some $\bm{v}_0\in\R^s$ and all $1\le k\le m$, and that}
\beq\label{BC9}
 {|\bm{u}(T_k)-\bm{u}(T_\ell)|\ge N^{-1/2},\qquad 1\le k<\ell\le m.}
\enq
 Then
\beq \label{BC10}\sum_{k=1}^m |\phi_{P_{T_k}}(\bm{x})|\leq C_d N^{\ld/2},\   \ \forall \bm{x}\in \SS^d.\enq
{The same estimate holds if
all the $\bm{u}(T_k)$ are equal and the $\bm{v}(T_k)$ are pairwise $N^{-1/2}$-separated.}
\end{lemma}
\begin{proof}
Set   $\delta=N^{-1/2}$.
For each $\bm{x}\in\SS^d$ and each integer $j\ge0$, define
\[
 I_j(\bm{x}):=\Bl\{k\in\NN:\ \  1\leq k\leq m,\  j\delta\le\dist(\bm{x},\gamma_{P_{T_k}})<(j+1)\delta\Br\}.
\]
{For $k\in I_j(\bm{x})$ we have
$T_k\in\cT(\bm{x},(j+1)\delta)$ and $N\dist(\bm{x},\gamma_{P_{T_k}})^2\ge j^2$. Applying Remark~\ref{BCR1}
with  $a=\delta$, we obtain
$\# I_j(\bm{x})\le (1+16(j+1))^s\le C_d(j+2)^s$,
while \eqref{GB6} gives}
\[ |\phi_{P_{T_k}}(\bm{x})|\le C_d N^{\ld/2}e^{-j^2/2},\   \   \ \forall k\in I_j(\bm{x}).
\]
{Summing over $j$ and using the bound for $\# I_j(\bm{x})$, we obtain}
\eq{
 \sum_{k=1}^m|\phi_{P_{T_k}}(\bm{x})|
 &=\sum_{j=0}^{\infty}\sum_{k\in I_j(\bm{x})}|\phi_{P_{T_k}}(\bm{x})|\\
 &\le C_d N^{\ld/2}\sum_{j=0}^{\infty}(j+2)^s e^{-j^2/2}
 \le C'_d N^{\ld/2},\qquad \bm{x}\in\SS^d.
}
{This proves \eqref{BC10}. For fixed $\bm{u}$ the same proof
uses the count for the $\bm{v}$-coordinates in Remark~\ref{BCR1}.}
\end{proof}

{In Section~\ref{GM} we shall compare the inner
products of nearby beams with those of translated and modulated Gaussians.
For $T=[\bm{X},\bm{Y}]$ and
$S=[\bm{X}',\bm{Y}']$ in $\R^{s\times2}$, define}
\[
 \ip{T}{S}_{\Fr}=\bm{X}\cdot \bm{X}'+\bm{Y}\cdot \bm{Y}',\qquad
 \omega(T,S):=\bm{X}\cdot \bm{Y}'-\bm{Y}\cdot \bm{X}'{.}
\]
{Let $\cJ T=[-\bm{Y},\bm{X}]$. Then $\omega(T,S)=\ip{\cJ T}{S}_{\Fr}$,
and the complex inner product of $\bm{X}+i\bm{Y}$ and $\bm{X}'+i\bm{Y}'$ satisfies}
\beq \label{BC11}\la \bm{X}+i\bm{Y}, \bm{X}'+i\bm{Y}'\ra \equiv  (\bm{X}+i\bm{Y})\cdot (\bm{X}'-i\bm{Y}')=\la T, S\ra_F -i \og(T, S).\enq
{By the definition of $\cJ$,}
  \[\cJ T=-TJ_2,\   \
 \cJ^2T=-T,\qquad
 \ip{\cJ T}{\cJ S}_{\Fr}=\ip{T}{S}_{\Fr},\qquad
 \ip{\cJ T}{S}_{\Fr}=-\ip{T}{\cJ S}_{\Fr}.
\]
{Thus the bilinear form $\omega$ is skew-symmetric. It is
also nondegenerate, since $\omega(T,\cJ T)=|T|^2$.}
{Thus $\omega$ is a symplectic form on the space of
graph matrices.}

{For $(\bm{u},\bm{v})=(\bm{u}(T),\bm{v}(T))$, define}
\beq\label{BC12} \cJ(\bm{u},\bm{v}):=\Bl(\bm{u}(\cJ T), \bm{v}(\cJ T)\Br).\enq
Applying \eqref{BC4} to $\cJ T=[-\bm{Y},\bm{X}]$ gives
\eq{
 \bm{u}(\cJ T)&=\frac{-\bm{Y}-J\bm{X}}{\sqrt2}=\frac{-J( \bm{X}-J\bm{Y})}{\sqrt2}=
 -J \bm{u}(T),\\
 \bm{v}(\cJ T)&=\frac{-\bm{Y}+J\bm{X}}{\sqrt2}=\frac{J(J\bm{Y}+\bm{X})}{\sqrt2}= J \bm{v}(T).
}
{It follows that}
\beq \label{BC13}
\mathcal J(\bm{u},\bm{v})=(-J\bm{u},J\bm{v}),\qquad (\bm{u},\bm{v})\in\mathbb R^s\times\mathbb R^s.
\enq
{In particular,  both of the two coordinate
subspaces $\R^s\times\{0\}$ and $\{0\}\times \R^s$ are invariant under $\cJ$. If $(\bm{u}',\bm{v}')=(\bm{u}(S),\bm{v}(S))$, the orthogonality of
\eqref{BC3} gives}
\eq{
 \omega(T,S)&=\la \cJ T, S\ra_F=-J\bm{u}\cdot \bm{u}'+J\bm{v}\cdot \bm{v}'.
}

{We now choose coordinates $(\bm{p},\bm{q})$ for $T$ and $(\bm{p}',\bm{q}')$ for $S$
so that $\omega(T,S)=\bm{p}\cdot \bm{q}'-\bm{q}\cdot \bm{p}'$.
{This is the standard symplectic form on
$\R^s\times\R^s$, so $(\bm{p},\bm{q})$ are symplectic coordinates for $\omega$.}
For any $(\bm{u}, \bm{v})\in\R^s\times \R^s$, we define $(\bm{p}, \bm{q})\in\R^s\times \R^s$ by taking the pair
$(p_k,q_k)$ from $\bm{u}$ and the pair $(p_{\ld+k},q_{\ld+k})$ from $\bm{v}$ for each $1\leq k\leq \ld$:
{
\[
(p_k,q_k)= (u_{2k-1},-u_{2k}),\qquad
 (p_{\ld+k},q_{\ld+k})=(v_{2k-1},v_{2k}),\   \   \ \text{for $k=1,2,\ldots, \ld$}.
\]}
Equivalently, for any $(\bm{u}, \bm{v})\in\R^s\times \R^s$, }
\begin{align}
 \bm{p}&=\bm{p}(\bm{u},\bm{v})=(u_1,u_3,\ldots,u_{2\ld-1},v_1,v_3,\ldots,v_{2\ld-1}),\label{BC14}\\
 \bm{q}&=\bm{q}(\bm{u},\bm{v})=(-u_2,-u_4,\ldots,-u_{2\ld},v_2,v_4,\ldots,v_{2\ld}){.}\label{BC15}
\end{align}
{Thus $(\bm{u},\bm{v})\mapsto(\bm{p},\bm{q})$ is an orthogonal change of
variables.}

{For $T=[\bm{X},\bm{Y}]\in\R^{s\times2}$, denote the resulting
coordinates by}
\beq\label{BC16}
 {\bm{w}(T):=(\bm{p}(T),\bm{q}(T))=\bigl(\bm{p}(\bm{u},\bm{v}),\bm{q}(\bm{u},\bm{v})\bigr),}
\enq
{where, by \eqref{BC4},}
\beq\label{BC17}  \bm{u}=\bm{u}(T)=\f {\bm{X}-J\bm{Y}}{\sqrt{2}},\   \ \bm{v}=\bm{v}(T) =\f {\bm{X}+J\bm{Y}} {\sqrt{2}}.\enq

\begin{lemma}\label{BCL3}
Let $\bm{w}(T)\in\R^s\times \R^s$ be defined by \eqref{BC16} for each $T\in\R^{s\times 2}$.
\begin{enumerate}[\rm (i)]
 \item If $T\in\R^{s\times 2}$ and $\bm{w}(T)=(\bm{p},\bm{q})$, then $\bm{w}(\cJ T)=(-\bm{q}, \bm{p})$.
 \item {The map $T\mapsto \bm{w}(T)$ is an orthogonal bijection}
 from $\R^{s\times2}$ onto $\R^s\times\R^s$. Furthermore, if
 $T,S\in\R^{s\times2}$, $\bm{w}(T)=(\bm{p},\bm{q})$ and $\bm{w}(S)=(\bm{p}',\bm{q}')$, then
         \[ \og(T, S)=\bm{p}\cdot \bm{q}'-\bm{q}\cdot \bm{p}'.\]
\end{enumerate}
\end{lemma}
\begin{proof}
{(i) Write $(\bm{u},\bm{v})=(\bm{u}(T),\bm{v}(T))$, and
$(\bm{p}',\bm{q}')=\bm{w}(\cJ T)$.Then by \eqref{BC13},
\[\big(\bm{u}(\cJ(T), \bm{v}(\cJ T)\big)=(-J\bm{u}, J\bm{v}).\]
 Since $J_2(a,b)^\T=(-b,a)^\T$ for any $(a, b)\in\R^2$, we obtain, for
$1\le k\le\ld$,}
\eq{(p_k', q_k') &=\big((-J\bm{u})_{2k-1}, (J\bm{u})_{2k}\big)=(u_{2k}, u_{2k-1})=(-q_k, p_k),\\
(p_{k+\ld}', q_{k+\ld}') &=\big( (J\bm{v})_{2k-1}, (J\bm{v})_{2k}\big)=(-v_{2k}, v_{2k-1})=(-q_{k+\ld}, p_{k+\ld}).
}
{These identities give $\bm{w}(\cJ T)=(\bm{p}',\bm{q}')=(-\bm{q},\bm{p})$.}

(ii) The map $T\mapsto \bm{w}(T)$ is the composition of the orthogonal
bijections $T\mapsto(\bm{u}(T),\bm{v}(T))$ and $(\bm{u},\bm{v})\mapsto(\bm{p},\bm{q})$. This proves the
first assertion. For $\bm{w}(S)=(\bm{p}',\bm{q}')$, orthogonality and part~\textup{(i)} give
\eq{\og(T, S)=\ip{\cJ T}{S}_F=\bm{w}(\cJ T) \cdot \bm{w}(S)=(-\bm{q},\bm{p})\cdot (\bm{p}', \bm{q}') =\bm{p}\cdot \bm{q}'-\bm{q}\cdot \bm{p}'.
}
\end{proof}

{In Section~\ref{LCSub2} we shall keep one of these
two blocks fixed. We use the following notation for their coordinates.}
\begin{defn}\label{BCD1}
Let $T\in\R^{s\times2}$ and write $\bm{w}(T)=(\bm{p},\bm{q})$ as in \eqref{BC16}.
Define
\beq\label{BC18}
\bm{\xi}(T)=\Bl(p_1,q_1,p_2,q_2,\ldots,p_\ld,q_\ld\Br)^\T
=\Sigma \bm{u}(T),
\enq
and
\beq\label{BC19}
\bm{\tau}(T)=\Bl(p_{\ld+1},q_{\ld+1},\ldots,p_{2\ld},q_{2\ld}\Br)^\T
=\bm{v}(T),
\enq
where $\Sigma=\diag(1,-1,\ldots,1,-1)\in\R^{s\times s}$,
and $\bm{u}(T)$ and $\bm{v}(T)$ are defined in \eqref{BC17}.

{By the orthogonality of $\Sigma$ and of the change of
variables \eqref{BC3},} the map
$T\mapsto(\bm{\xi}(T),\bm{\tau}(T))$ is an orthogonal bijection from $\R^{s\times 2}$ onto $\R^s\times \R^s$.
We denote its inverse by
\[
T:\R^s\times\R^s\longrightarrow\R^{s\times2},
\qquad
(\bm{\xi},\bm{\tau})\longmapsto T(\bm{\xi},\bm{\tau}).
\]
Finally, for $T,S\in\R^{s\times2}$ with
$\bm{w}=\bm{w}(T)=(\bm{p},\bm{q})$ and $\bm{w}'=\bm{w}(S)=(\bm{p}',\bm{q}')$, define
\begin{equation}\label{BC20}
\omega(\bm{w},\bm{w}'):=\omega(T,S)=\bm{p}\cdot \bm{q}'-\bm{q}\cdot \bm{p}'.
\end{equation}
\end{defn}

{In particular, for $T,S\in\R^{s\times2}$ with
$\bm{w}(T)=(\bm{p},\bm{q})$ and $\bm{w}(S)=(\bm{p}',\bm{q}')$, we have}
\[
 |T-S|^2=|\bm{\xi}(T)-\bm{\xi}(S)|^2+|\bm{\tau}(T)-\bm{\tau}(S)|^2=|\bm{p}-\bm{p}'|^2+|\bm{q}-\bm{q}'|^2.
\]

\begin{lemma}\label{BCL4}
\leavevmode 
\begin{enumerate}[\rm (i)]
\item Let $\bm{x}\in\SS^d$, $t>0$, and $R_0\in\SO(d+1)$.
For $1\le k\le m$, let $T_k\in\R^{s\times2}$ and  $P_k=R_0P_{T_k}$.
Assume that, for some fixed $\bm{\tau}_0\in\R^s$,
\[
|T_k|\le1,\qquad \bm{\tau}(T_k)=\bm{\tau}_0,\qquad
\dist(\bm{x},\gamma_{P_k})\le t,\qquad \text{for all}\  \ 1\le k\le m.
\]
Then the set $\{\bm{\xi}(T_k):1\le k\le m\}$ is contained in a ball
of radius $8t$ in $\R^s$. The same assertion holds with $\bm{\xi}$ and
$\bm{\tau}$ interchanged. In either case, if in addition
\[
 {\rho(P_k,P_\ell)\ge a,\qquad 1\le k<\ell\le m}
\]
for some $a>0$, then $m\le C_d(1+t/a)^s$.

\item If $Q\subset\R^s\times\R^s$ is a cube of side length $h>0$ and
$|T(\bm{\xi},\bm{\tau})|\le1$ for every  $(\bm{\xi}, \bm{\tau})\in Q$, then
\[
 c_d h^{2s}\le\mu\Bl\{P_T:(\bm{\xi}(T),\bm{\tau}(T))\in Q\Br\}\le C_d h^{2s}.
\]
\end{enumerate}
\end{lemma}
\begin{proof}
{(i) Put $\bm{x}'=R_0^\T \bm{x}$. By Remark~\ref{BCR1},
$T_k\in\cT(\bm{x}',t)$ for $1\le k\le m$. If $\bm{\tau}(T_k)=\bm{\tau}_0$, then
$\bm{v}(T_k)=\bm{\tau}_0$, and \eqref{BC7} places all the $\bm{u}(T_k)$ in a ball
$B(\bm{u}_*,8t)$. Since $\Sigma$ is orthogonal, all the
$\bm{\xi}(T_k)=\Sigma \bm{u}(T_k)$ lie in $B(\Sigma \bm{u}_*,8t)$.
If $\bm{\xi}(T_k)=\bm{\xi}_0$, then $\bm{u}(T_k)=\Sigma^{-1}\bm{\xi}_0$ is fixed, and
\eqref{BC8} gives the same radius for the $\bm{\tau}(T_k)=\bm{v}(T_k)$.}

{Let $\bm{z}_k=\bm{\xi}(T_k)$ when $\bm{\tau}$ is fixed and
$\bm{z}_k=\bm{\tau}(T_k)$ when $\bm{\xi}$ is fixed. In either case,
$|\bm{z}_k-\bm{z}_\ell|=|T_k-T_\ell|$. By rotation invariance and the upper
estimate in \eqref{GC7},}
{
\[
 a\le\rho(P_k,P_\ell)=\rho(P_{T_k},P_{T_\ell})
   \le C_d|\bm{z}_k-\bm{z}_\ell|,\qquad 1\le k<\ell\le m.
\]}
{The points $\bm{z}_k$ are therefore $a/C_d$-separated in a ball
of radius $8t$. The volume comparison in Remark~\ref{BCR1}
gives $m\le (1+16C_dt/a)^s\le C'_d(1+t/a)^s$.}

{(ii) Since all the changes of variables are orthogonal,}
$\dd T=\dd \bm{u}\,\dd \bm{v}=\dd\bm{\xi}\,\dd\bm{\tau}=\dd \bm{p}\,\dd \bm{q}$.
{Hence \eqref{GC11} gives}
\[
 \mu\Bl\{P_T:(\bm{\xi}(T),\bm{\tau}(T))\in Q\Br\}
 =\int_Q g(T(\bm{\xi},\bm{\tau}))\dd\bm{\xi}\dd\bm{\tau}{,}
\]
{where, by \eqref{GC12},}
\[ g(T)=\f {s!} {2(2\pi)^s} \Bl( \det (I_2 +T^\T T)\Br)^{-\ld-1}.\]
{For $(\bm{\xi},\bm{\tau})\in Q$, the matrix $T=T(\bm{\xi},\bm{\tau})$
satisfies $|T|\le1$. Both eigenvalues of $I_2+T^\T T$ then lie in
$[1,2]$, so $1\le\det(I_2+T^\T T)\le4$. It follows that
$c_d\le g(T(\bm{\xi},\bm{\tau}))\le C_d$ throughout $Q$. Integrating these
bounds over $Q$, whose $2s$-dimensional volume is $h^{2s}$, proves
\textup{(ii)}.}
\end{proof}

\section{The Gaussian model on a small cube}\label{GM}
\begingroup
In this section, we use the coordinates from Lemma~\ref{BCL3} to compare nearby
Gaussian beams with translated and modulated Gaussians after rescaling
a small coordinate cube. Our main result is stated in Proposition \ref{GMP1} below.

To prove this proposition, {we first compute the inner product of the model Gaussians and estimate
the inner product of the beams.
}
Let us first introduce some notation for the {remainder} of the paper.
The Fourier transform of $f\in {L_{1}}(\R^s)$ is defined as usual by
\[\FF f(\bm{\xi})\equiv  \wh f (\bm{\xi}) =\int_{\R^s} f(\bm{x}) e^{-2\pi i \bm{x}\cdot \bm{\xi}}\, d\bm{x},\  \ \bm{\xi}\in \RR^s.\]
For $\bm{w}=(\bm{p},\bm{q})\in\R^s\times\R^s$, define
\beq\label{GM1}
 \Phi_{\bm{w}}(\bm{z}):=\pi^{-\f s4} e^{\f {i \bm{p}\cdot \bm{q}}2}
 \exp\left(-\f {|\bm{z}-\bm{p}|^2}2+i\bm{q}\cdot (\bm{z}-\bm{p})\right),\qquad \bm{z}\in\R^s.
\enq
A straightforward calculation shows that for any $\bm{w}=(\bm{p},\bm{q})\in\R^s\times\R^s$,
\[
 \FF(\Phi_{\bm{w}})(\bm{\xi})={(2\pi)^{s/2}\pi^{-s/4}
 \exp\!\left(-\f{|2\pi\bm{\xi}-\bm{q}|^2}2
              +\tfrac{i}{2}\,\bm{p}\cdot \bm{q}-2\pi i\,\bm{p}\cdot\bm{\xi}\right).}
\]
On the space $\R^s\times \R^s$, we use the measure
$$
 \dd\lambda_{2s}(\bm{w})=(2\pi)^{-s}\dd \bm{p}\dd \bm{q}\   \   \ \text{ for $\bm{w}=(\bm{p},\bm{q})\in\R^s\times \R^s$}.$$

\begin{lemma}\label{GML1}
\leavevmode 
\begin{enumerate}[\rm(i)]
  \item For every $\bm{w},\bm{w}'\in\R^{2s}$,
\beq
 \ip{\Phi_{\bm{w}}}{\Phi_{\bm{w}'}}_{{L_{2}}(\R^s)}
 =\exp\left(-\f {|\bm{w}-\bm{w}'|^2}4-\f{i\omega(\bm{w},\bm{w}')}2\right), \label{GM2}
\enq
where $\omega(\bm{w},\bm{w}')$ is the form in \eqref{BC20}.
In particular, $\|\Phi_{\bm{w}}\|_{{L_{2}}(\R^s)}=1$.
{(These are standard properties of Gaussian coherent states and of
the short-time Fourier transform with a Gaussian window;
see~\cite{Folland,Groechenig}.)}
  \item
  For every $f\in {L_{2}}(\R^s)$, we have
\begin{align*}
 \int_{\R^{2s}}|\ip{f}{\Phi_{\bm{w}}}|^2\dd\lambda_{2s}(\bm{w})
  &=\|f\|_{{L_{2}}(\R^s)}^2,
\end{align*}
where $\la\cdot, \cdot\ra$ denotes the inner product of ${L_{2}}(\R^s)$.
In particular, by polarization, this implies
\[
\int_{\R^{2s}}\ip{f}{\Phi_{\bm{w}}}\overline{\ip{g}{\Phi_{\bm{w}}}}
                \dd\lambda_{2s}(\bm{w})
     =\ip{f}{g}_{{L_{2}}(\R^s)},\qquad f,g\in {L_{2}}(\R^s).\]

\end{enumerate}

\end{lemma}
\begin{proof}
 (i) Write $\bm{w}=(\bm{p},\bm{q})$ and $\bm{w}'=(\bm{p}',\bm{q}')$.
Completing the square gives
\[
 \frac{|\bm{z}-\bm{p}|^2+|\bm{z}-\bm{p}'|^2}{2}
 =\vi_1(\bm{z}):=\left|\bm{z}-\frac{\bm{p}+\bm{p}'}2\right|^2+\Bl|\frac{\bm{p}-\bm{p}'}{2}\Br|^2,
\]
while the phase satisfies
\[
 \bm{q}\cdot(\bm{z}-\f {\bm{p}}2)-\bm{q}'\cdot(\bm{z}-\f {\bm{p}'} 2 )
 =\vi_2(\bm{z}):=(\bm{q}-\bm{q}')\cdot\left(\bm{z}-\frac{\bm{p}+\bm{p}'}2\right)
   -\frac12\omega(\bm{w},\bm{w}').
\]
Thus, with $\bm{u}=\bm{z}-\f{\bm{p}+\bm{p}'}2$,  we have
\begin{align*}
 \ip{\Phi_{\bm{w}}}{\Phi_{\bm{w}'}}&=\pi^{-\f s2} \int_{\R^s} \exp\Bl( -\vi_1(\bm{z}) +i \vi_2(\bm{z})\Br)\, d\bm{z}\\
 &=\exp\Bl( -\f{|\bm{p}-\bm{p}'|^2}4-\f{i\omega(\bm{w},\bm{w}')}2\Br)
   \pi^{-\f s2}\int_{\R^s}e^{-|\bm{u}|^2} e^{i(\bm{q}-\bm{q}')\cdot \bm{u}}\dd \bm{u}\\
 &=\exp\left( -\f{|\bm{p}-\bm{p}'|^2+|\bm{q}-\bm{q}'|^2} 4-\f {i\omega(\bm{w},\bm{w}')} 2\right).
\end{align*}
Since $|\bm{w}-\bm{w}'|^2=|\bm{p}-\bm{p}'|^2+|\bm{q}-\bm{q}'|^2$, this proves  {\eqref{GM2}}.

(ii)
{For fixed $\bm{p}$, set $g_{\bm{p}}(\bm{z}):=f(\bm{z})e^{-|\bm{z}-\bm{p}|^2/2}$. Then
$$\ip{f}{\Phi_{(\bm{p},\bm{q})}}=\pi^{-\f s4}e^{\f{i\bm{p}\cdot \bm{q}}2}\wh g_{\bm{p}}\Bl( \f {\bm{q}} {2\pi}\Br).$$
Applying Plancherel's theorem gives}
\eq{
 (2\pi)^{-s}\int_{\R^s}|\ip{f}{\Phi_{(\bm{p},\bm{q})}}|^2\dd \bm{q}&=
 \pi^{-s/2}\int_{\R^s}|\wh g_{\bm{p}}(\bm{\xi})|^2\dd\bm{\xi}
 =\pi^{-s/2}\int_{\R^s}|f(\bm{z})|^2e^{-|\bm{z}-\bm{p}|^2}\dd \bm{z}.
}
Integrating in $\bm{p}$ and using Tonelli's theorem, we obtain
\begin{align*}
 \int_{\R^{2s}}|\ip{f}{\Phi_{\bm{w}}}|^2\dd\lambda_{2s}(\bm{w})
 &=\pi^{-s/2}\int_{\R^s}|f(\bm{z})|^2
             \left(\int_{\R^s}e^{-|\bm{z}-\bm{p}|^2}\dd \bm{p}\right)\dd \bm{z}=\|f\|_2^2.
\end{align*}

\end{proof}

Next, we recall that for $T\in \R^{s\times 2}$,
\eq{& M_T=\begin{bmatrix}
         I_2\\
         T
       \end{bmatrix},\  \ B_T=(M_T^\T M_T)^{-\f12}=(I_2+T^\T T)^{-\f12},\\
     &F_T=M_T B_T,\    \ (F_T \bm{e}_1, F_T \bm{e}_2)\in {\pi_1^{-1}}(P_T).}
  {We identify the matrix $F_T$ with the ordered pair $(F_T \bm{e}_1,F_T \bm{e}_2)\in V_2^d$}, and set  $\bm{e}:=\f {(1,i)^\T}{\sqrt{2}}$.
 Thus, if $F_T=[\bm{v}_1, \bm{v}_2]$ {and we take $\eta(P_T)=F_T$}, then
 \eq{ \bm{z}_{F_T}& =\f{\bm{v}_1 +i \bm{v}_2}{\sqrt{2}} =F_T \bm{e},\   \    \ \text{and}\  \
 \phi_{F_T}(\bm{x})\equiv \phi_{P_T}(\bm{x})=c_N\, \Bl (\bm{x}\cdot \bm{v}_1 +i\bm{x}\cdot \bm{v}_2\Br)^N.}
 Here and throughout this section, $N$ is a fixed positive integer.

\begin{lemma}\label{GML2}
 {For any  $0<r\le1/2$, and   $T,S\in\R^{s\times2}$ with $|T|,|S|\le r$, we have}
\begin{align}
 \ip{\phi_{F_T}}{\phi_{F_S}}_{{L_{2}}(\SS^d)}
 &=\exp\Bl(-\f{N|T-S|^2} 4-\f{iN\omega(T,S)}2\Br)+O_d(Nr^4), \label{GM3}
\end{align}
where  the implicit constant in the error depends only on $d$.

\end{lemma}
\begin{proof}
 Using \eqref{GB7}, we have
 \beq\label{GM4} \ip{\phi_{F_T}}{\phi_{F_S}}_{{L_{2}}(\SS^d)}
   =  \bigl(\ip{\bm{z}_{F_T}}{\bm{z}_{F_S}}\bigr)^N.
 \enq
{Also,}
\[ \ip{\bm{z}_{F_T}}{\bm{z}_{F_S}}= \ip{F_T\bm{e}}{F_S\bm{e}}=(F_S\bm{e})^\ast  (F_T\bm{e})=\bm{e}^\ast B_S M_S^\T M_T B_T \bm{e}   =\bm{e}^*B_S(I_2+S^\T T)B_T\bm{e}.
\]

Since $|T|, |S|\leq r$, we have
\beq\label{GM5} \|S^\T T\|_{\op}+\|S^\T S\|_{\op} +\|T^\T T\|_{\op}\leq Cr^2.\enq
{By Taylor expansion of the inverse square root, we obtain}
\beq
 B_T=(I_2+T^\T T)^{-\f12}=I_2-\tfrac12T^\T T+O(r^4),\   \ \text{and}\    \   \
 B_S=I_2-\tfrac12S^\T S+O(r^4).\label{GM6}
\enq
Here and throughout the proof, for matrices $A$ and $B$ of the same size
and a function $\vi:[0,1]\to\R$, the notation $A=B+O(\vi(r))$ means that
$
\|A-B\|_{\op}\le C|\vi(r)|$ for a constant $C>0$  depending only on $d$.
 {Substituting} the expansions in \eqref{GM6} and using \eqref{GM5}{, we obtain}
\[
 B_S(I_2+S^\T T)B_T
 =I_2+S^\T T-\tfrac12S^\T S-\tfrac12T^\T T+O(r^4).
\]
It follows that
\eq{\ip{\bm{z}_{F_T}}{\bm{z}_{F_S}}&=1+ \bm{e}^\ast S^\T T \bm{e} -\f{ |S\bm{e}|^2 + |T\bm{e}|^2 }2 +O(r^4)=1+ \bm{e}^\ast S^\T T \bm{e} -\f{ |S|^2 + |T|^2 }4 +O(r^4).
}

Writing $T=[\bm{X},\bm{Y}]$ and $S=[\bm{X}',\bm{Y}']$, and using \eqref{BC11}, we have
\begin{align*}
 \bm{e}^*S^\T T\bm{e}
 &=\tfrac12(\bm{X}'-i\bm{Y}')\cdot(\bm{X}+i\bm{Y})
  =\tfrac12\ip{T}{S}_{\Fr}-\tfrac i2\omega(T,S).
\end{align*}
Consequently,
\eq{\ip{\bm{z}_{F_T}}{\bm{z}_{F_S}}&=1+ \f 12 \la T, S\ra_F -\f{ |S|^2 + |T|^2 }4 -\f i2\og(T, S) +O(r^4)\\
&=1-\tfrac14|T-S|^2-\tfrac i2\omega(T,S)+O(r^4)\\
 &=\exp\Bl(-\f{|T-S|^2}4-i\f {\omega(T,S)}2\Br)+O(r^4),
}
where the last step uses Taylor's formula and  the estimates
\[ |T-S|^2 \leq C_d \|T-S\|_{\op}^2 \leq C_d r^2,   \   \ \text{and}\  \
|\omega(T,S)|\le|T|\,|S|\leq C_d r^2.\]
Since
\[ |\ip{\bm{z}_{F_T}}{\bm{z}_{F_S}}|\leq |\bm{z}_{F_T}||\bm{z}_{F_S}|\leq 1,\]
{and
\[
 \left|\exp\Bl(-\f{|T-S|^2}4-i\f{\omega(T,S)}2\Br)\right|
 =\exp\Bl(-\f{|T-S|^2}4\Br)\le1,
\]
the factorization of a difference of powers gives}
\eq{&\left|\big(\ip{\bm{z}_{F_T}}{\bm{z}_{F_S}}\big)^N-\exp\Bl(-\f{N|T-S|^2}4-i\f {N\omega(T,S)}2\Br)\right|\\
&\leq N \left|\ip{\bm{z}_{F_T}}{\bm{z}_{F_S}}-\exp\Bl(-\f{|T-S|^2}4-i\f {\omega(T,S)}2\Br)\right|\leq C_d N r^4.
}
This together with \eqref{GM4} proves the estimate \eqref{GM3}.

\end{proof}

Now we turn to the main result of this section, Proposition~\ref{GMP1}. To formulate this proposition, we need to introduce {some notation}.  Let $T\mapsto \bm{w}(T)$ denote the orthogonal bijection from
$\R^{s\times2}$ onto $\R^s\times\R^s$ given in
Lemma~\ref{BCL3}, and write $P_{\bm{w}(T)}:=P_T$ {for the corresponding circle in the unrotated chart.}  Set $\delta:=N^{-1/2}$. Fix $\sigma>0$
and a cube $\bm{z}+\delta\mathcal I_\sigma$ in $\R^{2s}$ with side length $\delta\sigma$ and center $\bm{z}\in\R^{2s}$, where ${\mathcal I_\sigma}:=(-\sigma/2,\sigma/2)^{2s}$.
 We also fix a rotation  $R_0\in\SO(d+1)$ and  the rotated chart
$T\mapsto R_0P_T$.

For each $\bm{w}{=(\bm{p},\bm{q})}\in\mathcal I_\sigma$, let $T$ be the unique matrix in $\R^{s\times 2}$ with
$\bm{w}(T)=\bm{z}+\delta \bm{w}$, and set
$$
 P(\bm{w}):=R_0P_T=R_0P_{\bm{z}+\da \bm{w}}.$$
{Here $\bm{w}$ is the rescaled coordinate, while $\bm{w}(T)=\bm{z}+\delta \bm{w}$ is the coordinate of $T$.}
{The notation $P(\bm{w})$ and the frames, beams, and density defined below
are all relative to the fixed cube $\bm{z}+\delta\mathcal I_\sigma$ and rotated chart.}
Define the corresponding frames and beams by
\begin{equation}\label{GM7}
 \eta_{\bm{z}}(\bm{w}):=R_0{\tau_{-\omega(\bm{z},\delta \bm{w})/2}}F_T\in V_2^d,\qquad \text{and}\  \
 \phi_{\bm{z}}(\bm{w}):=\phi_{\eta_{\bm{z}}(\bm{w})}.
\end{equation}
Here ${\tau_\theta}$ is the change of initial point from
Section~\ref{TS}, so ${\pi_1}(\eta_{\bm{z}}(\bm{w}))=R_0 {\pi_1} (F_T)=P(\bm{w})$.

\begin{proposition}[Comparison on a small cube]\label{GMP1}
{For this fixed cube and rotated chart, let $\kappa_0>0$ be fixed.
Assume that $\sigma\ge1$, $|\bm{z}|\le\kappa_0\delta\sigma^2$, and
$\delta\sigma^2$ is sufficiently small. Then, for all
$\bm{w},\bm{w}'\in\mathcal I_\sigma$, the following statements hold.}
\begin{enumerate}[\rm (i)]
\item The distances and beam inner products satisfy
\[
 \rho(P(\bm{w}),P(\bm{w}'))\asymp\delta|\bm{w}-\bm{w}'|\]
 and
 \[
 \Bl|\ip{\phi_{\bm{z}}(\bm{w})}{\phi_{\bm{z}}(\bm{w}')}_{{L_{2}}(\SS^d)}\Br|\le e^{-c_{d,\kappa_0} |\bm{w}-\bm{w}'|^2}.
\]
\item The beam and Gaussian inner products satisfy
\begin{equation}\label{GM8}
 \ip{\phi_{\bm{z}}(\bm{w})}{\phi_{\bm{z}}(\bm{w}')}_{{L_{2}}(\SS^d)}
 =\ip{\Phi_{\bm{w}}}{\Phi_{\bm{w}'}}_{{L_{2}}(\R^s)}+O(\delta^2\sigma^8).
\end{equation}
\item The rescaled measure satisfies
\begin{equation}\label{GM9}
 \dd\mu_N(P(\bm{w}))=b_{\bm{z}}(\bm{w})\dd\lambda_{2s}(\bm{w}),
\end{equation}
where
$$ b_{\bm{z}}(\bm{w}):=(2\pi)^s\cdot D\cdot \delta^{2s}\cdot {g(T),\qquad \bm{w}(T)=\bm{z}+\da \bm{w}},$$
 $g$ is the density in \eqref{GC11} and $D=\dim\cH_N^d$. Moreover,
 \begin{equation}\label{GM10}
  |b_{\bm{z}}(\bm{w})-1|\le C_{d, \kappa_0}\delta^2\sigma^4.
\end{equation}

\end{enumerate}
{The positive constants $C_{d,\kappa_0}$ and $c_{d,\kappa_0}$,
the implicit constants, and the smallness threshold for $\delta\sigma^2$
depend only on $d$ and $\kappa_0$.}
The estimates are uniform in the rotation $R_0$.
\end{proposition}
\begin{proof}
Let $T,S$ be the matrices in $\R^{s\times 2}$ with $\bm{w}(T)=\bm{z}+\delta \bm{w}$ and
$\bm{w}(S)=\bm{z}+\delta \bm{w}'$.  Then $P(\bm{w})=R_0P_T$ and $P(\bm{w}')=R_0P_S$. Since $\sigma\ge1$, both matrices satisfy
\beq \label{GM11}
 |T|,|S|\le\kappa_0\delta\sigma^2+\tfrac12\sqrt{2s}\,\delta\sigma
 \le(\kappa_0+\tfrac12\sqrt{2s})\delta\sigma^2.
\enq
 Furthermore, by Lemma~\ref{BCL3}, we have
\beq \label{GM12}
 |T-S|^2=|\bm{w}(T)-\bm{w}(S)|^2=\delta^2|\bm{w}-\bm{w}'|^2,\enq
 and \beq\label{GM13}
 \omega(T,S)=\og(\bm{w}(T), \bm{w}(S))=\delta\omega(\bm{z},\bm{w}'-\bm{w})+\delta^2\omega(\bm{w},\bm{w}').
\enq

(i)  By \eqref{GM11},  if $\delta\sigma^2$ is sufficiently
small, then $|T|$, $|S|\leq 1$. {Thus, we may use  Lemma~\ref{GCL3} and the rotation invariance of $\rho$ to  obtain}
 \beq\label{GM14} \rho(P(\bm{w}), P(\bm{w}')) =\rho( R_0 P_T, R_0 P_S) =\rho(P_T, P_S)\mathrel{{\asymp_d}} |T-S|=\da |\bm{w}-\bm{w}'|.
 \enq
  {Next,  recalling  ${\pi_1}(\eta_{\bm{z}}(\bm{w}))=P(\bm{w})$, and
using \eqref{GB8} and \eqref{GM14}, we obtain}
\eq{\Bl|\ip{\phi_{\bm{z}}(\bm{w})}{\phi_{\bm{z}}(\bm{w}')}_{{L_{2}}(\SS^d)}\Br|&\leq \exp\Bl( -\f {N \rho(P(\bm{w}), P(\bm{w}'))^2} {16}\Br) \leq \exp\Bl( -c_d N \da^2 |\bm{w}-\bm{w}'|^2\Br) \\ &\leq \exp\Bl( -c_d'|\bm{w}-\bm{w}'|^2\Br).
}

(ii)  Recall that $\phi_{R_0\eta}(\bm{x})=\phi_\eta(R_0^\T \bm{x})$ and $\phi_{{\tau_\theta}\eta}=e^{iN\theta}\phi_\eta$.
{Using \eqref{GM7} and the rotation invariance of the surface
measure on $\SS^d$, we obtain}
\eq{
 \ip{\phi_{\bm{z}}(\bm{w})}{\phi_{\bm{z}}(\bm{w}')}_{{L_{2}}(\SS^d)}&=  \exp\Bl(\f  {iN\delta\omega(\bm{z},\bm{w}'-\bm{w})}2\Br)\ip{ \phi_{F_T}}{ \phi_{F_S}}_{{L_{2}}(\SS^d)}\\
 &=\exp\Bl( \f {i  N \og (T,S)-i N \da^2\og (\bm{w}, \bm{w}')}2\Br) \ip{\phi_{F_T}}{\phi_{F_S}}_{{L_{2}}(\SS^d)},
}
where the last step uses \eqref{GM13}.
{By \eqref{GM11}, we may take $r=C_{d,\kappa_0}\delta\sigma^2$
with $C_{d,\kappa_0}$ sufficiently large. If $\delta\sigma^2$ is
sufficiently small, then $r\le1/2$, so \eqref{GM3} gives}
\eq{\ip{\phi_{\bm{z}}(\bm{w})}{\phi_{\bm{z}}(\bm{w}')}_{{L_{2}}(\SS^d)}&=\exp\Bl( -\f {i  N \da^2\og (\bm{w}, \bm{w}')}2\Br) \exp\Bl(-\f{N|T-S|^2} 4\Br)+O_d(Nr^4) \\
&= \exp\Bl(-\f{|\bm{w}-\bm{w}'|^2} 4-\f {i \og(\bm{w}, \bm{w}')} 2 \Br)+O_{d,\kappa_0}(\da^2\sa^8),
}
{where we used {\eqref{GM3}} in the first step, and \eqref{GM12},
$N\delta^2=1$, and $Nr^4=O_{d,\kappa_0}(\delta^2\sigma^8)$ in the
second step.
This together with \eqref{GM2} gives \eqref{GM8}.}

(iii)  {We use $\bm{w}=(\bm{p},\bm{q})$ and the change of variables
$\bm{w}(T)=\bm{z}+\delta \bm{w}$. {Since $T\mapsto \bm{w}(T)$ is orthogonal, we obtain}
$\dd T=\delta^{2s}\dd \bm{p}\dd \bm{q}$.}  {Recall that $P(\bm{w})=R_0P_T$ and $\mu_N=D\mu$.} Rotation invariance and
\eqref{GC11} therefore give
\[
 \dd\mu_N(P(\bm{w}))=\dd\mu_N(P_T)=D \cdot  g(T) dT=D\cdot g(T)\cdot \delta^{2s}\dd \bm{p}\dd \bm{q}
 =b_{\bm{z}}(\bm{w})\dd\lambda_{2s}(\bm{w}).
\]
By \eqref{GC12} and  the definition of $b_{\bm{z}}$, we have
\[
 b_{\bm{z}}(\bm{w})=\frac{s!}{2}DN^{-s}(\det B_T)^{s+2}.
\]
The eigenvalues of $T^\T T$ lie in $[0,|T|^2]$, so {\eqref{GM11} gives}
$\det(T^\T T)\le|T|^4=O(\delta^4\sigma^8)$. Consequently,
\begin{align*}
 (\det B_T)^{-2}
 &=\det(I_2+T^\T T)=1+\tr(T^\T T)+\det(T^\T T)\\
 &=1+|T|^2+O(\delta^4\sigma^8)
  =1+O(\delta^2\sigma^4).
\end{align*}
{Since $\delta\sigma^2$ is sufficiently small, this implies} $(\det B_T)^{s+2}=1+O(\delta^2\sigma^4)$.
By \eqref{IN1}, $\frac{s!}{2}DN^{-s}=1+O_d(N^{-1})$.
Thus,
\[ b_{\bm{z}}(\bm{w})=\Bl(1+O(\delta^2\sigma^4)\Br) \big(1+O_d(N^{-1})\big)=1+O(\delta^2\sigma^4)+O(N^{-1})
=1+O(\delta^2\sigma^4), \]
where the last step uses  $N^{-1}=\delta^2\le\delta^2\sigma^4$. This proves {\eqref{GM10}}.
\end{proof}

{On the same fixed cube, the projection kernel $K(P, Q):=\la \phi_Q, \phi_P\ra$  in \eqref{GB15}
uses the arguments in the reverse order. {Thus, if $P=P(\bm{w})={R_0}P_{\bm{z}+\da \bm{w}}$ and $Q=P(\bm{w}')={R_0}P_{\bm{z}+\da \bm{w}'}$, then
 by \eqref{GM8}, the  expression of $K(P, Q)$  in the frames
\eqref{GM7} is}}
\[K(P(\bm{w}), P(\bm{w}'))=
 \ip{\phi_{\bm{z}}(\bm{w}')}{\phi_{\bm{z}}(\bm{w})}_{{L_{2}}(\SS^d)}
 =\exp\left(-\f{|\bm{w}-\bm{w}'|^2}4+\f {i\omega(\bm{w},\bm{w}')}2\right)
   +O(\delta^2\sigma^8).
\]
If the chosen frames at $P(\bm{w})$ and $P(\bm{w}')$ are instead
${\tau_\theta}\eta_{\bm{z}}(\bm{w})$ and ${\tau_{\theta'}}\eta_{\bm{z}}(\bm{w}')$, then
\[
 K(P(\bm{w}),P(\bm{w}'))
 =e^{iN(\theta'-\theta)}\ip{\phi_{\bm{z}}(\bm{w}')}{\phi_{\bm{z}}(\bm{w})}_{{L_{2}}(\SS^d)}.
\]
\endgroup

\section{Local cosines and a partition of the circle space}\label{LC}
{We first construct a real orthonormal basis of ${L_{2}}(\R^s)$ whose
coefficients against the Gaussians $\Phi_{\bm{w}}$ are localized in $\R^{2s}$.
We then partition the circle space into small cubes on which
Proposition~\ref{GMP1} applies uniformly. The last part of the section
estimates the beam mass of the region discarded in this partition.}

\subsection{A basis in the Euclidean model}\label{LCSub1}
We record the local cosine construction~\cite{aww,CM91} with the phase and
normalization needed here{; see also~\cite{HW96} and, for the closely
related Wilson bases, \cite{DJJ}}. {We use the Gaussians $\Phi_{\bm{w}}$
and the measure $\lambda_{2s}$ from Section~\ref{GM}.}
Let $\psi\in C_c^\infty(\RR)$ be an even nonnegative function
supported in $(-\f14,\f14)$ such that $\int_{\RR}\psi(t)\,dt=1$.
Set $\be(x):=\f\pi2\int_x^\infty\psi(t)\,dt$ for $x\in\R$, and define
\[
 b(t):=\Bl(\cos\, \beta(t)\Br) \Bl( \cos\, \beta(1-t)\Br),\   \ t\in\RR.\]
 Set
 \[ W_{0,k}(t) :=\sqrt2\,b(t) \cos\Bl( \Big(k+\f 12\Big) \pi t\Br),\  \ t\in\RR,
 \quad k=0,1,\ldots.\]
 Then the functions
 \[ W_{n,k}(t): =W_{0,k}(t-n),\  \ t\in\RR,
 \quad n\in\Z,\quad k=0,1,\ldots,
\]
 form a real orthonormal basis of ${L_{2}}(\R)$; see \cite[Section~3]{aww}.
 Let  $\Ld:=\Z^s\times \NN_0^s$, where $\NN_0=\{0,1,\ldots\}$.
 For each $\bm{\ell}=(\bm{n},\bm{k})\in\Ld$,  define the tensor product
\[
 W_{\bm{\ell}}(\bm{t}):=\prod_{j=1}^s W_{n_j,k_j}(t_j),\qquad \bm{t}=(t_1,\ldots, t_s)\in\R^s,
\]
where
$\bm{n}=(n_1,\ldots,n_s)\in\Z^s$ and
$\bm{k}=(k_1,\ldots,k_s)\in\NN_0^s$.
Then $\Bl\{ W_{\bm{\ell}}:\  \ \bm{\ell}\in \Ld\Br\}    $ is a real orthonormal basis of ${L_{2}}(\R^s)$. Define
\[c_{\bm{\ell}}(\bm{w}):=\ip{W_{\bm{\ell}}}{\Phi_{\bm{w}}}_{{L_{2}}(\R^s)},\ \    \   {\bm{w}\in\R^{2s}},\   \    \bm{\ell}\in\Ld.\]
where $\Phi_{\bm{w}}$ is given in \eqref{GM1}.

For  $\bm{\ell}=(\bm{ n}, \bm{ k})\in\Ld$ and $\bm{\epsilon}=(\epsilon_1,\ldots,\epsilon_s)\in\{-1,1\}^s$,
set
\begin{align}
 {\bm{\gamma}}_{\bm{\ell}}(\bm{\epsilon}):&=\left(n_1+\f12, \ldots, n_s+\f12, \  \pi\Bl(k_1+\f12\Br) \ep_1, \ldots, \pi\Bl(k_s+\f12\Br) \ep_s\right).
      \label{LC1}
\end{align}

\begin{lemma}\label{LCL1}

With the notation above, the following statements hold.
\begin{enumerate}[\rm (i)]
\item For every constant $A>2$, we have
\begin{equation}\label{LC2}
 |c_{\bm{\ell}}(\bm{w})|
 \le C_A\sum_{\bm{\epsilon}\in\{\pm1\}^s}
       (1+|\bm{w}-\bm{\gamma}_{\bm{\ell}}(\bm{\epsilon})|)^{-A},\   \   \ \forall\bm{\ell}\in\Ld,\  \   \ \forall \bm{w}\in\R^{2s}.
\end{equation}

\item The following identities hold:
\begin{align}
  &W_{\bm{\ell}}
   =\int_{\R^{2s}}c_{\bm{\ell}}(\bm{w})\Phi_{\bm{w}}
                         \dd\lambda_{2s}(\bm{w}),\     \    \   \  \forall \bm{\ell}\in\Ld,\label{LC3}\\[2mm]
& \ip{\Phi_{\bm{w}'}}{\Phi_{\bm{w}}}_{{L_{2}}(\R^s)}
   =\sum_{\bm{\ell}\in\Ld}
           c_{\bm{\ell}}(\bm{w})\overline{c_{\bm{\ell}}(\bm{w}')},\    \    \  \forall \bm{w}, \bm{w}'\in \R^{2s}.\label{LC4}
\end{align}

\end{enumerate}
\end{lemma}
\begin{proof}
For  $\bm{\ell}=(\bm{ n}, \bm{ k})\in\Ld$ and $\bm{\epsilon}\in\{-1,1\}^s$,
write
\eq{ \bm{a}(\bn):=\Bl(n_1+\f12, \ldots, n_s+\f12\Br),\   \   \   \  \bm{b}(\bk, \bm{\epsilon}):= \Bl( \ep_1 \Bl(k_1+\f12\Br)\pi, \ldots, \ep_s \Bl(k_s+\f12\Br)\pi\Br), }
so that $
 {\bm{\gamma}}_{\bm{\ell}}(\bm{\epsilon})=\Bl(\bm{a}(\bn), \  \bm{b}(\bk, \bm{\epsilon})
  \Br)$.

\textup{(i)} Fix $\bm{\ell}=(\bm{n},\bm{k})\in\Ld$
and write $\bm{w}=(\bm{p},\bm{q})$.
 Since
\[ {W}_{n_j,k_j}(t_j) =\f 1{\sqrt{2}} b(t_j-n_j) \Bl( e^{i(k_j+\f12) \pi (t_j-n_j)}+ e^{-i(k_j+\f12) \pi (t_j-n_j)}\Br),\]
we have
\[
 W_{\bm{\ell}}(\bm{t})
 =2^{-s/2}\left(\prod_{j=1}^s b(t_j-n_j)\right)
   \sum_{\bm{\epsilon}\in\{\pm1\}^s}
       \exp\Bigl(i\bm{b}(\bk,\bm{\epsilon})
                       \cdot(\bm{t}-\bm{n})\Bigr).
\]
This implies
\eq{W_{\bm{\ell}}(\bm{t})\overline{\Phi_{\bm{w}}(\bm{t})}  =
2^{-s/2}\pi^{-s/4}e^{i\bm{p}\cdot \bm{q}/2} h_{\bm{n},\bm{p}}(\bm{t}) \sum_{\bm{\epsilon}\in\{\pm1\}^s}
 e^{-i(\bm{q}-\bm{b}(\bk,\bm{\epsilon}))
                       \cdot \bm{t}}
       e^{-i\bm{b}(\bk,\bm{\epsilon})
                       \cdot \bm{n}},}
where
\beq\label{LC5}
 h_{\bm{n},\bm{p}}(\bm{t}):=
       \left(\prod_{j=1}^s b(t_j-n_j)\right)e^{-|\bm{t}-\bm{p}|^2/2},
 \qquad \bm{t}\in\R^s{.}
\enq
It follows that
\begin{align}
 c_{\bm{\ell}}(\bm{w})
 &=\int_{\R^s}W_{\bm{\ell}}(\bm{t}) \overline{\Phi_{\bm{w}}(\bm{t})}  \dd \bm{t}\notag\\
 &=2^{-s/2}\pi^{-s/4}e^{i\bm{p}\cdot \bm{q}/2}
       \sum_{\bm{\epsilon}\in\{\pm1\}^s}
       e^{-i\bm{b}(\bk,\bm{\epsilon})\cdot\bm{n}}\,
       \widehat h_{\bm{n},\bm{p}}
         \left(\frac{\bm{q}-\bm{b}(\bk,\bm{\epsilon})}{2\pi}\right).\label{LC6}
\end{align}
 We next estimate these Fourier transforms.

Since $b$ is supported in $[-1/4,5/4]$, we have
\[
 \operatorname{supp}h_{\bm{n},\bm{p}}
       \subset\bm{n}+[-1/4,5/4]^s.
\]
Using \eqref{LC5}, for any {multi-index} ${\bm{\al}}\in \NN_0^s$
and $\bm{t}\in\bm{n}+[-1/4,5/4]^s$, we have
\eq{ |\p^{\bm{\al}} h_{\bn, \bm{p}}(\bm{t})| \leq C_{s, b,|{\bm{\al}}|} e^{-|\bm{t}-\bm{p}|^2/4}\leq  C_{s, b,|{\bm{\al}}|}\exp\Bl( -\f{|\ba(\bn)-\bm{p}|^2}{8}\Br),
}
where the last step uses
\[ 1+|\bm{t}-\bm{p}|^2 \mathrel{{\asymp_s}} 1+|\ba(\bn)-\bm{p}|^2\   \   \ \forall \bm{t}\in  \operatorname{supp}h_{\bm{n},\bm{p}}.\]
Thus,
for any integer $m\ge 1$ and $\bm{\zeta}\in \RR^s$, we obtain
\eq{|\widehat h_{\bm{n},\bm{p}}(\bm{\zeta})|\leq C_{m,s} (1+|\bm{\zeta}|)^{-m} \max_{|{\bm{\al}}|\leq m}\|\p^{\bm{\al}} h_{\bn, \bm{p}}\|_{{L_{1}}(\R^s)} \leq
 C_{s, b,m}  (1+|\bm{\zeta}|)^{-m} \exp\Bl( -\f{|\ba(\bn)-\bm{p}|^2}{8}\Br).}
Now we choose   $m\ge A$ and substitute this last estimate with
$\bm{\zeta}=(\bm{q}-\bm{b}(\bk,\bm{\epsilon}))/(2\pi)$ into \eqref{LC6}.
{We then  obtain}
\eq{
 |c_{\bm{\ell}}(\bm{w})|
 &\le C_A\sum_{\bm{\epsilon}\in\{\pm1\}^s}
      (1+|\bm{p}-\bm{a}(\bn)|)^{-A}
      (1+|\bm{q}-\bm{b}(\bk,\bm{\epsilon})|)^{-A}\\
      &\leq C_{A,s} {\sum_{\bm{\epsilon}\in\{\pm1\}^s}} ( 1+|\bm{w}-\bm{\gamma}_{\bm{\ell}}(\bm{\epsilon})|)^{-A},}
where the last step uses
\eq{
 1+|\bm{w}-\bm{\gamma}_{\bm{\ell}}(\bm{\epsilon})|
   =1+\sqrt{|\bm{p}-\bm{a}(\bn)|^2
      +|\bm{q}-\bm{b}(\bk,\bm{\epsilon})|^2}\leq (1+|\bm{p}-\bm{a}(\bn)|)(1+|\bm{q}-\bm{b}(\bk,\bm{\epsilon})|).
}
This  proves \eqref{LC2}.

\medskip
\noindent\textup{(ii)}
The decay estimate shows that the integral on the right-hand side of \eqref{LC3} defines a function in ${L_{2}}(\R^s)$. Moreover,
{using Lemma~\ref{GML1}\,\textup{(ii)},
we have},  for any $h\in {L_{2}}(\R^s)$,
\begin{align*}
 \left\langle
       \int_{\R^{2s}}c_{\bm{\ell}}(\bm{w})\Phi_{\bm{w}}
                          \dd\lambda_{2s}(\bm{w}),h\right\rangle_{ {L_{2}}(\R^s)}
 &=\int_{\R^{2s}}\ip{W_{\bm{\ell}}}{\Phi_{\bm{w}}}
           \overline{\ip{h}{\Phi_{\bm{w}}}}\dd\lambda_{2s}(\bm{w})=\ip{W_{\bm{\ell}}}{h}.
\end{align*}
This proves  \eqref{LC3}.
Finally,  the identity \eqref{LC4} follows directly from Parseval's identity and the fact that  $\{W_{\bm{\ell}}:\bm{\ell}\in\Ld\}$ is an  orthonormal
basis of ${L_{2}}(\R^s)$.
\end{proof}

Given $\bm{w}\in \R^{2s}$ and $r>0$,  denote by $Q(\bm{w}, r):=\bm{w}+(-\f r2, \f r2)^{2s}$ the open cube in $\R^{2s}$ with center $\bm{w}$ and side length $r$. Write $Q(r)=Q(0, r)$.
For the remainder of the construction, set
$\sigma:=N^{\f 1{16(s+2)}}$, {$\mathcal I_{\sigma}:=Q(\sigma)$}, and
$\delta:=N^{-1/2}$, as in Section~\ref{GM}. With this choice, $\delta\sigma^2\to0$ and $\delta^2\sigma^8\to0$.
Thus, for each fixed $\kappa_0>0$, Proposition~\ref{GMP1} applies for all
sufficiently large $N$, uniformly in the rotated chart and {over all centers}
satisfying $|\bm{z}|\le\kappa_0\delta\sigma^2$.
{We take $N$ large enough so that $\sigma>200$.}

{For $\bm{w}\in\R^{2s}$ and a nonempty set $\Omega\subset\R^{2s}$, write
\[
 \edist(\bm{w},\Omega):=\inf_{\bm{v}\in\Omega}|\bm{w}-\bm{v}|.
\]
}
For $\bm{\ell}\in\Ld$, write \[
 \Gamma_{\bm{\ell}}
 :=\Bl\{\bm{\gamma}_{\bm{\ell}}(\bm{\epsilon}):
                        \bm{\epsilon}\in\{-1,1\}^s\Br\}.
\]
Define $\Lambda_\sigma$ to be the set of all index vectors
$\bm{\ell}\in\Ld$ for which $\Ga_{\bm{\ell}}\subset Q( \sa -8\sqrt{\sa})$.
{ {The lattice structure of the centers gives}
$
 \#\Lambda_\sigma
 \le C_s\sigma^{2s}.$

{Choosing the decay exponent $A$ sufficiently large in \eqref{LC2} yields the following lemma.}

\begin{lemma}\label{LCL2}
With the notation above,  we have
\begin{align}
 &\sup_{\bm{\ell}\in\Ld}\int_{\R^{2s}}
     |c_{\bm{\ell}}(\bm{w})|\dd\lambda_{2s}(\bm{w})
 +\sup_{\bm{w}\in\R^{2s}}\sum_{\bm{\ell}\in\Ld}
     |c_{\bm{\ell}}(\bm{w})|
 \le C_{s}. \label{LC7}\end{align}
 Furthermore, {for every} $l>2$,
 \begin{align}
& \int_{\edist(\bm{w},\Gamma_{\bm{\ell}})>\sqrt{\sigma}}
     |c_{\bm{\ell}}(\bm{w})|\dd\lambda_{2s}(\bm{w})
 \le C_l\sigma^{-l},\   \   \ \forall \bm{\ell}\in\Ld,  \label{LC8}\\[3mm]
& \sum_{\bm{\ell}\in\Ld\setminus\Lambda_\sigma}
     |c_{\bm{\ell}}(\bm{w})|
 \le C_l\sigma^{-l},\   \   \  \forall \bm{w}\in Q(\sa -12\sqrt{\sa}).
 \label{LC9}
\end{align}
\end{lemma}
\begin{proof}
As $\bm{\ell}$ and the signs vary, the centers form the lattice
$(\Z+\tfrac12)^s\times\pi(\Z+\tfrac12)^s$, each point occurring once.
For $A>2s$ its translates have uniformly bounded sums of
$(1+|\bm{w}-\bm{\gamma}|)^{-A}$. Summing or integrating \eqref{LC2}
gives \eqref{LC7}. For \eqref{LC8}, integrate the same
bound outside balls of radius $\sqrt\sigma$ about the centers.
If a label is omitted, one absolute coordinate of every one of its
centers is at least $\sigma/2-4\sqrt\sigma$, since changing the signs
preserves all absolute coordinates. Thus for $\bm{w}\in Q(\sigma-12\sqrt\sigma)$
every such center is at distance at least $2\sqrt\sigma$.
The integral and the lattice sum over distances at least $\sqrt\sigma$
are both $O_A((\sqrt\sigma)^{2s-A})$. Taking $A>2s+2l$ proves
\eqref{LC8} and \eqref{LC9}.
\end{proof}
}

\subsection{The two grids on the space of circles}\label{LCSub2}

We now partition $\cP$ using two grids: a coarse grid, and a fine grid of cubes on which
Proposition~\ref{GMP1} applies uniformly. We then construct the
global Borel frame section, identify the discarded remainder $\cB$, and
estimate its beam mass uniformly on $\sph^d$. We keep $\sigma$, $\delta$, $Q(\bm{w},r)$, and
$\mathcal I_\sigma=Q(\sigma)$ from Section~\ref{LCSub1}, and work in the block
coordinates $(\bm{\xi},\bm{\tau})\in\R^s\times\R^s$ of
Definition~\ref{BCD1} so that
Lemma~\ref{BCL4}\,\textup{(i)} applies with either
block fixed. For brevity, we write
\[
 P_{\bm{\xi},\bm{\tau}}:=P_{T(\bm{\xi},\bm{\tau})},\qquad (\bm{\xi},\bm{\tau})\in\R^s\times\R^s,
\]
so that $P_0=P_{0,0}$ and every rotated chart takes the form
$(\bm{\xi},\bm{\tau})\mapsto R P_{\bm{\xi},\bm{\tau}}$, where $R\in\SO(d+1)$. Throughout this
subsection, we fix a sufficiently small constant $0<a<(2\sqrt{2s})^{-1}$.

We begin by introducing local charts whose coordinate boxes separate the
two orientations of every great circle, and using them to partition
$\cP$ up to a null set into finitely many disjoint open regions
occurring in orientation-reversed pairs.

\begin{defn}[Orientation-separated block charts]\label{LCD1}
For each
rotation $R\in\SO(d+1)$, the \emph{orientation-separated block chart}
centered at $RP_0$ is the map
\[
 \Psi_R:\R^s\times\R^s\longrightarrow B_\rho(RP_0,2),\qquad
 \Psi_R(\bm{\xi},\bm{\tau}):=R P_{\bm{\xi},\bm{\tau}}.
\]
We call
\[
 \mathcal U_R:=\Psi_R\bigl((-a,a)^{2s}\bigr)
 \qquad\text{and}\qquad
 \mathcal U_R^+:=\Psi_R\bigl((-2a,2a)^{2s}\bigr)
\]
the \emph{inner box} and the \emph{outer box} of $\Psi_R$, respectively.
\end{defn}

Let us summarize some useful properties of the map $\Psi_R$ as follows.
First, since $(\bm{\xi},\bm{\tau})\mapsto T(\bm{\xi},\bm{\tau})$ is an orthogonal bijection,
Lemma~\ref{GCL1} implies that each $\Psi_R$ is a homeomorphism
onto the open ball $B_\rho(RP_0,2)$ with $\Psi_R(0,0)=RP_0$. In particular, $\mathcal U_R$ and
$\mathcal U_R^+$ are open subsets of $\cP$,
\[
 \overline{\mathcal U_R}=\Psi_R([-a,a]^{2s})\subset\mathcal U_R^+
 \qquad\text{and}\qquad
 \partial\mathcal U_R=\Psi_R\bigl(\partial(-a,a)^{2s}\bigr).
\]
Moreover, by Lemma~\ref{GCL1}\,\textup{(ii)},
\beq\label{LC10}
 B_\rho(RP_0,2)\cap\iota\bigl(B_\rho(RP_0,2)\bigr)=\varnothing,
 \qquad \forall\,R\in\SO(d+1).
\enq
Thus, $\mathcal U_R^+$ contains at most one orientation of any great circle.

Second, we claim that \beq\label{LC11}
 B_\rho(RP_0,r)\subset\Psi_R\bigl((-r,r)^{2s}\bigr),
 \qquad\forall r\in(0,\f12],\quad \forall R\in\SO(d+1).
\enq
Indeed, for any $P\in B_\rho(RP_0,\f12)$, using
\eqref{GC2} and the orthogonality of $(\bm{\xi},\bm{\tau})\mapsto T(\bm{\xi},\bm{\tau})$, we obtain
\begingroup 
\beq\label{LC12}
 |\Psi_R^{-1}(P)|=|\Phi^{-1}(R^\T P)|
 \le\frac{\sqrt{2}\,\rho(P,RP_0)}{2-\rho(P,RP_0)}
 \le\rho(P,RP_0).
\enq
This  proves \eqref{LC11}.
\endgroup

Third, since $|T(\bm{\xi},\bm{\tau})|^2=|\bm{\xi}|^2+|\bm{\tau}|^2$ and $0<a<(2\sqrt{2s})^{-1}$,
we have
\[
 |T(\bm{\xi},\bm{\tau})|<1\quad\text{for all }(\bm{\xi},\bm{\tau})\in(-2a,2a)^{2s},
 \qquad
 |T(\bm{\xi},\bm{\tau})|<\tfrac12\quad\text{for all }(\bm{\xi},\bm{\tau})\in[-a,a]^{2s}.
\]
Thus, Lemma~\ref{GCL3} and rotation invariance give that for any $(\bm{\xi},\bm{\tau}),(\bm{\xi}',\bm{\tau}')\in(-2a,2a)^{2s}$,
\beq\label{LC13}
 \f 1 {2\sqrt{2}} |(\bm{\xi},\bm{\tau})-(\bm{\xi}',\bm{\tau}')|
 \leq \rho\bigl(\Psi_R(\bm{\xi},\bm{\tau}),\Psi_R(\bm{\xi}',\bm{\tau}')\bigr)\leq 2\sqrt{2} |(\bm{\xi},\bm{\tau})-(\bm{\xi}',\bm{\tau}')|.
\enq
This together with \eqref{LC11} also implies
\[
 B_\rho(RP_0,a)\subset\mathcal U_R\subset B_\rho(RP_0,4\sqrt{s}\,a)
 \qquad\text{and}\qquad
 \mathcal U_R^+\subset B_\rho(RP_0,8\sqrt{s}\,a),
 \qquad R\in\SO(d+1).
\]

\begin{lemma}[Orientation-symmetric partition]\label{LCL3}
There exist rotations
$R_1,\ldots,R_m\in\SO(d+1)$ with $m\le C_d a^{-2s}$, and open sets
$\mathcal R_1,\ldots,\mathcal R_m\subset\cP$ such that
\begin{enumerate}[\rm (i)]
 \item for every $1\le j\le m$,
 \[
  B_\rho\Bl(R_j P_0, \frac{a}{32\sqrt{s}}\Br)\subset\mathcal R_j\subset\cU_j\subset B_\rho(R_j P_0, 4\sqrt{s}\, a),
 \]
 where $\cU_j=\cU_{R_j}$;
 \item the $2m$ open sets
 $\mathcal R_1,\iota\mathcal R_1,\ldots,\mathcal R_m,\iota\mathcal R_m$
 are pairwise disjoint;
 \item the complement $\cP\setminus\bigcup_{j=1}^m(\mathcal R_j\cup\iota\mathcal R_j)$ has
 $\mu$-measure zero, and satisfies
 \beq\label{LC14}
  \bigcup_{j=1}^m \p \cR_j\subset \cP\setminus\bigcup_{j=1}^m(\mathcal R_j\cup\iota\mathcal R_j)\subset \bigcup_{k=1}^m
  \bigl(\partial\mathcal U_k\cup\iota\partial\mathcal U_k
        \cup\partial\mathcal V_k\cup\iota\partial\mathcal V_k\bigr),
 \enq
 \begingroup where $$\mathcal V_k:=\Psi_{R_k}\left(\Bl(-\frac{a}{32\sqrt{s}},
 \frac{a}{32\sqrt{s}}\Br)^{2s}\right).$$\endgroup

\end{enumerate}
\end{lemma}
\begin{proof}
For simplicity, we set $b_d:=\frac{1}{32\sqrt{s}}\in(0,1)$.
Choose a maximal collection $P_1,\ldots,P_m\in\cP$ satisfying
\[
 \min\bigl\{\rho(P_i,P_j),\,\rho(\iota P_i, P_j)\bigr\}\ge\frac{a}{2}
 \qquad \text{for all}\  \ 1\le i<j\le m,
\]
and pick rotations $R_1,\ldots,R_m\in\SO(d+1)$ such that $R_jP_0=P_j$.
Since $\rho(P_j,\iota P_j)=2\sqrt{2}>a/2$ and $\iota$ is an isometry,
the $2m$ centers $P_1,\iota P_1,\ldots,P_m,\iota P_m$ are pairwise
$(a/2)$-separated. Using \eqref{GC15}, we then obtain
 $m\le C_d a^{-2s}$.
Moreover, by maximality, \eqref{LC11} with $r=a$, and the
fact that $\iota$ is an isometry, we have
\beq\label{LC15}
 \cP=\bigcup_{j=1}^m
      \bigl(B_\rho(P_j,a/2)\cup B_\rho(\iota P_j,a/2)\bigr)
 \subset\bigcup_{j=1}^m(\mathcal U_j\cup\iota\mathcal U_j),
\enq
where $\mathcal U_j:=\mathcal U_{R_j}$.

For each $1\le j\le m$, applying
\eqref{LC11} with $r=b_d a$ yields
\beq\label{LC16}
 B_\rho(R_j P_0,b_d a)\subset\mathcal V_j \subset \overline{\mathcal V_j}=\Psi_{R_j}\bigl([-b_d a,b_d a]^{2s}\bigr)
\subset\mathcal U_{j}.
\enq
We further claim that the $2m$
closed sets $\overline{\mathcal V_j},\iota\overline{\mathcal V_j}$ are
pairwise disjoint. Indeed, by \eqref{LC13}, for any $(\bm{\xi}, \bm{\tau})\in [-b_d a, b_d a]^{2s}$, we have
\[
 \rho\bigl(\Psi_{R_j}(\bm{\xi},\bm{\tau}),P_j\bigr)
 \le 2\sqrt{2}\,|(\bm{\xi},\bm{\tau})|
 \le 4\sqrt{s}\,b_d a=\frac{a}{8}.
\]
This means
 $$\overline{\mathcal V_j}\subset\overline{B_\rho(P_j,a/8)}\   \ \text{ and}\  \
\iota\overline{\mathcal V_j}\subset\overline{B_\rho(\iota P_j,a/8)}.$$
The claim then follows since the $2m$ centers $P_j,\iota P_j$ are $(a/2)$-separated.

Now we define $\mathcal W:=\bigcup_{k=1}^m
       \bigl(\overline{\mathcal V_k}\cup\iota\overline{\mathcal V_k}\bigr),$ and
\[  \mathcal F_0:=\varnothing, \qquad
 \mathcal F_{j}:=\bigcup_{i=1}^{j}
       \bigl(\overline{\mathcal U_i}\cup\iota\overline{\mathcal U_i}\bigr), \qquad j=1,\ldots, m.
\]
These sets are
closed and $\iota$-invariant.
For each integer $1\leq j\leq m$, define
\[
 \mathcal A_j:=\mathcal U_j\setminus(\mathcal W\cup\mathcal F_{j-1}),
 \qquad \text{and}\qquad
 \mathcal R_j:=\mathcal V_j\cup\mathcal A_j.
\]
Clearly, each $\mathcal R_j$ is an
open subset of $\cP$.

\textup{(i)} By definition, \eqref{LC16}, and the inclusion $\mathcal U_j\subset B_\rho(R_jP_0,4\sqrt{s}\,a)$ established above, we have
\[B_\rho(R_j P_0,b_d a)\subset \mathcal V_j\subset\mathcal R_j\subset\mathcal U_j\subset B_\rho(R_jP_0,4\sqrt{s}\,a).\]
This shows \textup{(i)}.

\textup{(ii)} First, by \eqref{LC10}, $\cR_j\cap \iota \cR_j=\emp$ for each $1\leq j\leq m$. Now assume that $1\leq i<j\leq m$ and let $P\in \cR_j\cup\iota \cR_j$. If $P\in \cA_j\cup \iota \cA_j$, then $P\notin \mathcal F_{j-1}\supset\mathcal F_i$. Since $\cR_i\cup \iota \cR_i\subset \cU_i\cup \iota \cU_i\subset \mathcal F_i$, this implies that $P\notin \cR_i\cup \iota \cR_i$. If $P\in \cV_j\cup \iota \cV_j$, then $P\in \cW$, so $P, \iota P \notin \cA_i$. Since the sets $\cV_k$, $\iota \cV_k$ are pairwise disjoint, we also have that $P, \iota P\notin \cV_i$. Hence $P\notin \cR_i\cup \iota \cR_i$. In either case, we have shown that
\[ (\cR_j \cup \iota\cR_j)\cap (\cR_i \cup \iota\cR_i)=\emp,\]
which proves~\textup{(ii)}.

\textup{(iii)} Since the sets $\cR_j$, $\iota \cR_j$ are pairwise disjoint open sets, for any $1\leq j, k\leq m$, we must have
\[ \p \cR_k \cap (\cR_j \cup \iota \cR_j)=\emp.\]
This proves the first inclusion in \eqref{LC14}.

Next, assume that
\[P\in\cP \setminus \bigcup_{k=1}^m
 \bigl(\partial\mathcal U_k\cup\iota\partial\mathcal U_k
       \cup\partial\mathcal V_k\cup\iota\partial\mathcal V_k\bigr).
\]
If $P\in\mathcal W$, then since $P\notin\partial\mathcal V_k\cup\iota\partial\mathcal V_k$ for all $1\leq k\leq m$, we must have
$$P\in \bigcup_{k=1}^m \bigl({\mathcal V_k}\cup\iota {\mathcal V_k}\bigr)\subset \bigcup_{k=1}^m (\cR_k \cup \iota \cR_k).$$
Now assume that $P\notin\cW$. By \eqref{LC15}, we may find an integer $1\leq j\leq m$ such that $P\in \cU_j\cup \iota \cU_j$ and $P\notin \cU_k\cup \iota \cU_k$ for all $1\leq k<j$. Since $P\notin\partial\mathcal U_k\cup\iota\partial\mathcal U_k$ for all $1\leq k\leq m$, this implies that $P\notin \mathcal F_{j-1}$. By the $\iota$-invariance of $\mathcal W\cup\mathcal F_{j-1}$, either $P$ or $\iota P$ belongs to $\cA_j$. This shows that $$P\in \bigcup_{k=1}^m (\cR_k \cup \iota \cR_k).$$ Thus, in either case, we have shown the second inclusion in \eqref{LC14}.

Finally, for every $1\le k\le m$ and $0<r\leq a$, the
cube boundary $\partial(-r,r)^{2s}$ has Lebesgue measure zero in
$\R^{2s}$, so \eqref{GC11}, orthogonality of
$(\bm{\xi},\bm{\tau})\mapsto T(\bm{\xi},\bm{\tau})$, and rotation and reversal invariance of
$\mu$ give
$$\mu\bigl(\Psi_{R_k}(\partial(-r,r)^{2s})\bigr)
=\mu\bigl(\iota\Psi_{R_k}(\partial(-r,r)^{2s})\bigr)=0.$$
This implies that
\eq{\mu\Bl( \cP\setminus\bigcup_{j=1}^m(\mathcal R_j\cup\iota\mathcal R_j)\Br) \leq \mu \left( \bigcup_{k=1}^m
  \bigl(\partial\mathcal U_k\cup\iota\partial\mathcal U_k
        \cup\partial\mathcal V_k\cup\iota\partial\mathcal V_k\bigr)\right)=0.
}
\end{proof}

We next construct coarse and fine grids in each region $\mathcal R_j$,
$1\le j\le m$; the grids in $\iota\mathcal R_j$ will then be obtained
by orientation reversal. In the sequel, we fix a sufficiently small
constant $a\in(0,1)$ depending only on $d$, chosen so that
$4\sqrt{s}\,a<r_0/2$ (where $r_0:=2(\sqrt{2}-1)$); in particular,
$a<(2\sqrt{2s})^{-1}$. Define the fine and coarse side lengths by
$\varepsilon_1:=\delta\sigma$ and $\varepsilon_2:=\delta\sigma^2$,
respectively, where $\sigma:=N^{\f 1{16(s+2)}}$. Thus, as
$N\to\infty$, $\varepsilon_2\to 0$, $\varepsilon_1/\varepsilon_2=\sigma^{-1}\to 0$,
and $\delta/\varepsilon_1=\sigma^{-1}\to 0$. In particular,
$\delta\ll\varepsilon_1\ll\varepsilon_2\ll a$.

Below we will frequently use several estimates established in
Section~\ref{GC}. For the reader's convenience, we summarize
them here:
\begin{enumerate}[\rm 1.]
\item The map $\Phi:T\mapsto P_T$ is a homeomorphism
from $\R^{s\times 2}$ onto $B_\rho(P_0,2)$ such that $\Phi(0)=P_0$ and
\beq\label{LC17}
 |\Phi^{-1}(P)|\le\frac{\sqrt{2}\,\rho(P,P_0)}{2-\rho(P,P_0)},
 \qquad \forall\,P\in B_\rho(P_0,2).
\enq
 Moreover,
with $r_0:=2(\sqrt{2}-1)$,
\[
 B_\rho(P_0,r_0)
 \subset\Bl\{P_T:T\in\R^{s\times 2},\ |T|\le 1\Br\}
 \subset B_\rho(P_0,\sqrt{2}).
\]

\item If $T,S\in\R^{s\times 2}$ and $|T|,|S|\le 1$, then
\begin{equation}\label{LC18}
 \frac{1}{2\sqrt{2}}\,|T-S|\le\rho(P_T,P_S)\le 2\sqrt{2}\,|T-S|.
\end{equation}

\item Let $R_0,R_1\in\SO(d+1)$. If
$P,Q\in B_\rho(R_0P_0,r_0)\cap B_\rho(R_1P_0,r_0)$, then
(by Lemma~\ref{GCL2} applied in both directions
and the orthogonality of $(\bm{\xi},\bm{\tau})\mapsto T(\bm{\xi},\bm{\tau})$)
\beq\label{LC19}
 \f12\Bl|\Psi_{R_0}^{-1}(P)-\Psi_{R_0}^{-1}(Q)\Br|
 \le\Bl|\Psi_{R_1}^{-1}(P)-\Psi_{R_1}^{-1}(Q)\Br|
 \le 2\Bl|\Psi_{R_0}^{-1}(P)-\Psi_{R_0}^{-1}(Q)\Br|.
\enq
\end{enumerate}

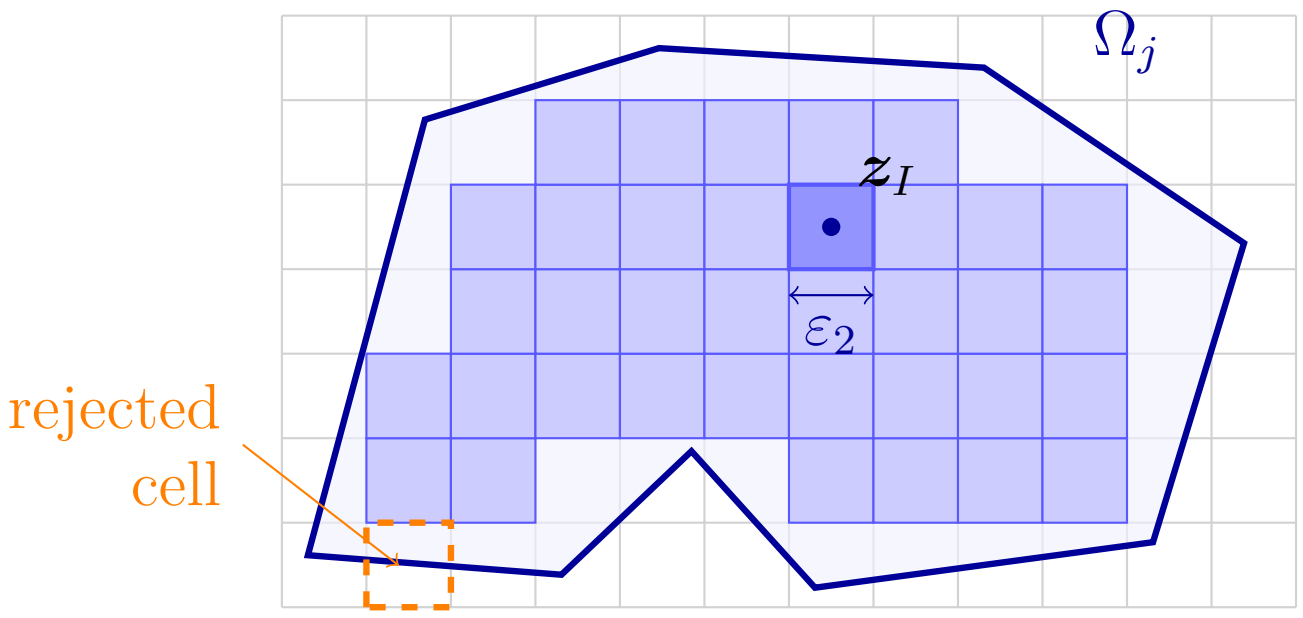
\begin{figure}[htbp]
\centering
\begin{tikzpicture}[scale=.86]
\draw[grayline,step=.65] (0,0) grid (7.8,4.55);
\draw[navy,very thick,fill=pale,fill opacity=.65] (.2,.4)--(1.1,3.75)--(2.9,4.3)--(5.4,4.15)--(7.4,2.8)--(6.7,.5)--(4.1,.15)--(3.15,1.2)--(2.15,.25)--cycle;
\foreach \x/\y in {1/1,1/2,2/1,2/2,2/3,2/4,3/2,3/3,3/4,3/5,4/2,4/3,4/4,4/5,5/2,5/3,5/4,5/5,6/1,6/2,6/3,6/4,6/5,7/1,7/2,7/3,7/4,7/5,8/1,8/2,8/3,8/4,9/1,9/2,9/3,9/4}{
\filldraw[fill=blue!20,draw=blue!65] (.65*\x,.65*\y) rectangle ++(.65,.65);}
\filldraw[old,fill=blue!42] (3.9,2.6) rectangle ++(.65,.65);\fill[navy] (4.225,2.925) circle(2pt);\node[above right] at (4.25,3.0) {$\bm{z}_I$};
\draw[orange,very thick,dashed] (.65,0) rectangle ++(.65,.65);\draw[orange,<-] (.9,.32)--(-.3,1.25) node[left,align=right]{rejected\\cell};
\node[navy] at (6.5,4.35) {$\Omega_j$};
\draw[<->,navy] (3.9,2.4)--(4.55,2.4) node[midway,below] {$\varepsilon_2$};
\end{tikzpicture}
\caption{The coarse grid in $\Omega_j$. A blue cell is retained when its closure lies inside $\Omega_j$. The dashed cell meets the boundary. The dot marks the center $\bm{z}_I$ of a retained cell.}\label{LCF1}
\end{figure}

Fix $1\le j\le m$ and the open set
$\mathcal R_j\subset\Psi_{R_j}\bigl((-a,a)^{2s}\bigr)$ given in
Lemma~\ref{LCL3}. Let
$\Omega_j:=\Psi_{R_j}^{-1}(\mathcal R_j)$ be its coordinate domain.
Then $\Omega_j$ is an open subset of $(-a,a)^{2s}$, though it need not
be a cube or even connected. Since
$B_\rho(R_jP_0,b_da)\subset\mathcal R_j$, \eqref{LC18} implies that
\[
 \Bl(-\f{b_da}{4\sqrt{s}},\f{b_da}{4\sqrt{s}}\Br)^{2s}
 \subset\Omega_j\subset(-a,a)^{2s}.
\]
In $\R^{2s}$, we use grid cubes $\varepsilon_2 \bm{k}+[0,\varepsilon_2)^{2s}$,
$\bm{k}\in\Z^{2s}$, of side length $\varepsilon_2$. Retain only those open
cells whose closures are contained in $\Omega_j$:
\[
 \mathcal Q_j:=\Bl\{\varepsilon_2 \bm{k}+(0,\varepsilon_2)^{2s}:
 \bm{k}\in\Z^{2s},\ \varepsilon_2 \bm{k}+[0,\varepsilon_2]^{2s}\subset\Omega_j\Br\}.
\]
Figure~\ref{LCF1} shows the retained cells. For each $I\in\mathcal Q_j$, define $\wh I:=\Psi_{R_j}(I)$. Then
$\{\wh I:I\in\mathcal Q_j\}$ is a finite collection of pairwise disjoint
open subsets of $\mathcal R_j$, called the \emph{retained coarse cubes}.

Each retained cell $I=\varepsilon_2 \bm{k}+(0,\varepsilon_2)^{2s}\in\mathcal Q_j$
has center $\bm{z}_I:=\varepsilon_2(\bm{k}+\f12\bm{1})$, where
$\bm{1}=(1,\ldots,1)\in\R^{2s}$. Thus, for each $I\in\mathcal Q_j$,
$I=\bm{z}_I+(-\varepsilon_2/2,\varepsilon_2/2)^{2s}$ and
$\wh I=\{\Psi_{R_j}(\bm{z}_I+\bm{w}):\bm{w}\in(-\varepsilon_2/2,\varepsilon_2/2)^{2s}\}$.

\begin{figure}[htbp]
\centering
\begin{tikzpicture}[scale=.87]
\draw[grayline,dashed,thick] (-2.45,-2.45) rectangle (2.45,2.45);
\draw[old,fill=pale] (-1.98,-1.55)--(1.98,-1.86)--(1.69,1.96)--(-1.70,1.62)--cycle;
\begin{scope}\clip (-1.98,-1.55)--(1.98,-1.86)--(1.69,1.96)--(-1.70,1.62)--cycle;\draw[step=.45,grayline] (-2.7,-2.7) grid (2.7,2.7);\end{scope}
\foreach \x in {-3,-2,-1,0,1,2}{\foreach \y in {-3,-2,-1,0,1,2}{\filldraw[fill=teal!14,draw=teal!60] (.45*\x,.45*\y) rectangle ++(.45,.45);}}
\draw[orange,thick,dashed] (-.70,-.70) rectangle (.70,.70);
\filldraw[new,fill=teal!42] (.9,.45) rectangle ++(.45,.45);\fill[teal] (1.125,.675) circle(2pt);
\fill[navy] (0,0) circle(2.2pt);\node[below left] at (0,0) {$0$};
\draw[flow] (2.83,1.32)--(1.12,.68) node[pos=0,right,align=left] {fine center\\$\bm{z}_J$};
\draw[orange,<-] (-.7,.7)--(-2.7,1.5) node[left,align=right] {inner\\box};
\draw[grayline,<-] (2.45,-2.1)--(2.8,-2.1) node[right] {outer box};
\node[navy] at (0,2.72) {$A_I=\bm{f}_I(I)$};
\end{tikzpicture}
\caption{The recentered domain $A_I$ and the coordinate boxes in \eqref{LC21}. The blue boundary is the image of $\partial I$. The shaded fine cells have closure inside $A_I$.}\label{LCF2}
\end{figure}
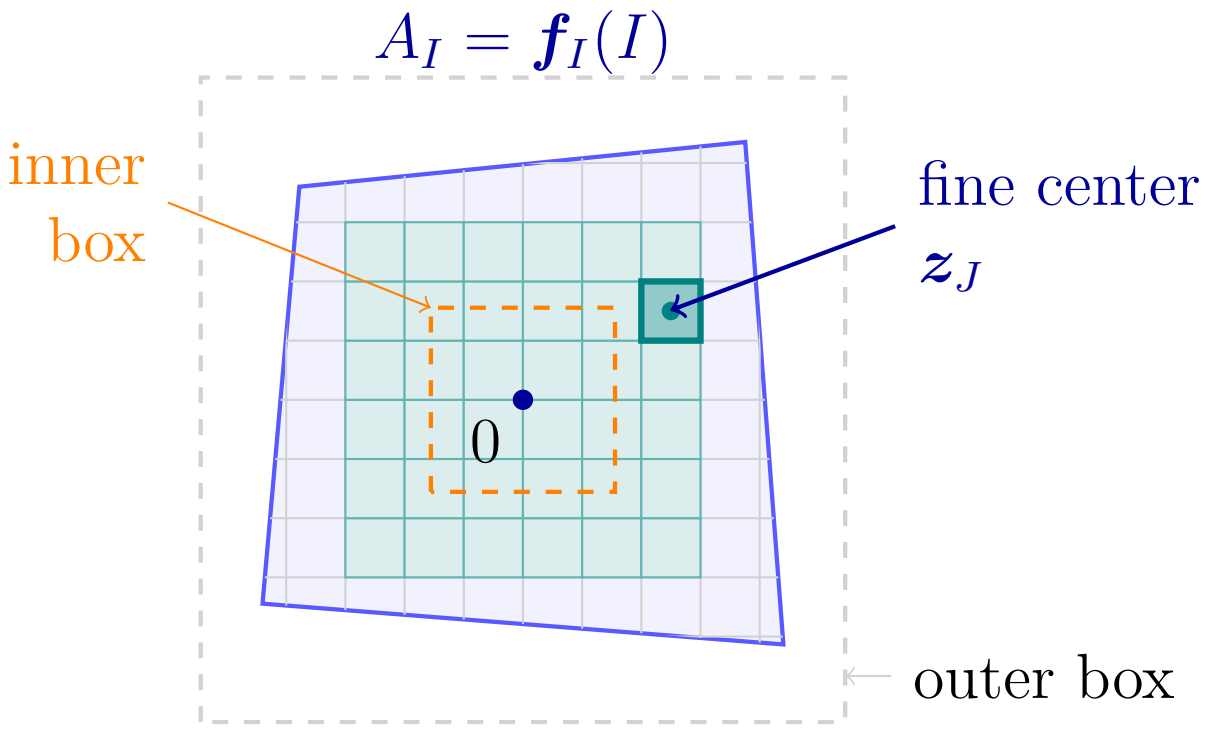

Now fix $I\in\mathcal Q_j$. We call $\Psi_{R_j}(\bm{z}_I)$
the \emph{center} of the retained coarse cube $\wh I$. Choose
$R_I\in\SO(d+1)$ such that $R_IP_0=\Psi_{R_j}(\bm{z}_I)$.
Then \eqref{LC18} implies that
\beq\label{LC20}
 \wh I\subset B_\rho(R_IP_0,2\sqrt{s}\,\varepsilon_2).
\enq
Thus, for all sufficiently large $N$, we may use the new block chart
$\Psi_{R_I}:\R^s\times\R^s\to B_\rho(R_IP_0,2)$ centered at $R_IP_0$
to represent elements of $\overline{\wh I}$. In this new chart, all
points of $\overline{\wh I}$ are close to the new center $R_IP_0$. Let
$A_I:=\Psi_{R_I}^{-1}(\wh I)$. The recentered domain $A_I$ need not
be a cube, since it is the image of a Euclidean cube under a generally
nonlinear coordinate transition map. Nevertheless, this distorted cube
lies between the two coordinate cubes shown in Figure~\ref{LCF2}, namely
\beq\label{LC21}
 (-c_1\varepsilon_2,c_1\varepsilon_2)^{2s}\subset A_I\subset(-c_2\varepsilon_2,c_2\varepsilon_2)^{2s},
 \qquad\text{where } c_1:=\f{1}{4\sqrt{2s}}\text{ and } c_2:=2\sqrt{s}.
\enq

To prove \eqref{LC21}, take $N$ sufficiently large so that
$2\sqrt{s}\,\varepsilon_2<\f12$ and $\varepsilon_2<r_0/2$.
Applying \eqref{LC17} to $\bm{z}'=\Psi_{R_I}^{-1}(P)\in A_I$ with
$P\in\wh I$, we obtain
\[
 |\bm{z}'|=|T(\bm{z}')|\le\f{\sqrt{2}\,\rho(P,R_IP_0)}{2-\rho(P,R_IP_0)}
 \le\rho(P,R_IP_0)<2\sqrt{s}\,\varepsilon_2,
\]
implying $A_I\subset(-c_2\varepsilon_2,c_2\varepsilon_2)^{2s}$.
Conversely, let $\bm{z}'\in(-c_1\varepsilon_2,c_1\varepsilon_2)^{2s}$ and
$P:=\Psi_{R_I}(\bm{z}')$. Since
$|\bm{z}'|<\sqrt{2s}\,c_1\varepsilon_2=\f{\varepsilon_2}{4}<1$,
\eqref{LC18} implies that
\[
 \rho(P,R_IP_0)=\rho(P_{T(\bm{z}')},P_0)\le 2\sqrt{2}\,|\bm{z}'|
 <4c_1\sqrt{s}\,\varepsilon_2<\varepsilon_2<r_0.
\]
Since $R_IP_0=\Psi_{R_j}(\bm{z}_I)$ and $\bm{z}_I\in(-a,a)^{2s}$,
we also have
\[
 \rho(R_IP_0,R_jP_0)=\rho(P_{T(\bm{z}_I)},P_0)
 \le 2\sqrt{2}\,|\bm{z}_I|\le 4\sqrt{s}\,a<\f{r_0}{2}.
\]
Consequently,
\[
 \begin{aligned}
 R_IP_0 &\in B_\rho(R_IP_0,r_0)\cap B_\rho(R_jP_0,r_0),\\
 P &\in B_\rho(R_IP_0,\varepsilon_2)
 \subset B_\rho(R_jP_0,\varepsilon_2+4\sqrt{s}\,a)
 \subset B_\rho(R_jP_0,r_0).
 \end{aligned}
\]
Thus there exists a unique $\bm{z}\in\R^s\times\R^s$ such
that $P=\Psi_{R_j}(\bm{z})$ and  $|\bm{z}|\le 1$.
Applying \eqref{LC19} to $P=\Psi_{R_I}(\bm{z}')=\Psi_{R_j}(\bm{z})$ and
$Q=R_IP_0=\Psi_{R_I}(0)=\Psi_{R_j}(\bm{z}_I)$, we obtain
\[
 |\bm{z}-\bm{z}_I|\le 2|\bm{z}'-0|<2\sqrt{2s}\,c_1\varepsilon_2=\f{\varepsilon_2}{2}.
\]
Hence $\bm{z}\in I$, so $P=\Psi_{R_I}(\bm{z}')\in\wh I$ and $\bm{z}'\in A_I$. This
proves $(-c_1\varepsilon_2,c_1\varepsilon_2)^{2s}\subset A_I$.

Now define the coordinate transition map
$\bm{f}_I:=\Psi_{R_I}^{-1}\circ\Psi_{R_j}$. Since
$\overline{\wh I}\subset B_\rho(R_IP_0,2)$ and the latter is open,
$\bm{f}_I$ is a homeomorphism on a neighborhood of the
closed cube $\overline{I}$ and $\bm{f}_I(I)=A_I$.
\begingroup 
Moreover, for all sufficiently large $N$, we have
$\overline{\wh I}\subset B_\rho(R_jP_0,r_0)\cap B_\rho(R_IP_0,r_0)$
(since $4\sqrt{s}\,a<r_0/2$ and $2\sqrt{s}\,\varepsilon_2<r_0$).
Applying \eqref{LC19} directly therefore yields, for all
$\bm{z}_1,\bm{z}_2\in\overline{I}$,
\beq\label{LC22}
 \f12|\bm{z}_1-\bm{z}_2|\le |\bm{f}_I(\bm{z}_1)-\bm{f}_I(\bm{z}_2)|\le 2|\bm{z}_1-\bm{z}_2|.
\enq
\endgroup

Now retain all open fine coordinate cells
$J:=\varepsilon_1\bigl(\bm{k}'+(0,1)^{2s}\bigr)$, $\bm{k}'\in\Z^{2s}$,
such that $\overline J\subset A_I$. The images $Q=\Psi_{R_I}(J)$ of
these retained coordinate cells are pairwise disjoint open subsets of
$\wh I$, which we call the \emph{retained fine cubes}.

\begin{lemma}\label{LCL4}
For all sufficiently large integers $N$, every
$1\le j\le m$, and every $I\in\mathcal Q_j$, the following statements hold.
\begin{enumerate}[\rm (i)]
 \item Every $P\in\overline{\wh I}$ has unique recentered block coordinates
 $(\bm{\xi}',\bm{\tau}')=\Psi_{R_I}^{-1}(P)$ satisfying
 \[
  |(\bm{\xi}',\bm{\tau}')|\le\rho(P,R_IP_0)
       \le 2\sqrt{s}\,\varepsilon_2<\tfrac12.
 \]
 Moreover, the coordinate transition
 $\bm{f}_I:=\Psi_{R_I}^{-1}\circ\Psi_{R_j}$ is bi-Lipschitz on $\overline I$
 and satisfies \eqref{LC22}.

 \item Taken over all $1\le j\le m$ and all $I\in\mathcal Q_j$,
 the retained fine cubes $Q$ form a finite collection of pairwise disjoint
 open subsets of $\bigcup_{j=1}^m\mathcal R_j$. In the recentered
 $(\bm{p},\bm{q})$-coordinates $\bm{w}(T')$ associated with the block chart $\Psi_{R_I}$,
 the image of each $Q\subset\wh I$ is
 \[
  Q(\bm{z}_Q,\varepsilon_1)=\bm{z}_Q+\delta\mathcal I_\sigma\qquad\text{with}\  \
  |\bm{z}_Q|\le 2\sqrt{s}\,\delta\sigma^2.
 \]

 \item Parametrize $Q$ by
 \[
  P(\bm{w}):=R_IP_{T'},\qquad\text{with}\   \  \bm{w}(T')=\bm{z}_Q+\delta \bm{w},\  \ \text{and}\  \
   \bm{w}\in\mathcal I_\sigma.
 \]
 Use the frames $\eta_{\bm{z}_Q}(\bm{w})$, beams $\phi_{\bm{z}_Q}(\bm{w})$, and density
 $b_{\bm{z}_Q}(\bm{w})$ from Section~\ref{GM} with $R_0=R_I$ and $\bm{z}=\bm{z}_Q$.
 All conclusions of Proposition~\ref{GMP1} then hold uniformly
 over the retained fine cubes.
\end{enumerate}
\end{lemma}

\begin{proof}
\textup{(i)} The first assertion follows directly from \eqref{LC20}
and \eqref{LC17}. The second assertion has
already been proven.

\textup{(ii)} Pairwise disjointness follows from
Lemma~\ref{LCL3}\,\textup{(ii)} together with the disjointness
of the coarse cubes within each $\mathcal R_j$ and of the fine cells
within each $A_I$. To show the second assertion, let
$Q=\Psi_{R_I}(J)$ be a retained fine cube of $I$,
where $J=\bm{z}_J+(-\varepsilon_1/2,\varepsilon_1/2)^{2s}$ and
$\overline J\subset A_I$. Then
\[
 \Psi_{R_I}^{-1}(Q)
 =\Bl\{(\bm{\xi}',\bm{\tau}'):(\bm{\xi}',\bm{\tau}')\in \bm{z}_J+\delta\mathcal I_\sigma\Br\}.
\]
By Definition~\ref{BCD1}, $(\bm{\xi}',\bm{\tau}')$ is a
permutation of the entries of $\bm{w}(T')=(\bm{p},\bm{q})$. Since $\mathcal I_\sigma$
is invariant under this permutation, the $(\bm{p},\bm{q})$-image of the retained
fine cube $Q$ is $Q(\bm{z}_Q,\varepsilon_1)=\bm{z}_Q+\delta\mathcal I_\sigma$,
where $\bm{z}_Q$ is the corresponding permutation of $\bm{z}_J$.
Since $\Psi_{R_I}(\bm{z}_J)\in Q\subset\wh I$, it follows
by part~\textup{(i)} that
\[
 |\bm{z}_Q|=|\bm{z}_J|\le 2\sqrt{s}\,\varepsilon_2=2\sqrt{s}\,\delta\sigma^2.
\]

\textup{(iii)} Since $\sigma\ge 1$ and $\delta\sigma^2\to 0$ as
$N\to\infty$, part~\textup{(ii)} verifies the hypotheses of
Proposition~\ref{GMP1} with $R_0=R_I$, $\bm{z}=\bm{z}_Q$, and
$\kappa_0=2\sqrt{s}$, uniformly over all retained fine cubes.
\end{proof}

For each retained fine cube $Q$, form its orientation-reversed copy
$Q^*:=\iota Q$, parametrized by $\bm{w}\mapsto\iota P(\bm{w})$ with frame
$\iota\eta_{\bm{z}_Q}(\bm{w})$. Letting $\eta_0$ be the Borel section from
Lemma~\ref{TSL2}\,\textup{(iii)}, we define a global section
$\eta:\cP\to V_2^d$ for this degree $N$ by
\[
 \eta(P):=
 \begin{cases}
  \eta_{\bm{z}_Q}(\bm{w}), & P=P(\bm{w})\in Q,\\
  \iota\eta_{\bm{z}_Q}(\bm{w}), & P=\iota P(\bm{w})\in Q^*,\\
  \eta_0(P), & \text{otherwise}.
 \end{cases}
\]
From each retained fine cube $Q$, we remove a boundary collar of width
$6\sqrt\sigma$ in rescaled coordinates (corresponding to width
$6\sqrt\sigma\,\delta$ in the recentered chart) by defining its
\emph{trimmed interior}
\[
 Q^{\mathrm{in}}:=\bigl\{P(\bm{w}):\bm{w}\in Q(\sigma-12\sqrt\sigma)\bigr\},
\]
and we define the \emph{discarded region} of $\cP$ by
\[
 \cB:=\cP\setminus\bigcup_Q\bigl(Q^{\mathrm{in}}\cup\iota Q^{\mathrm{in}}\bigr),
\]
where the union runs over all retained fine cubes $Q$. Thus $\cB$ is
invariant under $\iota$ and consists of all circles missed by the coarse
or fine grids, together with the boundary strips
$Q\setminus Q^{\mathrm{in}}$ and their reversed copies.

\begin{lemma}[Global Borel section and boundary separation]\label{LCL5}
There exists a constant $c_d>0$ depending only on $d$ such that, for all
sufficiently large $N$, the following statements hold:
\begin{enumerate}[\rm (i)]
 \item All retained fine cubes $Q$ and their reversed copies
 $Q^*=\iota Q$ are pairwise disjoint open subsets of $\cP$. The section
 $\eta:\cP\to V_2^d$ is Borel measurable with $\pi_1(\eta(P))=P$ for all
 $P\in\cP$, and its associated beams satisfy
 \[
  \phi_{P(\bm{w})}=\phi_{\bm{z}_Q}(\bm{w}),\qquad
  \phi_{\iota P(\bm{w})}=\overline{\phi_{\bm{z}_Q}(\bm{w})},\qquad
  \bm{w}\in\mathcal I_\sigma.
 \]

 \item For every retained fine cube $Q$ and every $\bm{w}\in\mathcal I_\sigma$,
 \begin{equation}\label{LC23}
  \inf_{P'\in\cP\setminus Q}\rho(P(\bm{w}),P')
    \ge c_d\delta\edist(\bm{w},\partial\mathcal I_\sigma).
 \end{equation}

 \item In particular, for every retained fine cube $Q$:
 \begin{enumerate}[\rm (a)]
  \item Every $P(\bm{w})\in Q^{\mathrm{in}}$ satisfies
  $\edist(\bm{w},\partial\mathcal I_\sigma)>6\sqrt\sigma$, so
  \eqref{LC9} holds on $Q^{\mathrm{in}}$ and
  \[
   \inf_{P'\in\cP\setminus Q}\rho(P(\bm{w}),P')
      \ge 6c_d\delta\sqrt\sigma.
  \]
  \item For every $\bm{\ell}\in\Lambda_\sigma$, we have
  $\Gamma_{\bm{\ell}}\subset Q(\sigma-8\sqrt\sigma)$, so every
  $\bm{\gamma}\in\Gamma_{\bm{\ell}}$ satisfies
  $\edist(\bm{\gamma},\partial\mathcal I_\sigma)>4\sqrt\sigma$. Consequently,
  any $\bm{w}\in\R^{2s}$ with
  $\edist(\bm{w},\Gamma_{\bm{\ell}})\le\sqrt\sigma$ lies in
  $\mathcal I_\sigma$ and satisfies
  $\inf_{P'\in\cP\setminus Q}\rho(P(\bm{w}),P')\ge 3c_d\delta\sqrt\sigma$.
 \end{enumerate}
 Since $\iota$ is an isometry of $(\cP,\rho)$, the same estimates in
 \textup{(ii)} and \textup{(iii)} hold on every reversed cube $Q^*$.
\end{enumerate}
\end{lemma}

\begin{proof}
\textup{(i)} Because the regions $\mathcal R_j$ and $\iota\mathcal R_j$
from Lemma~\ref{LCL3} are pairwise disjoint and the retained
fine cubes $Q\subset\bigcup_{j=1}^m\mathcal R_j$ are pairwise disjoint
open sets by Lemma~\ref{LCL4}\,\textup{(ii)}, all open cubes
$Q$ and $Q^*$ are pairwise disjoint. Because there are finitely many
such open sets and the local frames are continuous on each cube, $\eta$
is Borel measurable. The identities $\pi_1(\eta(P))=P$ and
$\phi_{\iota P(\bm{w})}=\overline{\phi_{\bm{z}_Q}(\bm{w})}$ follow from
\eqref{GM7} and $\phi_{\iota\eta}=\overline{\phi_\eta}$.

\begingroup 
\textup{(ii)} Let $I\in\mathcal Q_j$ be the coordinate cube with
$Q\subset\wh I$. In its recentered chart $\Psi_{R_I}$, we have
$P(\bm{w})=R_I P_T$ with $\bm{w}(T)=\bm{z}_Q+\delta \bm{w}$, $|T|<1$, and
$\rho(P(\bm{w}),R_I P_0)\le\kappa_1\varepsilon_2<\frac14$ for all
sufficiently large $N$. Take $P'\in\cP\setminus Q$. If
$\rho(P(\bm{w}),P')<\frac14$, then $\rho(R_I^\T P',P_0)<\frac12$.
By \eqref{LC12}, $P'=R_I P_{T'}$ with
$|T'|\le\rho(R_I^\T P',P_0)<\frac12$ and
$\bm{w}(T')\notin \bm{z}_Q+\delta\mathcal I_\sigma$. Thus \eqref{GC7} and
orthogonality of $T\mapsto \bm{w}(T)$ give
\endgroup
\[
 \rho(P(\bm{w}),P')=\rho(P_T,P_{T'})\ge c_d|T-T'|=c_d|\bm{w}(T)-\bm{w}(T')|
   \ge c_d\delta\edist(\bm{w},\partial\mathcal I_\sigma).
\]
If instead $\rho(P(\bm{w}),P')\ge\frac14$, the same bound holds automatically
for large $N$ because
$c_d\delta\edist(\bm{w},\partial\mathcal I_\sigma)\le c_d\varepsilon_1/2\to 0$.
Taking the infimum over $P'\in\cP\setminus Q$ proves \eqref{LC23}.

\textup{(iii)} Part~\textup{(a)} follows directly from the definition of
$Q^{\mathrm{in}}$, \eqref{LC9}, and \eqref{LC23}. For
part~\textup{(b)}, every $\bm{\ell}\in\Lambda_\sigma$ satisfies
$\Gamma_{\bm{\ell}}\subset Q(\sigma-8\sqrt\sigma)$, so every
$\bm{\gamma}\in\Gamma_{\bm{\ell}}$ has
$\edist(\bm{\gamma},\partial\mathcal I_\sigma)>4\sqrt\sigma$. Hence any
$\bm{w}\in\R^{2s}$ with $\edist(\bm{w},\Gamma_{\bm{\ell}})\le\sqrt\sigma$
belongs to $\mathcal I_\sigma$ with
$\edist(\bm{w},\partial\mathcal I_\sigma)>3\sqrt\sigma$, and
\eqref{LC23} yields the stated lower bound. Finally, since
$\iota$ preserves $\rho$, the identical separation bounds hold on $Q^*$.
\end{proof}

We now bound the beam mass $\int_{\cB}w_{\bm{x}}(P)\dd\mu(P)$ uniformly in
$\bm{x}\in\sph^d$. Because $w_{\bm{x}}(P)=|\phi_P(\bm{x})|^2$ reaches height
$c_N^2\asymp\delta^{-s}$ on circles near $\bm{x}$, multiplying $\mu(\cB)$ by
$\|w_{\bm{x}}\|_\infty$ is far too crude. Instead, we integrate out one
coordinate block at a time using
Lemma~\ref{BCL4}\,\textup{(i)} to absorb the factor
$\delta^{-s}$.

\begin{lemma}\label{LCL6}
There exists $\kappa_d>0$ such that, for every $\bm{x}\in\sph^d$,
$R\in\SO(d+1)$, and fixed $\bm{\tau}\in\R^s$,
\[
 \int_{\{\bm{\xi}:\,|T(\bm{\xi},\bm{\tau})|\le 1\}}
       w_{\bm{x}}\bigl(R P_{\bm{\xi},\bm{\tau}}\bigr)\dd\bm{\xi}\le\kappa_d.
\]
The same assertion holds with $\bm{\xi}$ and $\bm{\tau}$ interchanged.
\end{lemma}

\begin{proof}
Fix $\bm{\tau}\in\R^s$ and, for each integer $j\ge 0$, set
\[
 E_j:=\bigl\{\bm{\xi}\in\R^s:\ |T(\bm{\xi},\bm{\tau})|\le 1,\quad
 j\delta\le\dist(\bm{x},\gamma_{R P_{\bm{\xi},\bm{\tau}}})<(j+1)\delta\bigr\}.
\]
By \eqref{GB6} and Lemma~\ref{BCL4}\,\textup{(i)},
\[
 w_{\bm{x}}\bigl(R P_{\bm{\xi},\bm{\tau}}\bigr)
       \le C_d\delta^{-s}e^{-j^2}\quad(\bm{\xi}\in E_j),\qquad
 |E_j|\le C_d\bigl((j+1)\delta\bigr)^s,
\]
where $|E_j|$ denotes $s$-dimensional Lebesgue measure. Summing over
$j\ge 0$ gives
\[
 \int_{\{\bm{\xi}:\,|T(\bm{\xi},\bm{\tau})|\le 1\}}
       w_{\bm{x}}\bigl(R P_{\bm{\xi},\bm{\tau}}\bigr)\dd\bm{\xi}
 \le C_d^2\delta^{-s}\sum_{j=0}^\infty
       e^{-j^2}\bigl((j+1)\delta\bigr)^s
 \le\kappa_d.
\]
The argument with $\bm{\xi}$ fixed is identical.
\end{proof}

\begin{proposition}\label{LCP1}
For all sufficiently large $N$ and every $\bm{x}\in\sph^d$, the beam mass of
the discarded region satisfies
\begin{equation}\label{LC24}
   \int_{\cB}w_{\bm{x}}(P)\dd\mu(P)
       \le C\bigl(\varepsilon_2+\varepsilon_1/\varepsilon_2
                  +\sqrt{\sigma}\,\delta/\varepsilon_1\bigr).
\end{equation}
Here $C$ may depend on $d$ and the fixed parameter $a$, but not on $N$ or $\bm{x}$.
With $\varepsilon_1=\delta\sigma$ and $\varepsilon_2=\delta\sigma^2$, this yields
\[
 \int_{\cB}w_{\bm{x}}(P)\dd\mu(P)
   \le C\bigl(\delta\sigma^2+\sigma^{-1}+\sigma^{-1/2}\bigr)
   \le C\sigma^{-1/2}.
\]
\end{proposition}

\begin{proof}
In any rotated block chart $\Psi_{R}$, \eqref{GC11} and the
orthogonality of $(\bm{\xi},\bm{\tau})\mapsto T(\bm{\xi},\bm{\tau})$ give
$\dd\mu(R P_{\bm{\xi},\bm{\tau}})=g(T(\bm{\xi},\bm{\tau}))\dd\bm{\xi}\dd\bm{\tau}$, with $g$
uniformly bounded for $|T|\le 1$. Integrating first over $\bm{\xi}$ via
Lemma~\ref{LCL6}, we see that for every measurable
$E\subset\R^s$,
\[
 \int_E\int_{\{\bm{\xi}:\,|T(\bm{\xi},\bm{\tau})|\le 1\}}
   w_{\bm{x}}\bigl(R P_{\bm{\xi},\bm{\tau}}\bigr)g(T(\bm{\xi},\bm{\tau}))\dd\bm{\xi}\dd\bm{\tau}
   \le C|E|.
\]
In particular, if one coordinate of $\bm{\tau}$ lies in a measurable set of
length at most $b$ and the remaining $s-1$ coordinates of $\bm{\tau}$ lie in
intervals of length at most $u$, the integral is at most $Cbu^{s-1}$.
The same strip bound holds with the roles of $\bm{\xi}$ and $\bm{\tau}$
interchanged.

By Lemma~\ref{LCL3}\,\textup{(ii)}--\textup{(iii)}, the set
$\cP\setminus\bigcup_{j=1}^m(\mathcal R_j\cup\iota\mathcal R_j)$ has
$\mu$-measure zero. Since $\iota\cB=\cB$, $w_{\bm{x}}(\iota P)=w_{\bm{x}}(P)$, and
$\iota_*\mu=\mu$, we have
\[
 \int_{\cB}w_{\bm{x}}(P)\dd\mu(P)
 =2\int_{\cB\cap\bigcup_{j=1}^m\mathcal R_j}w_{\bm{x}}(P)\dd\mu(P).
\]
Ignoring coarse and fine grid faces (which have $\mu$-measure zero), the
set $\cB\cap\bigcup_{j=1}^m\mathcal R_j$ decomposes into three parts:
the circles $\cB_1$ missed by the retained coarse cubes, the circles
$\cB_2$ inside retained coarse cubes missed by the retained fine cubes,
and the boundary collars $\cB_3=\bigcup_Q(Q\setminus Q^{\mathrm{in}})$.

\medskip
\noindent\emph{(i) Circles missed by the coarse grid ($\cB_1$).}
If $P\in\cB_1\cap\mathcal R_j$, then the closure of the coarse grid cube
in $\R^{2s}$ containing $\Psi_{R_j}^{-1}(P)$ meets $\partial\Omega_j$,
so $\Psi_{R_j}^{-1}(P)$ lies within Euclidean distance
$\sqrt{2s}\,\varepsilon_2$ of $\partial\Omega_j$. By \eqref{GC7} and
Lemma~\ref{LCL3}\,\textup{(iii)}, $P$ lies within
$\rho$-distance $C_d\varepsilon_2$ of
$\mathcal E_i=\partial\mathcal U_i\cup\partial\mathcal V_i$ or
$\iota\mathcal E_i$ for some $1\le i\le m$, where $\mathcal U_i$ and $\mathcal V_i$ are as in Lemma~\ref{LCL3}. In the latter case,
applying $\iota$ preserves both $\rho$ and $w_{\bm{x}}\dd\mu$ and reduces to a
point within $\rho$-distance $C_d\varepsilon_2$ of $\mathcal E_i$.

For any $Q=\Psi_{R_i}(\bm{\xi},\bm{\tau})\in\mathcal E_i$,
since $\mathcal E_i\subset\overline{\mathcal U_i}$, we have $|T(\bm{\xi},\bm{\tau})|<\frac12$;
since $\det(I_2+T^\T T)\le\bigl(1+|T|^2/2\bigr)^2$, \eqref{GC3} and
\eqref{GC4} yield
$\rho(R_i^\T Q,P_0)^2\le 2|T(\bm{\xi},\bm{\tau})|^2<\frac12$, so
$\rho(R_i^\T Q,P_0)<1/\sqrt{2}$. Hence, for all sufficiently large $N$,
any $P$ with $\rho(P,Q)\le C_d\varepsilon_2$ satisfies
$\rho(R_i^\T P,P_0)<\frac34$, so \eqref{GC2} gives $P=R_i P_{T'}$
with $|T'|<1$, and \eqref{GC7} places $\Psi_{R_i}^{-1}(P)$ inside
$(-2a,2a)^{2s}$ within Euclidean distance $O(\varepsilon_2)$
of one of the $8s$ faces of $(-a,a)^{2s}$ and
$\bigl(-\frac{a}{32\sqrt{s}},\frac{a}{32\sqrt{s}}\bigr)^{2s}$. Applying the strip bound in $\Psi_{R_i}$
with $b=O(\varepsilon_2)$ and $u=O(1)$ and summing over the finitely
many boxes and faces gives
\[
 \int_{\cB_1}w_{\bm{x}}(P)\dd\mu(P)\le C\varepsilon_2.
\]

\medskip
\noindent\emph{(ii) Circles in a coarse cube missed by the fine grid ($\cB_2$).}
\begingroup 
If $P\in\cB_2\cap\wh I$ with $I\in\mathcal Q_j$, then the closure
of the fine grid cube containing $\Psi_{R_I}^{-1}(P)$ meets
$\partial(\Psi_{R_I}^{-1}(\wh I))$. Its diameter is
$\sqrt{2s}\,\varepsilon_1$, so
\[
 \edist\bigl(\Psi_{R_I}^{-1}(P),
       \partial(\Psi_{R_I}^{-1}(\wh I))\bigr)
       \le\sqrt{2s}\,\varepsilon_1.
\]
The transition $\Psi_{R_I}^{-1}\circ\Psi_{R_j}$ is uniformly
bi-Lipschitz on $\overline I$ by
Lemma~\ref{LCL4}\,\textup{(i)} and maps $\partial I$ onto
$\partial(\Psi_{R_I}^{-1}(\wh I))$. Therefore
\[
 \edist\bigl(\Psi_{R_j}^{-1}(P),\partial I\bigr)
       \le C_d\varepsilon_1.
\]
\endgroup

In each $\mathcal U_j$ and each coordinate
direction there are $O(\varepsilon_2^{-1})$ coarse grid faces, so their
$C\varepsilon_1$-neighborhoods have total length
$O(\varepsilon_1/\varepsilon_2)$, while the remaining coordinates lie in
$(-a,a)$. Applying the strip bound with
$b=O(\varepsilon_1/\varepsilon_2)$ and $u=O(1)$ gives
\[
 \int_{\cB_2}w_{\bm{x}}(P)\dd\mu(P)\le C\frac{\varepsilon_1}{\varepsilon_2}.
\]

\medskip
\noindent\emph{(iii) Boundary strips inside retained fine cubes ($\cB_3$).}
\begingroup 
For each $1\le j\le m$, let
\[
 \mathcal Q_{j,\bm{x}}:=\bigl\{I\in\mathcal Q_j:
      \inf_{P\in\wh I}\dist(\bm{x},\gamma_P)\le\varepsilon_2\bigr\}.
\]
We call $\wh I$ \emph{active} when $I\in\mathcal Q_{j,\bm{x}}$. On the
inactive cubes, \eqref{GB6} and $\mu(\cP)=1$ give
\begin{align*}
 \sum_{j=1}^m\int_{\bigcup_{I\in\mathcal Q_j\setminus\mathcal Q_{j,\bm{x}}}\wh I}
      w_{\bm{x}}(P)\dd\mu(P)
 &\le C\delta^{-s}e^{-(\varepsilon_2/\delta)^2}\\
 &=C\delta^{-s}e^{-\sigma^4}=O(N^{-\infty}).
\end{align*}
For $I\in\mathcal Q_{j,\bm{x}}$, write $\bm{z}_I=(\bm{\xi}_I,\bm{\tau}_I)$. The center
of $\wh I$ is $R_I P_0=\Psi_{R_j}(\bm{z}_I)$, and \eqref{GC7} and
\eqref{TS5} imply
\[
 \dist(\bm{x},\gamma_{R_I P_0})
 \le\inf_{P\in\wh I}\dist(\bm{x},\gamma_P)+C_d\varepsilon_2
 \le (1+C_d)\varepsilon_2.
\]
For fixed $j$ and $\bm{\tau}_I$, these centers are $\rho$-separated by at
least $c_d\varepsilon_2$. Lemma~\ref{BCL4}\,\textup{(i)}
therefore bounds the number of active cubes with this $\bm{\tau}_I$ by
$O_d(1)$. There are $O(\varepsilon_2^{-s})$ possible $\bm{\tau}_I$ in each
chart, and hence
\[
 \sum_{j=1}^m\#\mathcal Q_{j,\bm{x}}\le C\varepsilon_2^{-s}.
\]

For $I\in\mathcal Q_{j,\bm{x}}$, Lemma~\ref{LCL4}\,\textup{(i)}
places $\Psi_{R_I}^{-1}(\wh I)$ in a ball of radius
$\kappa_1\varepsilon_2$. In this chart, the fine grid faces in each
coordinate direction have spacing $\varepsilon_1$ over a range of
length $O(\varepsilon_2)$. Their collars of width
$6\sqrt\sigma\,\delta$ therefore have total length
$O\bigl(\sqrt\sigma\,\delta(1+\varepsilon_2/\varepsilon_1)\bigr)$,
while the other coordinates in the same block range over
$O(\varepsilon_2)$. The strip bound $Cbu^{s-1}$ in each of the $2s$
directions gives
\[
 \int_{\cB_3\cap\wh I}w_{\bm{x}}(P)\dd\mu(P)
 \le C\varepsilon_2^{s-1}\sqrt\sigma\,\delta
       (1+\varepsilon_2/\varepsilon_1).
\]
Summing over all $j$ and $I\in\mathcal Q_{j,\bm{x}}$ and adding the
negligible inactive contribution yields
\[
 \int_{\cB_3}w_{\bm{x}}(P)\dd\mu(P)
 \le C\sqrt\sigma\,\delta(\varepsilon_2^{-1}+\varepsilon_1^{-1})
       +O(N^{-\infty})
 \le C\frac{\sqrt\sigma\,\delta}{\varepsilon_1}.
\]
\endgroup

Combining the bounds for $\cB_1$, $\cB_2$, and $\cB_3$ proves
\eqref{LC24}. The final bound follows from
$\varepsilon_1=\delta\sigma$, $\varepsilon_2=\delta\sigma^2$, and
$\delta\sigma^{5/2}=N^{-1/2+5/(32(s+2))}\le1$.
\end{proof}

\section{Localized harmonics and the remaining projection}\label{LH}
\subsection{Transfer of the local cosines}\label{LHSub1}

Use the Borel section fixed in Section~\ref{LCSub2}. For each
fine cube $Q$ in the chosen lift and each $\bm{\ell}\in\Lambda_\sigma$, let
$i=(Q,\bm{\ell})$ {and use the local parametrization $\bm{w}\mapsto P(\bm{w})$ of this
cube from Section~\ref{LCSub2}. Define a coefficient on $\cP$ by}
\[
 a_i({P(\bm{w})})=c_{\bm{\ell}}(\bm{w})\quad(\bm{w}\in \mathcal I_\sigma),\qquad
 a_i(P)=0\quad(P\notin Q).
\]
For the partner $i^*=(Q^*,\bm{\ell})$ set
$a_{i^*}(P)=\overline{a_i(\iota P)}$. These coefficients are Borel
and belong to ${L_{2}}(\cP,\mu_N)$. Put $F_i=U^*a_i$ for every index.
By \eqref{GB14} and \eqref{GM9}, the formula in a chosen cube
is the integral below. Since $\mu$ is reversal invariant and the
frames in partner cubes are reversed, its partner is the complex
conjugate.

\begin{equation}\label{LH1}
 F_i=\int_{\mathcal I_\sigma}c_{\bm{\ell}}(\bm{w})\phi_{\bm{z}_Q}(\bm{w})b_{\bm{z}_Q}(\bm{w})\dd\lambda_{2s}(\bm{w}),
 \qquad F_{i^*}=\overline{F_i}.
\end{equation}
{For $\bm{\gamma}\in\Gamma_{\bm{\ell}}$, let
$C_{i,\bm{\gamma}}:=\gamma_{P(\bm{\gamma})}$ be the underlying great circle at
the corresponding local center. The same underlying circles are used
for $i^*$.}
To measure localization write
\[
 B_{i,M}(\bm{x})=\sum_{\bm{\gamma}\in\Gamma_{\bm{\ell}}}
       (1+\delta^{-1}\dist(\bm{x},C_{i,\bm{\gamma}}))^{-M},\qquad
 e_N=\delta^2(\sigma^8+\sigma^4+1),\quad \eta_N=\sigma^{2s}e_N .
\]
The notation $C_{i,\bm{\gamma}}$ denotes a great circle in $\sph^d$,
while $I$ in Section~\ref{LCSub2} is a coordinate cube and $\wh I$ is its image in $\cP$.

\begin{proposition}\label{LHP1}
For all sufficiently large $N$ the span of the $F_i$ has an orthonormal
basis $(g_i)$ indexed by the same labels, with
\begin{equation}\label{LH2}
 \overline{g_i}=g_{i^*},\qquad
 |g_i(\bm{x})|\le C\delta^{-s/2}B_{i,s+2}(\bm{x})+O(N^{-\infty}).
\end{equation}
\end{proposition}
\begin{proof}
We first estimate the Gram matrix entries $G_{ij}=\ip{F_j}{F_i}$.
For $i,j$ in the same chosen cube, use \eqref{LH1} with $\bm{w}$ for $i$
and $\bm{w}'$ for $j$. Replace the two density factors in the double integral
by $1$ and its kernel by $\ip{\Phi_{\bm{w}'}}{\Phi_{\bm{w}}}$. By Proposition~\ref{GMP1} and
\eqref{LC7} the total error is at most $Ce_N${, uniformly in the chosen cube.} Extending both
integrals to $\R^{2s}$ costs $O(N^{-\infty})$ by
\eqref{LC8}, since the retained centers are $4\sqrt{\sigma}$ inside $\mathcal I_\sigma$.
The resulting integral is $\ip{W_{\bm{\ell}(j)}}{W_{\bm{\ell}(i)}}$ by \eqref{LC3}.
In a reversed cube this calculation is conjugated. For different
cubes restrict each integration variable to distance at most $\sqrt{\sigma}$ from
its own set of centers. The discarded part is again $O(N^{-\infty})$.
Every remaining point is at least $3\sqrt{\sigma}\delta$ inside its own cube, so
the two circles are at $\rho$-distance at least $c\sqrt{\sigma}\delta$ by
Section~\ref{LCSub2}. Their overlap is at most $e^{-c\sigma}$ by
\eqref{GB8}. Thus we have proved
\begin{equation}\label{LH3}
 \begin{aligned}
 |G_{ij}-\one_{i=j}|&\le Ce_N+O(N^{-\infty})
          &&\text{in the same cube},\\
 |G_{ij}|&=O(N^{-\infty})&&\text{in different cubes}.
 \end{aligned}
\end{equation}

We also have $|F_i(\bm{x})|\le C_M\delta^{-s/2}B_{i,M}(\bm{x})$ for every
fixed $M>0$. Indeed, by \eqref{TS5} and \eqref{GC7},
$\dist(\bm{x},C_{i,\bm{\gamma}})\le{\dist(\bm{x},\gamma_{P(\bm{w})})}
+C\delta|\bm{w}-\bm{\gamma}|$. Thus in the term of \eqref{LC2}
centered at $\bm{\gamma}$, multiplication by
$(1+\dist(\bm{x},C_{i,\bm{\gamma}})/\delta)^M$ costs a factor at most
$C(1+|\bm{w}-\bm{\gamma}|)^M$ after the beam decay \eqref{GB6} is used.
Choose the exponent in \eqref{LC2} greater than $M+2s$ and
integrate that term in \eqref{LH1}. Summing gives the asserted bound.

Let $\mathcal T$ be the matrix with columns $F_i$ in $\cH_N^d$, so
$G=\mathcal T^*\mathcal T$. Let $G_0$ be its block diagonal part, with
one block per fine cube. Each cube has $O(\sigma^{2s})$ labels by the lattice count.
Its $\mu$-volume is comparable to $\varepsilon_1^{2s}$ by \eqref{GC11}, and
the cubes are disjoint, so there are at most $C \varepsilon_1^{-2s}\sigma^{2s}\le CD$
labels in total. In the maximum absolute row-sum norm, \eqref{LH3}
gives
\[
 \norm{G_0-I}_{\rm row}\le C\eta_N,\qquad
 \norm{G-G_0}_{\rm row}=O(N^{-\infty}).
\]
Hermitian symmetry gives the same bounds for column sums and hence
bounds the $\ell^2$ operator norm. The choice {$\sigma=N^{1/(16(s+2))}$} gives
\begin{equation}\label{LH4}
 \eta_N\le C N^{-1}\sigma^{2s+8},\qquad
 \eta_N(1+\sigma)^{s+2}\le C N^{-1}\sigma^{3s+10}=o(1).
\end{equation}
Consequently $G$ is positive definite. The columns of
$\mathcal T G^{-1/2}$ are orthonormal. To bound their pointwise change,
apply the power series of $(1+t)^{-1/2}$ in the row-sum norm about
$I$ to $G$ and $G_0$. It gives
\[
 \norm{G_0^{-1/2}-I}_{\rm row}\le C\eta_N,\qquad
 \norm{G^{-1/2}-G_0^{-1/2}}_{\rm row}=O(N^{-\infty}).
\]
For the second inequality telescope each difference of powers. For
large $N$ both perturbations of $I$ have norm at most $1/2$, so the
resulting differentiated scalar series converges absolutely.
Both matrices in these inequalities are Hermitian. Their column
bounds show that the second correction costs $O(N^{-\infty})$ in
supremum norm since each $\norm{F_j}_\infty\le C\delta^{-s/2}$.

In a single cube all centers lie within $C\sigma\delta$ of one another in
$\rho$. By \eqref{TS5}, for $i,j$ in this cube
$B_{j,M}(\bm{x})\le C(1+\sigma)^M B_{i,M}(\bm{x})$. The first correction therefore
costs at most $C\delta^{-s/2}\eta_N(1+\sigma)^{s+2}B_{i,s+2}(\bm{x})$.
This gives the pointwise bound by \eqref{LH4}. Finally
$G_{i^*j^*}=\overline{G_{ij}}$ by \eqref{LH1}. The inverse square
root has this same symmetry by its real power series. It follows that
its synthesized columns satisfy $g_{i^*}=\overline{g_i}$.
\end{proof}

For each chosen $i$ take the two real functions
\begin{equation}\label{LH5}
       \sqrt2\,\Re g_i=(g_i+g_{i^*})/\sqrt2,\qquad
       \sqrt2\,\Im g_i=(g_i-g_{i^*})/(i\sqrt2).
\end{equation}
They are real orthonormal harmonics by orthogonality of the paired
columns, and they obey \eqref{LH2} with a changed constant.
Let $V$ be their complex span and $E=\cH_N^d\ominus V$.
Then $V=\ran\mathcal T$, and both $V$ and $E$ are invariant
under complex conjugation.

\subsection{A pointwise bound for the orthogonal complement}\label{LHSub2}
A dimension bound for $E$ would control the integral of $K_E(\bm{x})$. To
bound its value at each $\bm{x}$ we compare two kernels in the same frames.
Work in ${L_{2}}(\cP,\mu_N)$ with the Borel section fixed in
Section~\ref{LCSub2}{. In this subsection, write $\Pi=UU^*$ and
$\Pi(P,Q)=\ip{\phi_Q}{\phi_P}$ for its integral kernel from
\eqref{GB15}.}
{Put}
\[
 M(P,Q)=\sum_i a_i(P)\overline{a_i(Q)},\qquad
 K(P,Q)=\Pi(P,Q)-M(P,Q).
\]
Write $h_K(P)=\int_{\cP}|K(P,Q)|\dd\mu_N(Q)$ for its absolute row
integral. All three operators use the measure $\mu_N$. In particular
$U^*MU=\mathcal T\mathcal T^*$.

\begin{lemma}\label{LHL1}
Uniformly for almost every $P$ one has
\begin{equation}\label{LH6}
          h_K(P)\le C\one_{\cB}(P)+C\eta_N+O(N^{-\infty}).
\end{equation}
\end{lemma}
\begin{proof}
If $P$ is outside the retained cubes, its row of $M$ is zero and
\eqref{GB19} bounds the integral of $|\Pi|$ by a constant.
If $P$ is in a retained cube, its row of $M$ vanishes outside that
cube. There the same integral is bounded, and is $O(e^{-c\sigma})$ when
$P\notin\cB$ because the complement is at $\rho$-distance at least
$c\sqrt{\sigma}\delta$.

{Fix a chosen cube centered at $\bm{z}$ and use its local
parametrization $\bm{w}\mapsto P(\bm{w})$. In the frames \eqref{GM7},
$\Pi(P(\bm{w}),P(\bm{w}'))=\ip{\phi_{\bm{z}}(\bm{w}')}{\phi_{\bm{z}}(\bm{w})}$.} By \eqref{GM8} we may
replace this by $\ip{\Phi_{\bm{w}'}}{\Phi_{\bm{w}}}$ with row-integral error at most $C\delta^2\sigma^{2s+8}$, using
\eqref{GM9}. By \eqref{LC4} the difference between the Gaussian
kernel and $M$ is precisely the sum over the omitted $\bm{\ell}$. The
absolute row integral of this sum is at most
$C\sum_{\bm{\ell}\notin\Lambda_\sigma}|c_{\bm{\ell}}(\bm{w})|$ by \eqref{LC7} and the
upper bound for ${b_{\bm{z}}}$. This is bounded everywhere and is
$O(N^{-\infty})$ off $\cB$ by \eqref{LC9}. The identical
absolute estimates hold after conjugation in a reversed cube.
\end{proof}

\begin{proposition}\label{LHP2}
The subspace $E$ satisfies \eqref{IN2}. In particular,
$\dim E\le C D\sigma^{-1/2}$.
\end{proposition}
\begin{proof}
Let $P_V,P_E$ be the orthogonal projections onto $V,E$ in
$\cH_N^d$. The nonzero
spectrum of $\mathcal T\mathcal T^*$ is the spectrum of $G$ and its
range is $V$. Thus
$\norm{P_V-\mathcal T\mathcal T^*}_{2\to2}\le C\eta_N$.
Furthermore, $U^*KU=I-\mathcal T\mathcal T^*$ by
Proposition~\ref{GBP1}. Hermitian symmetry and
$2|u(P)u(Q)|\le |u(P)|^2+|u(Q)|^2$ give
\[
      |\ip{Ku}{u}|\le\int_{\cP}h_K(P)|u(P)|^2\dd\mu_N(P).
\]
Take $e_{\bm{x}}=Z_N(\cdot,\bm{x})$ and $u=Ue_{\bm{x}}$. We have
$\norm{e_{\bm{x}}}_2^2=D$, $K_E(\bm{x})=\ip{P_Ee_{\bm{x}}}{e_{\bm{x}}}$ and
$|u(P)|^2=w_{\bm{x}}(P)$ by \eqref{GB18}. Dividing by $D$ and using
\eqref{LH6} and $\int w_{\bm{x}}\dd\mu=1$ yields
\[
 \frac{K_E(\bm{x})}D\le C\eta_N+
     C\int_{\cB}w_{\bm{x}}(P)\dd\mu(P)+O(N^{-\infty}).
\]
Proposition~\ref{LCP1} bounds the integral.
The scales fixed in Section~\ref{LCSub2} satisfy
$\varepsilon_2=\delta\sigma^2$,
$\varepsilon_1/\varepsilon_2=\sigma^{-1}$ and
$\delta\sqrt{\sigma}/\varepsilon_1=\sigma^{-1/2}$.
These quantities and $N^{-1}\sigma^{2s+8}$ are $O(\sigma^{-1/2})$.
Since $\sigma^{-1/2}=N^{-1/(32(d+1))}$ {by the definition of $\sigma$},
this proves \eqref{IN2}.
Integration in $\bm{x}$ gives the assertion about dimension.
\end{proof}

\section{A bounded real basis of the full eigenspace}\label{BR}
The two-block incidence estimate allows us to group the
localized harmonics and apply bounded real orthogonal mixing.
The pointwise bound for the remaining projection is then combined
with random signs, a spherical net and the trigonometric Bernstein
inequality to complete the basis.

\subsection{Grouping the circles}\label{BRSub1}
Write $M_*=\delta^{-s}$. A single real harmonic in \eqref{LH5}
can have height of order $\sqrt{M_*}$. We shall group about $M_*$
of these harmonics so that the sum of their absolute values still
has this same bound at each point.

\begin{lemma}\label{BRL1}
The real harmonics in \eqref{LH5} can be partitioned into groups
of sizes comparable to $M_*$. For each group $S$, each $\bm{x}\in\sph^d$
and $r\ge0$,
\begin{equation}\label{BR1}
 \#\{(i,\bm{\gamma}):i\in S,\ \bm{\gamma}\in\Gamma_{\bm{\ell}(i)},\
             \dist(\bm{x},C_{i,\bm{\gamma}})\le r\delta\}\le C(1+r)^s .
\end{equation}
Here $i$ counts each of the two real functions attached to a chosen
label, and each is counted with all its centers.
\end{lemma}
\begin{proof}
Write $\bm{n}'',\bm{k}''$ for the last $\ld$ entries of $\bm{n},\bm{k}$ in \eqref{LC1}.
For a first partition, specify $j$, the $\bm{\tau}_I$ grid
index of $\bm{z}_I=(\bm{\xi}_I,\bm{\tau}_I)$ for $I\in\mathcal Q_j$, the $\bm{\tau}'$ grid
index of the fine center in $\Psi_{R_I}$, and the pair
$(\bm{n}'',\bm{k}'')$.
Place both real functions with these data in the same group.
There are at most $C\varepsilon_2^{-s}$ choices of coarse index and $C(\varepsilon_2/\varepsilon_1)^s$
choices of fine index because each recentered chart has range $O(\varepsilon_2)$.
The inset condition gives $O(\sigma)$ choices for each of the $2\ld=s$
individual last indices. Thus the number of groups is at most
\begin{equation}\label{BR2}
             C \varepsilon_2^{-s}(\varepsilon_2/\varepsilon_1)^s \sigma^s=C\delta^{-s}.
\end{equation}

Fix one such group and $I\in\mathcal Q_j$. For a fine
cube $Q\subset\wh I$, use its local parametrization $P(\bm{w})$ in the
recentered chart $\Psi_{R_I}$. {
A signed center $P(\bm{\gamma})$ has position and frequency coordinates}
\[
 (\bm{z}_Q)_p+\delta(\bm{n}+\bm{1}/2),\qquad
 (\bm{z}_Q)_q+\pi\delta\bigl(\epsilon_j(k_j+\tfrac12)\bigr)_{j=1}^s .
\]
Once the last $\ld$ signs are fixed, all these centers have the same
$\bm{\tau}'$ in this coarse cube. The remaining $\bm{\xi}'$ coordinates are
$\delta$-separated. This follows from the lattice in a single fine
cube. Across different fine cubes with the same frozen index, at
least one free coordinate separates the cubes and their centers are
$4\sqrt{\sigma}\delta$ inside their respective faces. Each signed center has
multiplicity at most two, from \eqref{LH5}. {Lemma~\ref{BCL4}\,\textup{(i)}}
therefore bounds the number within spherical distance $r\delta$ of $\bm{x}$
by $C(1+r)^s$, including all $2^{\ld}$ choices of the frozen signs.
Packing in the whole free block of diameter $O(\varepsilon_2)$ also bounds the
total number in $\wh I$ by $C(\varepsilon_2/\delta)^s$.

We must still count the coarse cubes which can contribute for this
group. Their centers $R_I P_0=\Psi_{R_j}(\bm{z}_I)$ have
the same $\bm{\tau}_I$ and $\varepsilon_2$-separated $\bm{\xi}_I$ in the original
chart $\Psi_{R_j}$. By \eqref{TS5}, the circle of a contributing
coarse center is within $r\delta+C\varepsilon_2$ of $\bm{x}$. {Lemma~\ref{BCL4}\,\textup{(i)}}
at the coarse scale bounds their number by $C(1+r\delta/\varepsilon_2)^s$.
If $r\delta\le \varepsilon_2$, there are only $O(1)$ cubes and the fine-scale
bound gives \eqref{BR1}. If $r\delta>\varepsilon_2$, use the total per cube.
The product is at most $C(r\delta/\varepsilon_2)^s(\varepsilon_2/\delta)^s=Cr^s$.

Finally balance the group sizes. By \eqref{BR2} there are
at most $C_0 M_*$ groups, and \eqref{BR1} with $r=\pi/\delta$
bounds every size by $C_1 M_*$. Their combined size is $\dim V$,
which is at least $c_0 M_*^2$ by Proposition~\ref{LHP2}
and \eqref{IN1}. Groups smaller than $c_0 M_* /(2C_0)$ account
for at most $c_0M_*^2/2$ members. Hence there are at least
$c_0M_* /(2C_1)$ groups above or at the cutoff. Assign the smaller
groups as evenly as possible to these larger groups. Every resulting
group is a union of at most a fixed number of preliminary groups,
so \eqref{BR1} persists and its size is comparable to $M_*$.
\end{proof}

We use a real orthogonal matrix of every positive order $n$. With
columns indexed by $j=0,\ldots,n-1$, put
\begin{equation}\label{BR3}
 O^{(n)}_{0j}=n^{-1/2},\qquad
 O^{(n)}_{kj}=(2/n)^{1/2}\cos\bigl(\pi k(j+\tfrac12)/n\bigr),
       \quad 1\le k<n .
\end{equation}
The identity $\sum_{j=0}^{n-1}\cos(\pi a(j+\tfrac12)/n)=0$ for
integers $1\le a<2n$ follows by summing a geometric progression and
taking its real part. The product-to-sum formula then gives
$O^{(n)}(O^{(n)})^{{\mathsf{T}}}=I_n$.

Let $(f_i)_{i\in S}$ be the real harmonics of one group. Sum
\eqref{LH2} first over centers within distance $\delta$ of
$\bm{x}$ and then over $2^j\delta<\dist(\bm{x},C_{i,\bm{\gamma}})\le2^{j+1}\delta$,
$j\ge0$. By \eqref{BR1} the sum of the decay weights is at most
$C(1+\sum_{j\ge0}2^{-2j})$, which is bounded uniformly in $\bm{x}$.
There are only polynomially many error terms, and hence
\[
              \sup_{\bm{x}\in\sph^d}\sum_{i\in S}|f_i(\bm{x})|
                    \le C\delta^{-s/2}.
\]
Apply the rows of $O^{(n)}$ to this group, where $n=|S|\asymp
\delta^{-s}$. Each result has supremum norm at most
$\sqrt{2/n}\,C\delta^{-s/2}\le C$. The orthogonality of the matrices
and of the initial system gives a real orthonormal basis of $V$ with
one uniform bound $B\le C_d$.

\subsection{Completing the basis}\label{BRSub2}
\begin{lemma}\label{BRL2}
Let $X\subset\Pi_N^d$, $N\ge1$, be a conjugation-invariant subspace
of dimension $D\ge1$, and let $X=V\oplus E$ be an orthogonal decomposition.
Suppose $V$ has a real orthonormal basis bounded in supremum norm by
$B$ and $K_E(\bm{x})\le\varepsilon D$ for all $\bm{x}\in\sph^d$, where $K_E$
is the diagonal of the orthogonal projection onto $E$.
Then $X$ has a real orthonormal basis bounded by
\begin{equation}\label{BR4}
           (1+\sqrt2)B+C_d\sqrt{\varepsilon\log(N+2)} .
\end{equation}
\end{lemma}
\begin{proof}
Put $k=\dim E$. For $k=0$ the assertion follows from the hypothesis
on $V$. Since $V$ is spanned by real-valued functions, its
orthogonal complement in $X$ is invariant under complex conjugation
and therefore has a real orthonormal basis. For $k\ge1$, take a real
orthonormal basis $(\psi_j)$ of $E$ and independent random signs $\epsilon_j$, each taking values $\pm1$
with equal probabilities. Use the rows of \eqref{BR3} to form
$v_i=\sum_j O^{(k)}_{ij}\epsilon_j\psi_j$. These form an orthonormal
basis of $E$ for every choice of signs. For fixed $i,\bm{x}$,
\[
 \sum_j|O^{(k)}_{ij}\psi_j(\bm{x})|^2\le 2\varepsilon D/k,\qquad
 \mathbb P(|v_i(\bm{x})|>t)\le 2\exp(-kt^2/(4\varepsilon D)).
\]
The second estimate follows from $\mathbb E e^{u\epsilon_j}=\cosh u
\le e^{u^2/2}$ by the exponential moment bound.

Choose a geodesic $(2N)^{-1}$-net with at most $C_d N^d$ points
by packing spherical caps. The restriction of $v_i$ to a great
circle is a trigonometric polynomial of degree at most $N$.
Bernstein's inequality on the circle bounds the derivative along
that circle by $N\norm{v_i}_\infty$. Integrating along a shortest
arc from a maximum of $|v_i|$ gives
$\norm{v_i}_\infty\le2\max_{\rm net}|v_i|$. The union bound over
the net and $k\le D\le\dim\Pi_N^d\le C_d(N+1)^d$ indices gives a choice of signs
for which
\begin{equation}\label{BR5}
             \max_i\norm{v_i}_\infty
                   \le C_d\sqrt{(\varepsilon D/k)\log(N+2)} .
\end{equation}
Indeed the probability of any failure is less than one upon taking
the constant in the threshold sufficiently large.

Let $\bm{q}$ be the largest power of two with $\bm{q}\le D/k$. To each $v_i$
assign $\bm{q}-1$ distinct members of the bounded basis of $V$, without
reuse. This is possible since $k(\bm{q}-1)\le D-k$. At the first step
combine $v_i$ with one assigned vector by taking their sum and
difference divided by $\sqrt2$. At the next step combine each output
with a fresh assigned vector in the same way. After $\log_2 \bm{q}$ steps
there are $\bm{q}$ orthonormal outputs and all $\bm{q}-1$ assigned vectors
have been used. The case $\bm{q}=1$ uses zero steps. In any output the
coefficient of $v_i$ has modulus $\bm{q}^{-1/2}$, and the contribution
from the assigned vectors is bounded by
$B\sum_{a=1}^{\log_2 \bm{q}}2^{-a/2}\le(1+\sqrt2)B$.
Since $D/(k\bm{q})<2$, \eqref{BR5} bounds the first contribution
by $C_d\sqrt{\varepsilon\log(N+2)}$. The unused basis vectors of $V$
complete this orthonormal system. This proves \eqref{BR4}.
\end{proof}

\begin{proof}[Proof of Theorem~\ref{INT1}]
For all sufficiently large $N$, the basis of $V$ just constructed
has $B\le C_d$. Proposition~\ref{LHP2} gives
$\varepsilon=C_d N^{-1/[32(d+1)]}$, so the bound in
Lemma~\ref{BRL2} is uniform in $N$. For the remaining positive
degrees use $\norm f_\infty\le\sqrt{D_N}\norm f_2$ from
Section~\ref{IN}. The constant function $1$ is the desired
basis at $N=0$.
\end{proof}

\section{Two harmonic degrees on even-dimensional spheres}\label{TH}
We now prove Theorem~\ref{INT2} using the localization and completion
arguments developed above. The new geometric ingredient is a weighted
count of circles: in the one direction not covered by a complex
structure, tangencies are compensated by combining degrees $N$ and
$N+2$. The comparison with Euclidean Gaussians must also use coordinates
adapted to these two families. We give these additional arguments before
applying the results of Sections~\ref{LC}--\ref{BR}.

Throughout this section $d\ge2$ is even,
\[
 s=d-1,\qquad m=d-2,\qquad K=N+2,\qquad \delta=N^{-1/2}.
\]
We first take $N\ge1$ sufficiently large. All constants may depend on
$d$ and on the fixed coordinate boxes and windows, but not on $N$.
For $d=2$, we have $m=0$, so the variables taking values in $\R^m$
are absent and all formulas are interpreted with these components
set to zero. Position and frequency coordinates are denoted by $\bm{p}$ and $\bm{q}$,
respectively, as in Section~\ref{GM}.

\subsection{Beams and two families of circles}\label{THSub1}
Use the oriented circle space $\cP$ and its invariant probability
measure $\mu$ as before. For an oriented orthonormal frame $(\bm{u},\bm{v})$ of
$P$, write
\begin{equation}\label{TH1}
 \zeta_P(\bm{x})=\bm{x}\cdot(\bm{u}+i\bm{v}),\qquad
 \phi_{k,P}(\bm{x})=c_k\zeta_P(\bm{x})^k,\qquad
 c_k^2=\frac{\Gamma(k+1+s/2)}{\Gamma(k+1)\Gamma(1+s/2)}.
\end{equation}
The normalization follows because $|\zeta_P|^2$ has the beta
distribution with parameters $1,s/2$ under $\sigma_d$. This follows,
for example, by expressing a uniformly distributed point of the sphere
as a standard Gaussian vector divided by its length. The overlap and
resolution arguments of Section~\ref{GB} apply for either parity of $s$. With $\bm{e}_P=(\bm{u}+i\bm{v})/\sqrt2$ they give
\begin{equation}\label{TH2}
 \ip{\phi_{k,P}}{\phi_{k,Q}}=\ip{\bm{e}_P}{\bm{e}_Q}^{k},\qquad
 U_k^*U_k=I_{\cH_k^d},\qquad
 U_k f(P)=\ip{f}{\phi_{k,P}},\quad \mu_k=D_k\mu.
\end{equation}
Here $D_k=\dim\cH_k^d$ is given by \eqref{IN1} with $N=k$.
Indeed, the kernel of the rotation-invariant operator $U_k^*U_k$,
with one variable fixed, belongs to the one-dimensional space of zonal
harmonics at that pole. Rotation invariance makes its proportionality
factor to $Z_k$ independent of the pole. Thus $U_k^*U_k$ is scalar,
and its trace is $\int\|\phi_{k,P}\|_2^2\,d\mu_k(P)=D_k$.
For the overlap, the integration by parts in the proof of
Lemma~\ref{GBL1} gives, with $I_j=\langle\zeta_P^j,\zeta_Q^j\rangle$,
\[
 I_0=1,\qquad I_j=\frac{j}{j+s/2}\langle \bm{e}_P,\bm{e}_Q\rangle I_{j-1}.
\]
Iteration and \eqref{TH1} give the first identity in \eqref{TH2}.
For $k=N,K$ we have, uniformly in $P$,
\begin{equation}\label{TH3}
 |\phi_{k,P}(\bm{x})|\le C\delta^{-s/2}
    \exp\bigl(-c\,\dist(\bm{x},\gamma_P)^2/\delta^2\bigr).
\end{equation}

Fix a unit vector $\bm{e}$ and split $\bm{e}^\perp=\R^2\oplus\R^m$.
Choose an orthogonal matrix $J$ on $\R^m$ with $J^2=-I$ and $J^{{\mathsf{T}}}=-J$.
A plane $Q\subset \bm{e}^\perp$ near $\R^2$ is represented by the graph
columns $\bm{X}=\bm{z}+\bm{b}$, $\bm{Y}=J(\bm{z}-\bm{b})$, where $\bm{z},\bm{b}\in\R^m$. Let $\bm{p}_1,\bm{p}_2$ be
the oriented orthonormal columns obtained from this graph by the
matrix formula used in Section~\ref{GC}. Set
\begin{align*}
 \bm{p}_\tau&=\cos\tau\,\bm{p}_1+\sin\tau\,\bm{p}_2,&
 \bm{v}&=-\sin\tau\,\bm{p}_1+\cos\tau\,\bm{p}_2,\\
 \bm{\nu}&=\sin a\,\bm{p}_\tau+\cos a\,\bm{e},&
 \bm{u}&=\cos a\,\bm{p}_\tau-\sin a\,\bm{e},
 \qquad P=\pi_1(\bm{u},\bm{v}).
\end{align*}
These are smooth coordinates near $\bm{z}=\bm{b}=0$, $a=\pi/4$, $\tau=0$:
the oriented projection of $P$ on $\bm{e}^\perp$ recovers $Q$, and its
prescribed normal in $Q\oplus\R \bm{e}$ recovers $a,\tau$. Work on a small
box with a slightly larger box on which these coordinates are valid.
In particular, $\sin a$, $\cos a$ and $|\cot a|$ are bounded below.
Rotated copies cover $\cP$, and also give charts on the unoriented
plane space by choosing one lift in each chart. Define
\begin{equation}\label{TH4}
 L_0(a)=\log\tan(a/2),\qquad
 t_\epsilon=\tau-\epsilon L_0(a),\quad \epsilon\in\{-1,1\},
 \qquad \bm{y}=(\bm{z},\bm{b},t_+,t_-).
\end{equation}
For the $\epsilon$ family, freeze $\bm{\eta}=(\bm{b},t_\epsilon)$ and let
$\bm{\xi}=(\bm{z},t_{-\epsilon})$ vary.

Write $\bm{x}=\bm{x}'+x_e \bm{e}$, where $\bm{x}'=(x_1,x_2,\bar {\bm{x}})$, and put
\begin{equation}\label{TH5}
 \bm{A}_{\bm{x}}=(x_1I+x_2J)\bm{z}+(x_1I-x_2J)\bm{b}-\bar {\bm{x}},\qquad h_{\bm{x}}=\bm{x}\cdot\bm{\nu}.
\end{equation}
The graph projection formula gives
\[
 \sin^2\dist(\bm{x},\gamma_P)
   =|\operatorname{proj}_{\bm{e}^\perp\ominus Q}\bm{x}'|^2+h_{\bm{x}}^2
   \asymp |\bm{A}_{\bm{x}}|^2+h_{\bm{x}}^2.
\]
Near incidence $x_1^2+x_2^2\ge c>0$: projection of a unit vector of
$P$ onto $Q$ has length at least $\cos a$, and $Q$ is close to
$\R^2$. Both matrices $x_1I\pm x_2J$ consequently have uniformly
bounded inverses, their singular values being $\sqrt{x_1^2+x_2^2}$.
Along a curve with $Q,t_\epsilon$ fixed, differentiation with respect
to $a$ gives
\begin{equation}\label{TH6}
 \bm{\nu}'=\bm{u}+\epsilon \bm{v},\qquad
 \bm{\nu}''=-2\bm{\nu}-\cot a\,\bm{u}+\epsilon\cot a\,\bm{v},\qquad
 |\det(\bm{\nu},\bm{\nu}',\bm{\nu}'')|=2|\cot a|\ge c.
\end{equation}
The determinant is taken in $Q\oplus\R \bm{e}$. In these physical frames,
define
\begin{equation}\label{TH7}
 B_\epsilon(P,\bm{x})=|\zeta_P(\bm{x})^2+i\epsilon|.
\end{equation}
The identity $w^2+1=2w\Re w+1-|w|^2$, applied to
$w=e^{-i\epsilon\pi/4}\zeta_P(\bm{x})$, gives
\begin{equation}\label{TH8}
 B_\epsilon(P,\bm{x})
 \le\sqrt2\,|\bm{x}\cdot(\bm{u}+\epsilon \bm{v})|+1-|\zeta_P(\bm{x})|^2.
\end{equation}
Thus this weight vanishes at the tangent directions
$\bm{x}=\pm(\bm{u}-\epsilon \bm{v})/\sqrt2$.

{On $\sph^2$, we have $m=0$, so $Q=\bm{e}^\perp$ is fixed
and the circle is parametrized only by $(a,\tau)$.
The two families are obtained by fixing $t_+$ or $t_-$, respectively.
At a tangent direction of the $\epsilon$ family,
$\zeta_P(\bm{x})^2=-i\epsilon$, hence $\zeta_P(\bm{x})^2+i\epsilon=0$.
This is the vanishing factor used below when combining degrees
$N$ and $N+2$.}

\begin{lemma}[Weighted incidence count]\label{THL1}
Let $H\le\sqrt\delta$. Suppose a collection of centers in the chosen
box is $c\delta$-separated, with bounded multiplicity, and lies within
$C\delta$ of a graph
\[
 \bm{\eta}=\bm{\eta}_0+\bm{g}(\bm{\xi}),\qquad \|\bm{g}\|_{C^3}\le CH,
\]
defined on the enlarged box. Then, uniformly in $\bm{x}\in\sph^d$ and
$r\ge1$,
\begin{equation}\label{TH9}
 \sum_{\dist(\bm{x},\gamma_P)\le r\delta}
       \bigl(B_\epsilon(P,\bm{x})+\sqrt\delta\bigr)\le C(1+r)^s.
\end{equation}
\end{lemma}
\begin{proof}
If $r\delta$ exceeds a fixed small constant, packing the graph in
$s$ free coordinates proves the assertion. Otherwise put
$w=C(r+1)\delta$. Balls of radius $\delta$ in the free coordinates
contain only boundedly many centers, since the frozen coordinates
vary by $O(\delta)$ there. The Lipschitz bounds for distance and
$B_\epsilon$, and $\delta\le\sqrt\delta$, bound the left side by
$C\delta^{-s}$ times the integral of $B_\epsilon+\sqrt\delta$ over
the graph where $|\bm{A}_{\bm{x}}|,|h_{\bm{x}}|\le w$.

For each $v_0=t_{-\epsilon}$, change variables from $\bm{z}$ to $\bm{A}_{\bm{x}}$.
The linear part $x_1I+x_2J$ has bounded inverse, and the perturbation
has $C^3$ norm $O(H)$. The inverse and its Jacobian are uniformly
bounded. At fixed $\bm{A}_{\bm{x}}$, differentiating \eqref{TH5} shows
that $\bm{z}(v_0)$ is $O(H)$-close in $C^3$ to the constant solution for
$\bm{g}=0$. Use the enlarged box at the endpoints; if the original box
contributes, the unperturbed solution lies in this enlarged box.
After a bounded subdivision the inverse is defined throughout each
parameter interval under consideration.

The resulting height $h(v_0)$ is $O(H)$-close in $C^3$ to the
unperturbed height. The projection of $\bm{x}$ onto the latter curve's
three-space has length at least $1/2$ when $|\bm{A}_{\bm{x}}|\le w$ and $w$ is
small. Since $da/dv_0=\epsilon\sin a/2$ on that curve,
\eqref{TH6} and \eqref{TH8} imply
\[
 |h|+|h'|+|h''|\ge c,\qquad \|h\|_{C^3}\le C,\qquad
 B_\epsilon\le C(|h'|+H+w^2)\quad\hbox{on }\{|h|\le w\}.
\]
Divide the bounded interval into a fixed number of intervals on which
one of $|h|,|h'|,|h''|$ is bounded below. On the last kind $h'$ is
monotone, and its part with $|h'|\le\sqrt w$ has length $O(\sqrt w)$.
Changing variables by $h$ on the other monotone pieces yields
\[
 \int_{|h|\le w}1\dd v_0\le C\sqrt w,\qquad
 \int_{|h|\le w}|h'|\dd v_0\le Cw.
\]
Integration over $|\bm{A}_{\bm{x}}|\le w$ contributes $Cw^{s-1}$. The required
sum is therefore at most
\[
 C\delta^{-s}w^{s-1}
       \{w+(H+\sqrt\delta+w^2)\sqrt w\}
 \le C(w/\delta)^s,
\]
because $H\le\sqrt\delta$, $w\ge\delta$, and $w$ is bounded.
{More explicitly, these inequalities give}
{
\[
 (H+\sqrt\delta)\sqrt w\le 2\sqrt{\delta w}\le 2w,
 \qquad w^2\sqrt w\le Cw.
\]
}
{Thus the expression in braces is at most $Cw$;
since $w=C(r+1)\delta$, this proves \eqref{TH9}.}
\end{proof}

\subsection{Adapted coordinates and boundary estimates}\label{THSub2}
Represent a tangent vector to $\cP$ by the normal components
$(\bm{A},\bm{B})\in P^\perp\times P^\perp$ of the derivatives of $\bm{u},\bm{v}$.
The metric $|\bm{A}|^2+|\bm{B}|^2$ and the alternating form
\[
 \omega((\bm{A},\bm{B}),(\bm{A}',\bm{B}'))=\bm{A}\cdot \bm{B}'-\bm{B}\cdot \bm{A}'
\]
are independent of the oriented frame. In the physical coordinates
\eqref{TH4}, set
\[
 W=\{\dot {\bm{b}}=\dot t_+=\dot t_-=0\},\qquad
 U_\epsilon=\{\dot {\bm{b}}=\dot t_\epsilon=0\},\qquad S=\{\dot {\bm{b}}=0\}.
\]
The restrictions of $\omega$ to $W$ and $S$ are nondegenerate.
Indeed, at the center of the box the horizontal normal columns are
$[\dot {\bm{X}},\dot {\bm{Y}}]$ multiplied on the right by a rotation and by
$\diag(\cos a,1)$. Their alternating form is
$\cos a(\dot {\bm{X}}\cdot\dot {\bm{Y}}'-\dot {\bm{Y}}\cdot\dot {\bm{X}}')$.
They are symplectically orthogonal to the two vertical directions,
whose normal columns are $(-\bm{\nu},0)$ and $(0,-\sin a\,\bm{\nu})$;
the vertical form is $\sin a\dd a\wedge\dd\tau$.
On $W$, $\dot {\bm{Y}}=J\dot {\bm{X}}$, and the horizontal symplectic orthogonal
has $\dot {\bm{Y}}=-J\dot {\bm{X}}$. The assertions follow from $J^2=-I$ and
persist after shrinking the enlarged box.

Put $V=S\cap W^\omega$ and $F=S^\omega$. Then
\[
 T_{\bm{y}}\cP=W\oplus V\oplus F,\qquad
 \dim W=\dim F=m,\quad \dim V=2,
\]
with symplectically orthogonal summands. Choose smooth symplectic
bases in $W,F$, and take the distinct lines $V\cap U_+$ and
$V\cap U_-$ as the middle position and frequency axes, rescaling
one vector to make their pairing one. This gives a smooth matrix
\begin{equation}\label{TH10}
 \mathcal A(\bm{y}):\R^{2s}_{\bm{p},\bm{q}}\longrightarrow\R^{2s}_{\bm{y}},
 \qquad \mathcal A(\bm{y})^*\omega_{\bm{y}}=\omega_0,
 \qquad \omega_0(\bm{w},\bm{w}')=\bm{p}\cdot \bm{q}'-\bm{q}\cdot \bm{p}'.
\end{equation}
Such bases are obtained by projecting fixed bases onto the smooth
summands and applying symplectic Gram--Schmidt; all divisors remain
bounded away from zero on a smaller box. The first $m/2$ canonical
pairs map to $W$, the middle pair to $V$, and the last $m/2$ pairs
to $F$. The free canonical coordinates are all those of $W$ and the
middle $p$ for the plus family, or the middle $q$ for the minus
family. Their images are exactly $U_\epsilon$ at every $\bm{y}$.

We need transversality for the coordinate faces. For $\bm{x}\in\sph^d$
let $Z_{\bm{x}}=\{P\in\cP:\bm{x}\in L_P\}$, with its invariant probability measure
$\nu_{\bm{x}}$. This is a smooth $s$-dimensional submanifold. On the chart,
the equation $\bm{A}_{\bm{x}}=0$ gives $\bm{z}$ as an affine function of $\bm{b}$, whose
linear part is orthogonal up to sign. Once $Q$ is fixed, $\bm{\nu}$
traverses the unit great circle perpendicular to $\bm{x}$ in
$Q\oplus\R \bm{e}$. With arclength $\kappa$ on that circle, $(\bm{b},\kappa)$
are coordinates of uniformly bounded volume density on $Z_{\bm{x}}$.
One smooth reference direction for $\kappa$ is the normalized
projection of $\bm{e}$ onto $\bm{x}^\perp$; its denominator is bounded below
because $|\bm{x}'|\ge c$.

For $t=t_+$ or $t_-$, along these normal great circles we have
\begin{equation}\label{TH11}
 |\partial_\kappa t|+|\partial_\kappa^2t|\ge c.
\end{equation}
To see this, \eqref{TH6} gives the absolute geodesic curvature
of a level curve of $t$ as $|\cot a|/\sqrt2\ge c$. At a tangency,
the second derivative of $t$ along the great circle has absolute
value equal to this curvature times $|\bm{\nabla}_{S^2}t|$, also bounded
below. Compactness gives \eqref{TH11}. Uniform bounds on third
derivatives then show that $\{|\partial_\kappa t|<\varrho\}$ has
length $O(\varrho)$, and that the preimage of intervals of total
length $l$ outside this set has length $O(l/\varrho)$. A fixed
subdivision into intervals where $|t'|$ or $|t''|$ is bounded below
gives the required bounded multiplicity.

Write $\bm{\ell}_{\bm{y}}$ for any fixed row of $\mathcal A(\bm{y})^{-1}$. Then
\begin{equation}\label{TH12}
 \nu_{\bm{x}}\{P\hbox{ in the box}:
          \|\bm{\ell}_{\bm{y}}|_{T_PZ_{\bm{x}}}\|<\varrho\}\le C\varrho,
 \qquad 0<\varrho<1.
\end{equation}
For rows belonging to $W,F$ the restriction is uniformly bounded
below: the row is, up to sign, $\omega(\bm{v}_0,\cdot)$ for the paired
basis vector. At the box center its normal columns have rank two,
being obtained from $(\dot {\bm{X}},\pm J\dot {\bm{X}})$ by an invertible right
matrix. If $\bm{x}=\bm{u}\cos\theta+\bm{v}\sin\theta$, normal columns of a tangent
vector to $Z_{\bm{x}}$ are $(-\sin\theta\,\bm{w},\cos\theta\,\bm{w})$. Testing the
row gives $(\bm{A}\cos\theta+\bm{B}\sin\theta)\cdot \bm{w}$, uniformly nonzero
in norm. This persists on the enlarged box. A middle row annihilates
$W$ and one line in $V$; its kernel in $S$ is $U_+$ or $U_-$.
On the vertical fiber it is therefore a multiple of $dt_+$ or $dt_-$
whose absolute value is uniformly bounded above and away from zero.
Apply \eqref{TH11} and integrate
in $\bm{b}$ to obtain \eqref{TH12}.

Fix the scales
\begin{equation}\label{TH13}
 \alpha=\frac1{100(s+10)},\quad L=N^\alpha,\quad R=L^{1/2},
 \quad h=\delta L,\quad H=\delta L^2,\quad \varrho=L^{-1/4}.
\end{equation}
Choose finitely many of the preceding boxes covering the unoriented
plane space. Assign each plane to the first box containing it, then
lift each assigned part in both orientations. In a chosen lift use
the physical grid of side $H$, retaining cubes contained in the
assigned region. For a coarse cube $C$ with center $\bm{y}_C$, put
$\mathcal A_C=\mathcal A(\bm{y}_C)$. Use the grid of side $h$ in
$\mathcal A_C^{-1}(\bm{y}-\bm{y}_C)$, retaining fine cubes contained in $C$.
Their parametrizations are
\begin{equation}\label{TH14}
 \bm{y}=\bm{y}_0+\delta\mathcal A_C\bm{w},\qquad
 \bm{y}_0=\bm{y}_C+h\mathcal A_C \bm{k}_0,\quad \bm{k}_0\in\Z^{2s},\qquad
 \bm{w}\in I_L=[-L/2,L/2]^{2s}.
\end{equation}
Use the reversed partition on the other lift. Let $\mathcal B$
consist of the omitted region and strips of width $6R$ in $\bm{w}$
at the retained fine-cube faces. Null boundary sets are immaterial.

\begin{lemma}\label{THL2}
For $k=N,K$,
\begin{equation}\label{TH15}
 \sup_{\bm{x}\in\sph^d}\int_{\mathcal B}|\phi_{k,P}(\bm{x})|^2\dd\mu(P)
       \le C L^{-1/4}.
\end{equation}
\end{lemma}
\begin{proof}
The distance from $P$ to $Z_{\bm{x}}$, in the smooth metric above, is
comparable to $\dist(\bm{x},\gamma_P)$. For one inequality use the
Lipschitz dependence of the circle on its plane; for the other rotate
a nearest point of the circle to $\bm{x}$ and apply that rotation to $P$.
A fixed tubular neighborhood of $Z_{\bm{x}}$ has uniformly bounded smooth
density relative to $\nu_{\bm{x}}$ and Lebesgue measure in its $s$ normal
coordinates. All constants can be chosen for one $\bm{x}$ and rotated.
Integrating \eqref{TH3} in the normal directions bounds
the integral in \eqref{TH15} by
\[
 C\nu_{\bm{x}}\bigl(Z_{\bm{x}}\cap(\mathcal B)_{CR\delta}\bigr)
       +O(e^{-cR^2}).
\]
The enlarged set is covered by strips of widths $CH$ at fixed
chart boundaries, $Ch$ at coarse faces, and $CR\delta$ at fine faces.
Fixed boundaries are treated in their own original charts.

For the first two kinds, each physical coordinate is restricted to
intervals of total length $O(H+h/H)$ in a bounded range. For $\bm{z},\bm{b}$
use the affine parametrization of $Z_{\bm{x}}$; each coordinate has a
uniformly nonzero derivative in some $\bm{b}$ direction. For $t_\pm$
use \eqref{TH11}. Their total contribution is
$O(\varrho+(H+h/H)/\varrho)$.

Only $O(H^{-s})$ coarse cubes meet the $CH$-neighborhood of $Z_{\bm{x}}$:
this tube has volume $O(H^s)$ and each cube has volume comparable
to $H^{2s}$. In a patch of $Z_{\bm{x}}$ of diameter $O(H)$ near such a
cube fix a row $\bm{\ell}_C$ of $\mathcal A_C^{-1}$.
{For each fixed row index, smoothness gives
$\bm{\ell}_C=\bm{\ell}_{\bm{y}}+O(H)$ throughout this patch. Since $H=o(\varrho)$,
all points where $\|\bm{\ell}_C|_{T_PZ_{\bm{x}}}\|<2\varrho$ lie in the single
set $\{P:\|\bm{\ell}_{\bm{y}}|_{T_PZ_{\bm{x}}}\|<3\varrho\}$ in the macroscopic box.
By \eqref{TH12}, this set has measure at most $C\varrho$.
The bounded overlap of the patches therefore gives the same bound
after summing over coarse cubes; no factor $H^{-s}$ is introduced.
At any remaining point, some tangential coordinate derivative of
$\bm{\ell}_C(\bm{y}-\bm{y}_C)$ has absolute value at least $c\varrho$.
Uniformly bounded second derivatives imply that this derivative
varies by only $O(H)$ on a slightly enlarged patch of diameter $O(H)$.
After adjusting $c$, it consequently retains its sign and the
lower bound $c\varrho$ throughout that patch.}
Cover the portion near each cube by boundedly many coordinate boxes
of side $CH$ on $Z_{\bm{x}}$; these covers have bounded overlap. There are
$O(1+H/h)$ relevant fine-grid levels. Fubini in the chosen tangential
direction bounds their strips on the patch by
\[
 C H^{s-1}(1+H/h)R\delta/\varrho.
\]
Summing over coarse cubes and rows gives
$C(\varrho+R\delta/(h\varrho))$.
{Indeed, multiplying the preceding bound by $O(H^{-s})$
gives $C(R\delta/(H\varrho)+R\delta/(h\varrho))$, whose first term
is bounded by the second because $h\le H$. Including the fixed and
coarse boundary strips, the relevant scale bounds are}
{
\[
 \varrho=L^{-1/4},\qquad
 \frac{h}{H\varrho}=L^{-3/4},\qquad
 \frac{R\delta}{h\varrho}=L^{-1/4},\qquad
 \frac{H}{\varrho}=\delta L^{9/4}\le L^{-1/4}
\]
}
{for all sufficiently large $N$, since
$\delta L^{5/2}\to0$.} The choices \eqref{TH13}
bound all contributions by $CL^{-1/4}$.
\end{proof}

\subsection{The local Gaussian model and common packet labels}\label{THSub3}
{We use the same local frames and coefficient functions
for degrees $N$ and $K=N+2$, so that packets with the same label can
be paired to exploit the vanishing factor in \eqref{TH7}.
Orthonormalization is performed separately in the two degrees.
The error estimate \eqref{TH22} ensures that the resulting perturbations
can be absorbed into the $\sqrt\delta$ term of the weighted envelope
\eqref{TH24}.}

In a fine cube choose the physical frame at $\bm{y}_0$ as reference and
write neighboring planes as graphs $T=[\bm{T}_1,\bm{T}_2]$. Use the graph frame
$F_T=\binom{I_2}{T}(I_2+T^{{\mathsf{T}}}T)^{-1/2}$ for synthesis in that cube.
It agrees with the physical frame at $\bm{y}_0$ and differs from it by
a frame angle $O(h)$. The graph-frame expansion in the proof of \eqref{GM3} is algebraic and independent of parity;
it gives
\begin{equation}\label{TH16}
 \ip{\bm{e}_T}{\bm{e}_{T'}}
 =1-\tfrac14|T-T'|^2-\tfrac i2\omega_0(T,T')+O(h^4),
 \qquad \omega_0(T,T')=\bm{T}_1\cdot \bm{T}'_2-\bm{T}_2\cdot \bm{T}'_1.
\end{equation}
It also gives Gaussian off-diagonal decay; away from the diagonal
the modulus is uniformly less than one by compactness, since equality
holds only for the same oriented plane. Thus
\begin{equation}\label{TH17}
 \sup_P\int_{\rho(P,Q)>v\delta}
       |\ip{\phi_{k,P}}{\phi_{k,Q}}|\dd\mu_k(Q)
       \le Ce^{-cv^2},\qquad k=N,K,\quad v\ge0.
\end{equation}

Let $G_C$ be the normal-column metric at $\bm{y}_C$ in the canonical
coordinates determined by $\mathcal A_C$. Its matrix is $S_C^{{\mathsf{T}}}S_C$
with $S_C$ symplectic, because the map to orthonormal normal columns
preserves \eqref{TH10}. Its eigenvalues and their inverses
are uniformly bounded. Set
\[
 K_C(\bm{w},\bm{w}')=\exp\left(-\tfrac14(\bm{w}-\bm{w}')^{{\mathsf{T}}}G_C(\bm{w}-\bm{w}')
                            -\tfrac i2\omega_0(\bm{w},\bm{w}')\right).
\]
In the graph frames and parametrization \eqref{TH14},
\begin{equation}\label{TH18}
 \begin{aligned}
  \ip{\phi_{k,\bm{w}}}{\phi_{k,\bm{w}'}}&=K_C(\bm{w},\bm{w}')+O(e_N),\\
  \dd\mu_k(P(\bm{w}))&=(1+O(H+N^{-1}))\dd\lambda_{2s}(\bm{w}),
  \qquad e_N=C\delta L^4.
 \end{aligned}
\end{equation}
Indeed $T=\delta T'(\bm{y}_0)\mathcal A_C\bm{w}+O(h^2)$. In the exponent
of \eqref{TH16}, linearization costs $O(Nh^3)$,
replacement of the metric and form at $\bm{y}_0$ by those at $\bm{y}_C$ costs
$O(HL^2)$, and replacement of $k\delta^2$ by one costs
$O(N^{-1}L^2)$. The fourth-order remainder costs $O(Nh^4)$.
All are bounded by $e_N$.

For the density, the Gaussian-matrix proof of Lemma~\ref{GCL4}
is valid for every integer $s\ge1$. Thus \eqref{GC12} gives
the value $s!/[2(2\pi)^s]$ at the origin of orthonormal graph
coordinates. At $\bm{y}_C$ the derivative from canonical coordinates to graph
coordinates centered at $\bm{y}_C$ is symplectic, hence has determinant
one. Smoothness of the density and
$D_kN^{-s}=2/s!+O(N^{-1})$ prove the second assertion of
\eqref{TH18}.

The metric need not be Euclidean in these adapted coordinates, so
we use the following version of Lemma~\ref{GML1}.
Writing $G_C$ in $\bm{p},\bm{q}$ blocks, put $A=(G_{qq})^{-1}$ and
$B=AG_{qp}$. The identity $G_C\mathbb JG_C=\mathbb J$, where
$\mathbb J(\bm{p},\bm{q})=(-\bm{q},\bm{p})$, gives $B=B^{{\mathsf{T}}}$ and
\[
 (\bm{p},\bm{q})^{{\mathsf{T}}}G_C(\bm{p},\bm{q})=\bm{p}^{{\mathsf{T}}}A\bm{p}+(\bm{q}+B\bm{p})^{{\mathsf{T}}}A^{-1}(\bm{q}+B\bm{p}).
\]
Define
\begin{equation}\label{TH19}
 g_C(\bm{t})=\pi^{-s/4}(\det A)^{1/4}e^{-\bm{t}^{{\mathsf{T}}}(A+iB)\bm{t}/2},\qquad
 \Psi_{\bm{w}}(\bm{t})=e^{i\bm{q}\cdot(\bm{t}-\bm{p}/2)}g_C(\bm{t}-\bm{p}).
\end{equation}
Completing the square gives $\ip{\Psi_{\bm{w}}}{\Psi_{\bm{w}'}}=K_C(\bm{w},\bm{w}')$.
Plancherel in $\bm{q}$ followed by integration in $\bm{p}$, exactly as in the
proof of Lemma~\ref{GML1}, gives
\begin{equation}\label{TH20}
 \int_{\R^{2s}}|\ip{f}{\Psi_{\bm{w}}}|^2\dd\lambda_{2s}(\bm{w})=\|f\|_2^2.
\end{equation}
The windows $g_C$ have uniformly bounded Schwartz seminorms.

Use the local cosines $W_{\bm{\ell}}$ and the signed centers
$\Gamma_{\bm{\ell}}$ of Section~\ref{LC}, now in
$s$ variables, and set $a_{\bm{\ell}}(\bm{w})=\ip{W_{\bm{\ell}}}{\Psi_{\bm{w}}}$.
The proof of Lemma~\ref{LCL1} applies to these windows: integration
by parts in the Fourier transform of the compact cosine window
times $\overline{g_C(\bm{t}-\bm{p})}$ gives, for every $M>0$,
\begin{equation}\label{TH21}
 |a_{\bm{\ell}}(\bm{w})|\le C_M
       \sum_{\bm{\gamma}\in\Gamma_{\bm{\ell}}}(1+|\bm{w}-\bm{\gamma}|)^{-M}.
\end{equation}
The uniform Schwartz bounds make the constants uniform in $C$.
Equation~\eqref{TH20} and Parseval give the same reconstruction
and kernel expansion as \eqref{LC3} and \eqref{LC4}, with $a_{\bm{\ell}},\Psi_{\bm{w}}$
in place of $c_{\bm{\ell}},\Phi_{\bm{w}}$. Their ${L_{1}}$ bounds and
lattice sums are uniform, by the argument following
Lemma~\ref{LCL1}. Retain precisely those labels whose centers
are all at least $4R$ inside $I_L$. Frequency-sign symmetry of this
cube implies that all centers of any omitted label lie outside its
inset. The omitted-label sums at distance $6R$ from the faces, and
the tails of retained coefficients beyond distance $R$ from their
centers, are $O(N^{-\infty})$.

Fix a single Borel section on $\cP$ equal to the graph frames on the
chosen retained cubes and to their reversed frames on the opposite
lifts, with any measurable continuation elsewhere. As in
Section~\ref{LCSub2}, these prescriptions are on disjoint Borel
pieces. Use this same section in both $U_N$ and $U_K$.
For each retained label $i$ in a chosen oriented fine cube define,
using $\phi_{k,\bm{w}}(\bm{x})=c_k(\bm{x}\cdot(\bm{u}_{\bm{y}}^c+i \bm{v}_{\bm{y}}^c))^k$ in the graph frame $(\bm{u}_{\bm{y}}^c,\bm{v}_{\bm{y}}^c)$ at $\bm{y}=\bm{y}_0+\delta\mathcal A_C\bm{w}$,
\[
 F_{k,i}=\int_{I_L}a_{\bm{\ell}}(\bm{w})\phi_{k,\bm{w}}\dd\mu_k(P(\bm{w})),
 \qquad k=N,K.
\]
Use the reversed frames $(\bm{u},-\bm{v})$ and the complex conjugate coefficients on the reversed lift, so that
$F_{k,i^*}=\overline{F_{k,i}}$. Write $P_{i,\bm{\gamma}}$ for the physical
plane at a signed center and put
\[
 b_{i,M}(\bm{x})=\sum_{\bm{\gamma}\in\Gamma_{\bm{\ell}}}
       (1+\delta^{-1}\dist(\bm{x},\gamma_{P_{i,\bm{\gamma}}}))^{-M}.
\]

\begin{proposition}\label{THP1}
For $k=N,K$, the $F_{k,i}$ can be orthonormalized to $g_{k,i}$ with
the same labels and $g_{k,i^*}=\overline{g_{k,i}}$. With $M=s+3$,
\begin{equation}\label{TH22}
 |g_{k,i}(\bm{x})-F_{k,i}(\bm{x})|
 \le C\sqrt\delta\,\delta^{-s/2}b_{i,M}(\bm{x})+O(N^{-\infty}).
\end{equation}
If $V_k$ is their complex span, then
\begin{equation}\label{TH23}
 K_{\cH_k^d\ominus V_k}(\bm{x})\le C D_k L^{-1/4}.
\end{equation}
\end{proposition}
\begin{proof}
We record the quantitative inputs to the proofs of
Proposition~\ref{LHP1}, Lemma~\ref{LHL1}, and
Proposition~\ref{LHP2}. Equations~\eqref{TH3}
and \eqref{TH21} give
$|F_{k,i}(\bm{x})|\le C_M\delta^{-s/2}b_{i,M}(\bm{x})$. Within a fine cube,
\eqref{TH18} and reconstruction make each Gram entry differ
from the identity by $O(e_N)$. Between distinct cubes the inset
and \eqref{TH17} give $O(N^{-\infty})$. There are
$O(L^{2s})$ labels per cube and $O(\delta^{-2s})$ overall. Thus the
block diagonal Gram part $G_k^0$ satisfies
\[
 \|G_k^0-I\|_{\rm row}\le\eta_N=C\delta L^{2s+4},\qquad
 \|G_k-G_k^0\|_{\rm row}=O(N^{-\infty}).
\]
The inverse-square-root argument in Proposition~\ref{LHP1}
therefore applies. Within a cube
$b_{j,M}\le C(1+L)^Mb_{i,M}$, and our scales give
\[
 \eta_N(1+L)^{s+3}\le C\delta L^{3s+7}\le C\sqrt\delta.
\]
This proves \eqref{TH22}; the real power series for
the inverse square root preserves the conjugation symmetry.

For the complementary projection, compare on ${L_{2}}(\cP,\mu_k)$
the kernels $\Pi_k(P,Q)=\ip{\phi_{k,Q}}{\phi_{k,P}}$ and
$M_k(P,Q)=\sum_i a_i(P)\overline{a_i(Q)}$, with each $a_i$
supported on its cube. The proof of Lemma~\ref{LHL1}, using
\eqref{TH18}, \eqref{TH17}, and the omitted-label
bound, gives
\[
 \int|\Pi_k(P,Q)-M_k(P,Q)|\dd\mu_k(Q)
 \le C\one_{\mathcal B}(P)+C\eta_N+O(N^{-\infty}).
\]
The Hermitian row-integral argument of
Proposition~\ref{LHP2}, applied to $U_ke_{k,\bm{x}}$ with
$e_{k,\bm{x}}=Z_k(\cdot,\bm{x})$, now yields
\[
 D_k^{-1}K_{\cH_k^d\ominus V_k}(\bm{x})
 \le C\eta_N+C\int_{\mathcal B}|\phi_{k,P}(\bm{x})|^2\dd\mu(P)
       +O(N^{-\infty}).
\]
Lemma~\ref{THL2} and $\eta_N=O(L^{-1/4})$ prove
\eqref{TH23}.
\end{proof}

\subsection{Pairing the degrees, grouping, and completion}\label{THSub4}
For every retained label on the chosen lift set
\[
 g_i^\epsilon=\frac{g_{K,i}+i\epsilon g_{N,i}}{\sqrt2},
 \qquad \epsilon\in\{-1,1\}.
\]
The coefficient vectors $(1,\pm i)/\sqrt2$ are Hermitian orthogonal,
and the two degrees are orthogonal. These vectors and their
conjugates consequently form a complex orthonormal basis of
$V_N\oplus V_K$. Their real forms
$\sqrt2\Re g_i^\epsilon$, $\sqrt2\Im g_i^\epsilon$ form a real
orthonormal basis. Denote either real form by $v_i^\epsilon$.
They satisfy the weighted envelope
\begin{equation}\label{TH24}
 |v_i^\epsilon(\bm{x})|\le C\delta^{-s/2}
 \sum_{\bm{\gamma}\in\Gamma_{\bm{\ell}}}
 \frac{B_\epsilon(P_{i,\bm{\gamma}},\bm{x})+\sqrt\delta}
      {(1+\delta^{-1}\dist(\bm{x},\gamma_{P_{i,\bm{\gamma}}}))^{s+3}}
       +O(N^{-\infty}).
\end{equation}
Indeed, writing $\zeta_{\bm{y}}^c(\bm{x})=\bm{x}\cdot(\bm{u}_{\bm{y}}^c+i \bm{v}_{\bm{y}}^c)$ for the complex coordinate in the local
graph frame $(\bm{u}_{\bm{y}}^c,\bm{v}_{\bm{y}}^c)$, the integrand of $F_{K,i}+i\epsilon F_{N,i}$ relative
to $D_Kc_K\dd\mu$ is
\[
 a_{\bm{\ell}}(\bm{w})(\zeta_{\bm{y}}^c)^N
       \left((\zeta_{\bm{y}}^c)^2+i\epsilon\frac{D_Nc_N}{D_Kc_K}\right).
\]
The ratio is $1+O(N^{-1})$ by \eqref{TH1} and the dimension
formula. In the term of \eqref{TH21} centered at $\bm{\gamma}$,
the last factor is at most
\[
 B_\epsilon(P_{i,\bm{\gamma}},\bm{x})
       +C(h+\delta|\bm{w}-\bm{\gamma}|+N^{-1}).
\]
Here $O(h)$ is the angle between the local and physical frames.
Use the beam decay and increase the order in \eqref{TH21}
to absorb $|\bm{w}-\bm{\gamma}|$. Since $h\le\sqrt\delta$, this proves the
raw envelope; \eqref{TH22} supplies exactly the
allowed error after orthonormalization.

Fix a sign $\epsilon$ and a macroscopic box. To specify a preliminary
group, fix the $s$ physical coarse-grid indices in $(\bm{b},t_\epsilon)$,
the $s$ frozen canonical components of the fine-grid index $\bm{k}_0$,
and the local cosine indices on these same frozen axes: fix $n_j$
on a position axis and the frequency index on a frequency axis.
Put both real forms into the same group. The number of groups is
at most
\begin{equation}\label{TH25}
 CH^{-s}(H/h)^sL^s=C\delta^{-s}.
\end{equation}
To identify the geometry of a group, fix also the signs of its
frozen frequency centers; this involves only boundedly many choices.
All its coarse centers have the same frozen physical part $\bm{\eta}_0$.
A signed center can be written
\[
 \bm{y}=\bm{y}_C+\mathcal A_C(\bm{v}_f+\bm{v}_u),\qquad
 \bm{v}_f+\bm{v}_u=h\bm{k}_0+\delta\bm{\gamma},
\]
where the frozen part $\bm{v}_f$ is fixed throughout the group and sign
choice, with $|\bm{v}_f|\le CH$, and $\bm{v}_u$ has only free components.
If $\pi$ projects onto the frozen physical coordinates, then
$\pi\mathcal A_C\bm{v}_u=0$ by \eqref{TH10}.
Since the free coordinates $\bm{\xi}$ of $\bm{y}$ differ from those of $\bm{y}_C$
by $O(H)$, smoothness gives
\[
 |\bm{\eta}-\bm{\eta}_0-\pi\mathcal A(\bm{\xi},\bm{\eta}_0)\bm{v}_f|\le CH^2.
\]
The function $\bm{g}(\bm{\xi})=\pi\mathcal A(\bm{\xi},\bm{\eta}_0)\bm{v}_f$ has $C^3$
norm $O(H)$. Our scales satisfy $H\le\sqrt\delta$ and $H^2\le\delta$,
so these centers satisfy Lemma~\ref{THL1}.
They are $c\delta$-separated within a fine cube by the lattice
structure, and centers in different cubes are separated by
$cR\delta$ by the inset. The real forms only double multiplicity.

Summing \eqref{TH24} first within distance $\delta$
and then on annuli $2^j\delta<\dist\le2^{j+1}\delta$, the weighted
count gives, for every preliminary group $G$,
\begin{equation}\label{TH26}
 \sup_{\bm{x}\in\sph^d}\sum_{i\in G}|v_i^\epsilon(\bm{x})|
   \le C\delta^{-s/2}\left(1+\sum_{j\ge0}2^{-3j}\right)
   \le C'\delta^{-s/2}.
\end{equation}
Polynomially many $O(N^{-\infty})$ errors remain harmless.

{We now collect the preliminary groups from all
macroscopic boxes and both signs $\epsilon$. These groups partition
the real orthonormal basis of $V_N\oplus V_K$ constructed above.
The number of boxes and signs is fixed, so \eqref{TH25} still bounds
their total number by $C\delta^{-s}$, and \eqref{TH26} holds for
each group with a uniform constant. The following balancing is
performed on this entire collection.}

Put $M_*=\delta^{-s}$. Packing the finitely many graphs in each
group gives size at most $C_1M_*$. There are at most $C_0M_*$
groups, while their total size is at least $c_0M_*^2$ by integration
of \eqref{TH23}.
{In fact, integrating the complementary projection
kernel over $\sph^d$ gives}
{
\[
 \dim V_k\ge(1-CL^{-1/4})D_k,\qquad k=N,K,
\]
}
{and hence the total number of real basis vectors is}
{
\[
 \dim V_N+\dim V_K
 \ge(1-CL^{-1/4})(D_N+D_K)
 \ge c_0\delta^{-2s}=c_0M_*^2
\]
}
{for sufficiently large $N$. This uses a global
dimension bound and requires no lower bound for an individual box.}
The balancing argument in
Lemma~\ref{BRL1} therefore applies: groups smaller than
$c_0M_*/(2C_0)$ contain at most half this lower bound, and there
are at least $c_0M_*/(2C_1)$ larger groups. Distribute the smaller
groups evenly among them. Each resulting group is a union of
boundedly many original groups, has size comparable to $M_*$,
and still satisfies \eqref{TH26}. Applying the real
orthogonal matrix \eqref{BR3} to a group of size $n\asymp M_*$
bounds each output by $\sqrt{2/n}\,C\delta^{-s/2}\le C_d$.
Thus $V_N\oplus V_K$ has a real orthonormal basis bounded by $B_d$.

\begin{proof}[Proof of Theorem~\ref{INT2}]
Let $\mathcal E=\cE_N^d\ominus(V_N\oplus V_K)$,
and put $\mathcal D_N=D_N+D_K$. Equation~\eqref{TH23} gives
\[
 K_{\mathcal E}(\bm{x})\le\varepsilon_N\mathcal D_N,
 \qquad \varepsilon_N=C_dL^{-1/4}.
\]
The space $\cE_N^d$ is invariant under conjugation and is contained in
$\Pi_{N+2}^d$. Apply Lemma~\ref{BRL2} with $\bm{X}=\cE_N^d$,
$V=V_N\oplus V_K$, $D=\mathcal D_N$, and degree bound $N+2$. It gives
a real orthonormal basis bounded in supremum norm by
\[
 (1+\sqrt2)B_d+C_d\sqrt{\varepsilon_N\log(N+4)}.
\]
This is bounded by a constant $C'_d$ for all large $N$ by \eqref{TH13}. For the finitely
many smaller $N\ge0$, including $N=0$, use any real orthonormal
basis. The addition formula gives
$\|f\|_\infty\le\sqrt{D_N+D_{N+2}}\,\|f\|_2$ on the direct sum,
so increasing $C'_d$ handles all these degrees.
\end{proof}

\section*{Acknowledgements}

AI tools played a central role in this work. Most of the main results,
together with the key constructions and many of the proofs, were first
obtained in October 2026 during interactive sessions with ChatGPT~6 Astra
(OpenAI). ChatGPT~6.2 Sol (OpenAI) was later used to refine the language
and presentation. The authors checked all mathematical arguments, revised
the exposition, and take full responsibility for the contents of the paper.

\Addresses


\begin{thebibliography}{99}
\pdfbookmark[1]{References}{paper-references}
\small
\setlength{\itemsep}{2pt}
\setlength{\parsep}{0pt}

\bibitem{AGS}
L. Ambrosio, N. Gigli and G. Savar\'e,
\emph{\href{https://doi.org/10.1007/b137080}{Gradient Flows in Metric
Spaces and in the Space of Probability Measures}},
Birkh\"auser, Basel, 2005.

\bibitem{aww}
P. Auscher, G. Weiss and M. V. Wickerhauser,
Local sine and cosine bases of Coifman and Meyer and the construction of
smooth wavelets, in C. K. Chui (ed.),
\emph{Wavelets: A Tutorial in Theory and Applications},
Academic Press, 1992, 237--256.

\bibitem{Bo85}
J. Bourgain,
Applications of the spaces of homogeneous polynomials to some problems
on the ball algebra, \emph{Proc. Amer. Math. Soc.} \textbf{93} (1985),
no.~2, 277--283.

\bibitem{Bo16}
J. Bourgain,
On uniformly bounded bases in spaces of holomorphic functions,
\emph{Amer. J. Math.} \textbf{138} (2016), no.~2, 571--584.

\bibitem{BL}
N. Burq and G. Lebeau,
\href{https://doi.org/10.24033/asens.2206}{Injections de Sobolev
probabilistes et applications}, \emph{Ann. Sci. \'Ec. Norm. Sup\'er. (4)}
\textbf{46} (2013), no.~6, 917--962.

\bibitem{CM91}
R. R. Coifman and Y. Meyer,
Remarques sur l'analyse de Fourier \`a fen\^etre,
\emph{C. R. Acad. Sci. Paris S\'er. I Math.} \textbf{312} (1991), 259--261.

\bibitem{dx}
F. Dai and Y. Xu,
\emph{\href{https://doi.org/10.1007/978-1-4614-6660-4}{Approximation
Theory and Harmonic Analysis on Spheres and Balls}},
Springer Monographs in Mathematics, Springer, New York, 2013.

\bibitem{DJJ}
I. Daubechies, S. Jaffard and J.-L. Journ\'e,
\href{https://doi.org/10.1137/0522035}{A simple Wilson orthonormal basis
with exponential decay}, \emph{SIAM J. Math. Anal.} \textbf{22} (1991),
no.~2, 554--573;
\href{https://doi.org/10.1137/0522056}{erratum},
\emph{SIAM J. Math. Anal.} \textbf{22} (1991), no.~3, 878.

\bibitem{EAS}
A. Edelman, T. A. Arias and S. T. Smith,
\href{https://doi.org/10.1137/S0895479895290954}{The geometry of
algorithms with orthogonality constraints},
\emph{SIAM J. Matrix Anal. Appl.} \textbf{20} (1998), 303--353.

\bibitem{Folland}
G. B. Folland,
\emph{Harmonic Analysis in Phase Space}, Annals of Mathematics Studies
\textbf{122}, Princeton University Press, Princeton, NJ, 1989.

\bibitem{gfr}
F. Gon\c{c}alves, J. P. Ferreira and M. Radziwi{\l}{\l},
Uniformly bounded orthonormal bases of homogeneous polynomials on
the complex sphere, preprint, 2026.
\href{https://arxiv.org/abs/2610.14160}{arXiv:2610.14160}.

\bibitem{Groechenig}
K. Gr\"ochenig,
\emph{Foundations of Time-Frequency Analysis}, Applied and Numerical
Harmonic Analysis, Birkh\"auser, Boston, 2001.

\bibitem{Han22}
X. Han,
\href{https://doi.org/10.1007/s00039-026-00757-x}{Spherical harmonics
and point configurations on the sphere},
\emph{Geom. Funct. Anal.} \textbf{36} (2026), 1559--1586.

\bibitem{HWZZ}
M. He, P. Wang, F. Zhang and Z. Zhu,
Uniformly bounded real spherical harmonic bases in dimensions three
and higher, preprint, 2026.
\href{https://arxiv.org/abs/2611.41316}{arXiv:2611.41316}.

\bibitem{HW96}
E. Hern\'andez and G. Weiss,
\emph{A First Course on Wavelets}, CRC Press, Boca Raton, FL, 1996.

\bibitem{MO}
J. Marzo and J. Ortega-Cerd\`a,
\href{https://doi.org/10.1112/blms/bdv061}{Uniformly bounded orthonormal
polynomials on the sphere}, \emph{Bull. Lond. Math. Soc.} \textbf{47}
(2015), no.~5, 883--891.

\bibitem{Olevskii}
A. M. Olevskii,
\emph{Fourier Series with Respect to General Orthogonal Systems},
Ergebnisse der Mathematik und ihrer Grenzgebiete \textbf{86}, Springer,
Berlin, 1975.

\bibitem{OP}
R. I. Ovsepian and A. Pe{\l}czy\'nski,
\href{https://doi.org/10.4064/sm-54-2-149-159}{On the existence of a
fundamental total and bounded biorthogonal sequence in every separable
Banach space, and related constructions of uniformly bounded orthonormal
systems in $L^2$}, \emph{Studia Math.} \textbf{54} (1975), no.~2,
149--159.

\bibitem{Perelomov}
A. Perelomov,
\emph{Generalized Coherent States and Their Applications}, Texts and
Monographs in Physics, Springer, Berlin, 1986.

\bibitem{Ralston}
J. V. Ralston,
\href{https://doi.org/10.1007/BF01617921}{On the construction of
quasimodes associated with stable periodic orbits},
\emph{Comm. Math. Phys.} \textbf{51} (1976), no.~3, 219--242;
\href{https://doi.org/10.1007/BF01223203}{erratum},
\emph{Comm. Math. Phys.} \textbf{67} (1979), 91.

\bibitem{Rudin}
W. Rudin,
\emph{Function Theory in the Unit Ball of $\mathbb C^n$}, Grundlehren der
Mathematischen Wissenschaften \textbf{241}, Springer, New York, 1980.

\bibitem{RW}
J. Ryll and P. Wojtaszczyk,
\href{https://doi.org/10.1090/S0002-9947-1983-0684495-9}{On homogeneous
polynomials on a complex ball}, \emph{Trans. Amer. Math. Soc.}
\textbf{276} (1983), no.~1, 107--116.

\bibitem{Shiffman}
B. Shiffman,
Uniformly bounded orthonormal sections of positive line bundles on
complex manifolds, in \emph{Analysis, Complex Geometry, and Mathematical
Physics: In Honor of Duong H. Phong}, Contemp. Math. \textbf{644}, Amer.
Math. Soc., Providence, RI, 2015, 227--240.

\bibitem{sogge}
C. D. Sogge,
\href{https://doi.org/10.1215/S0012-7094-86-05303-2}{Oscillatory integrals
and spherical harmonics},
\emph{Duke Math. J.} \textbf{53} (1986), no.~1, 43--65.

\bibitem{SW}
E. M. Stein and G. Weiss,
\emph{Introduction to Fourier Analysis on Euclidean Spaces}, Princeton
Mathematical Series \textbf{32}, Princeton University Press, Princeton,
NJ, 1971.

\bibitem{TZ}
J. A. Toth and S. Zelditch,
\href{https://doi.org/10.1215/S0012-7094-02-11113-2}{Riemannian manifolds
with uniformly bounded eigenfunctions}, \emph{Duke Math. J.} \textbf{111}
(2002), no.~1, 97--132.

\bibitem{VK}
J. M. VanderKam,
\href{https://doi.org/10.1155/S1073792897000238}{$L^\infty$ norms and quantum ergodicity on the sphere},
\emph{Int. Math. Res. Not. IMRN} 1997, no.~7, 329--347;
\href{https://doi.org/10.1155/S1073792898000051}{correction},
\emph{Int. Math. Res. Not. IMRN} 1998, no.~1, 65.

\bibitem{wzz}
P. Wang, F. Zhang and Z. Zhu,
Rudin's problem on uniformly bounded homogeneous orthonormal
bases, preprint, 2026.
\href{https://arxiv.org/abs/2610.29946}{arXiv:2610.29946}.

\bibitem{Zel17}
S. Zelditch,
\emph{Eigenfunctions of the Laplacian on a Riemannian Manifold}, CBMS
Regional Conference Series in Mathematics \textbf{125}, Amer. Math. Soc.,
Providence, RI, 2017.

\end{thebibliography}
\end{document}